\documentclass[11pt]{amsart}

\usepackage{amssymb}
\usepackage[T1]{fontenc}
\usepackage{lmodern}
\usepackage{booktabs}
\usepackage{array}
\usepackage{longtable}
\usepackage{tikz}
\usetikzlibrary{arrows.meta}
\usepackage[margin=1in]{geometry}
\usepackage[colorlinks=true,linkcolor=blue!60!black,citecolor=blue!60!black,urlcolor=blue!60!black]{hyperref}
\hypersetup{pdfauthor={Artem Solganik, Egor Yurov, Aleksandr Mamleev, Dmitrii Iarochkin, Daniil Shapko},pdftitle={Isomorphic linear-forest bisections of cubic graphs with paths of order at most four}}
\newtheorem{theorem}{Theorem}[section]
\newtheorem{lemma}[theorem]{Lemma}
\newtheorem{proposition}[theorem]{Proposition}
\newtheorem{corollary}[theorem]{Corollary}
\newtheorem{conjecture}[theorem]{Conjecture}
\newtheorem{problem}[theorem]{Problem}
\newtheorem{question}[theorem]{Question}
\theoremstyle{definition}

\newtheorem*{definition*}{Definition}
\newtheorem{remark}[theorem]{Remark}
\newtheorem{hypothesis}[theorem]{Hypothesis}
\numberwithin{equation}{section}
\numberwithin{table}{section}
\numberwithin{figure}{section}

\newcommand{\En}{\mathcal{E}}
\newcommand{\Ez}{\mathcal{E}_0}
\newcommand{\Td}{\mathcal{T}}
\newcommand{\lab}{\lambda}
\newcommand{\Bs}{\mathsf{B}^{*}}
\newcommand{\computed}{\textsf{[computed]}}
\newcommand{\Hyp}{\textup{(H)}}
\newcommand{\R}{\mathrm{R}}
\newcommand{\B}{\mathrm{B}}

\newcommand{\Star}[1]{\ensuremath{\textsf{#1}^{*}}}

\tikzset{
  rv/.style={circle,fill=red!75!black,draw=black,inner sep=0pt,minimum size=7pt},
  bv/.style={rectangle,fill=blue!20,draw=blue!60!black,inner sep=0pt,minimum size=6.5pt},
  gv/.style={circle,fill=white,draw=black,inner sep=0pt,minimum size=6pt},
  redpath/.style={line width=2.4pt,red!75!black,line join=round,line cap=round},
  bluepath/.style={line width=2.4pt,blue!60!black,double=blue!20,double distance=0.9pt,line join=round},
  stub/.style={dashed,gray}}

\begin{document}

\title[Linear-forest bisections with paths of order at most four]{Isomorphic linear-forest bisections of cubic graphs\\ with paths of order at most four}

\author{Artem Solganik}
\address[Artem Solganik]{Technical University of Munich, Munich, Germany}
\author{Egor Yurov}
\address[Egor Yurov]{National Research Nuclear University MEPhI (Moscow Engineering Physics Institute), Moscow, Russia}
\author{Aleksandr Mamleev}
\address[Aleksandr Mamleev]{National Research Nuclear University MEPhI (Moscow Engineering Physics Institute), Moscow, Russia}
\author{Dmitrii Iarochkin}
\address[Dmitrii Iarochkin]{Central University, Moscow, Russia}
\author{Daniil Shapko}
\address[Daniil Shapko]{MIREA -- Russian Technological University, Moscow, Russia}
\renewcommand{\shortauthors}{A. Solganik et al.}
\date{9 December 2026; revised 28 December 2026}

\begin{abstract}
Ando conjectured that every cubic graph has a bisection whose two classes induce isomorphic subgraphs. Abreu, Goedgebeur, Labbate and Mazzuoccolo conjectured that the two classes can be chosen to induce isomorphic linear forests, and asked whether every path can be required to have at most four vertices. We prove this for every finite simple cubic graph. In each class at most one component needs more than two vertices. The bound four is best possible, since every such bisection of the Petersen graph induces a path on four vertices and an isolated vertex in each class. The proof is uniform and computer-free, and it covers cubic graphs with bridges, where two classes inducing matchings need not exist; for connected bridgeless graphs other than the Petersen graph, Liu has recently proved the stronger statement that the paths can be required to have at most two vertices. Together with a $4$-regular example and a construction of Feinsilber for $d\ge5$, it follows that every $d$-regular graph of even order has an isomorphic bisection exactly when $d\le3$. The proof starts, as Liu's does, from the red--blue colourings of minimum energy on the boundary between the two basins of a recolouring dynamics. We show that these colourings are rigid and that their rigidity propagates through the whole graph. Replacing the global minimum by certified descents makes the proof constructive: a deterministic algorithm finds such a bisection of a cubic graph on $n$ vertices in time $O(n^3)$. After the first version of this paper, Cui classified the connected cubic graphs without a 2-bisection and showed that order three suffices outside the Petersen graph.
\end{abstract}

\maketitle

\section{Introduction}\label{sec:intro}

All graphs are finite and simple. A \emph{bisection} of a graph $G$ is a partition $V(G)=R\cup B$ with $|R|=|B|$; we regard it as a colouring of the vertices with \emph{red} ($R$) and \emph{blue} ($B$). In the 1990s Ando conjectured that every cubic graph has a bisection whose two classes induce isomorphic subgraphs; see~\cite{abreu-2019-colourings-cubic-isomorphic,das-2021-isomorphic-bisections}. Das, Pokrovskiy and Sudakov proved this for all sufficiently large connected cubic graphs~\cite[Theorem~1.3]{das-2021-isomorphic-bisections}, and remarked that a complete resolution will likely require some additional ideas~\cite[Section~4]{das-2021-isomorphic-bisections}. Following Ban and Linial~\cite{ban-2016-internal-partitions} and Abreu, Goedgebeur, Labbate and Mazzuoccolo~\cite[Section~1]{abreu-2019-colourings-cubic-isomorphic}, a bisection is a \emph{$k$-bisection} if every component of $G[R]$ and of $G[B]$ has at most $k$ vertices. We call a bisection whose two induced subgraphs are isomorphic linear forests a \emph{strong bisection}, and a strong bisection that is also a $k$-bisection a \emph{strong $k$-bisection}. Abreu et al.\ conjectured that every cubic graph has a strong bisection (the \emph{strong Ando conjecture}~\cite[Conjecture~2.17]{abreu-2019-colourings-cubic-isomorphic}), and asked whether every cubic graph has a strong $4$-bisection~\cite[Problem~2.18]{abreu-2019-colourings-cubic-isomorphic}. For a cubic graph $G$ let $\Bs(G)$ be the least $k$ such that $G$ has a strong $k$-bisection ($\Bs(G)=\infty$ if there is none).

\begin{theorem}\label{thm:main}
Every finite simple cubic graph has a strong $4$-bisection. That is, its vertex set can be split into two classes of equal size that induce isomorphic linear forests whose components are paths with at most four vertices.
\end{theorem}

In fact, we can require the two forests to have the common form
\[
 aP_1\sqcup bP_2\sqcup F,\qquad a,b\ge 0,\qquad
 F\in\{\varnothing,P_3,P_4\},
\]
where $\varnothing$ denotes the empty graph. The restriction is global, even when $G$ is disconnected (Corollary~\ref{cor:onepath}).

The bound four is best possible: every strong bisection of the Petersen graph induces a path on four vertices and an isolated vertex in each class (Theorem~\ref{thm:sharp}). Thus $\Bs(G)\le4$ for every cubic graph $G$, with equality for the Petersen graph.

\begin{corollary}\label{cor:answers}
Ando's conjecture and the strong Ando conjecture~\cite[Conjecture~2.17]{abreu-2019-colourings-cubic-isomorphic} hold for every cubic graph. The answer to~\cite[Problem~2.18]{abreu-2019-colourings-cubic-isomorphic} is yes, and four cannot be replaced by three.
\end{corollary}

The proof of Theorem~\ref{thm:main} is by contradiction, but it can be made constructive (Section~\ref{sec:algo}).

\begin{theorem}\label{thm:algo}
There is a deterministic algorithm that, given a cubic graph $G$ on $n$ vertices, outputs a bisection as in Corollary~\ref{cor:onepath}. It computes $O(n^2)$ descents, each of at most $3n/2$ recolourings, and runs in time $O(n^3)$.
\end{theorem}

\emph{The method.} The proof is by contradiction and studies a recolouring dynamics. The \emph{energy} of a red--blue colouring is its number of monochromatic edges. Recolouring a vertex that has at least two neighbours of its own colour lowers the energy, and every descent ends at a \emph{terminal} colouring, whose monochromatic components have at most two vertices. If $G$ had no strong $4$-bisection, no terminal colouring would be balanced, so each has a majority colour. The colourings from which descents reach only one majority form two basins, and the \emph{mixed} colourings, from which both can be reached, form the boundary between them. We take a mixed colouring of minimum energy, a \emph{critical state}; Liu~\cite{liu-2026-exact-bisections} makes the same choice (Section~\ref{subsec:relation}). The heart of the paper is that critical states are rigid, and that their rigidity propagates through the whole graph until a count of edges gives a contradiction (Section~\ref{subsec:overview}). Only one step uses a path on four vertices, and the Petersen graph shows that this step cannot be avoided (Remark~\ref{rem:why4}).

\subsection{What is new}\label{subsec:new}
\begin{enumerate}
\item \emph{Rigidity of critical stars, and the closure and count argument} (Sections~\ref{sec:landscape}--\ref{sec:closure}; a summary in general terms is in Section~\ref{sec:method}). The dynamics is due to Hao, Luo and M\'a\v{c}ajov\'a. The choice of a mixed state of minimum energy, its critical form (Lemma~\ref{lem:CF}), the pivots and the six-state orbit on a claw (Theorem~\ref{thm:orbit}) were found independently, at the same time, by Liu~\cite[Section~3.1]{liu-2026-exact-bisections}; Section~\ref{subsec:relation} compares the two works in detail. Specific to this paper are the steps after the orbit: the port types and the endpoint observation (Section~\ref{sec:ports}), the far second flip lemma (Lemma~\ref{lem:F}; Liu's Lemma~3.2(iii) is a related statement under different conditions, see Section~\ref{subsec:relation}), the polarization theorem (Theorem~\ref{thm:polar}) and the closure and count argument (Section~\ref{sec:closure}). Together they give a proof that assumes only that $G$ has no strong $4$-bisection: it uses no minimal counterexample, no bridgelessness and no computer.
\item \emph{Theorem~\ref{thm:main} for all cubic graphs.} For connected bridgeless graphs other than the Petersen graph Liu has recently proved more, namely a $2$-bisection~\cite[Theorem~1.1 and Corollary~7.1]{liu-2026-exact-bisections}, which is a strong $2$-bisection by Lemma~\ref{lem:profile}(a). Theorem~\ref{thm:main} covers in addition all cubic graphs with bridges, where $2$-bisections need not exist~\cite[Proposition~8]{esperet-2017-flows-bisections}, and it removes the hypotheses ``large'' and ``connected'' of~\cite{das-2021-isomorphic-bisections}. Moreover, each colour class needs at most one path with more than two vertices, also for disconnected graphs (Corollary~\ref{cor:onepath}).
\item \emph{An algorithm} (Theorem~\ref{thm:algo}, Section~\ref{sec:algo}). The minimum-energy argument is turned into a deterministic $O(n^3)$-time algorithm: a mixed state of minimum energy is replaced by a state with explicit descents of both signs, and each use of minimality becomes a check that either confirms the claim, outputs a strong $4$-bisection, or produces such a state of lower energy.
\item \emph{The sharp bound} (Theorem~\ref{thm:sharp}). That the Petersen graph has no strong $3$-bisection but has a strong $4$-bisection is due to Abreu et al., who state the first with a figure, confirm both by computer and exhibit a witness~\cite[Section~2, Figure~1, Remark~2.15(iii) and Observation~4.3]{abreu-2019-colourings-cubic-isomorphic}; Liu also states that four is the sharp bound for the Petersen graph~\cite[Corollary~7.1]{liu-2026-exact-bisections}. We add that every strong bisection of the Petersen graph is of type $P_4+P_1$, with a short counting proof.
\item \emph{Regular graphs} (Section~\ref{sec:higher}). Feinsilber showed that for every $d\ge5$ there is a connected $d$-regular graph of even order without a bisection into isomorphic induced subgraphs~\cite[Theorem~4]{feinsilber-2026-regular-without-bisections}; the case $d\ge5$ is entirely his, and we give no construction of our own for it. Our contribution here is the case $d=4$: a connected $4$-regular example on $12$ vertices (Proposition~\ref{prop:4reg}), which is the smallest one. With Theorem~\ref{thm:main} for $d=3$ and Feinsilber's theorem for $d\ge5$, it follows that every $d$-regular graph of even order has such a bisection exactly when $d\le3$ (Corollary~\ref{cor:regular}).
\end{enumerate}

\subsection{Relation to earlier work}\label{subsec:relation}
The dynamics on which the method rests is due to earlier work, and in the form used here to Hao, Luo and M\'a\v{c}ajov\'a~\cite[Sections~2--3]{hao-2026-quasi-bisections-subcubic}. They introduced the flips and their terminal colourings in this setting; they proved the marked-edge bound~\cite[Lemma~3.1]{hao-2026-quasi-bisections-subcubic}, which we reprove as Lemma~\ref{lem:marked} to keep the paper self-contained; they proved, by induction on the energy using commuting non-adjacent flips, that all terminal colourings reachable from one colouring lie in one of two classes when the two classes differ by at least three in the number of vertices of one colour (Claim~2 in their proof of Theorem~2.1); and they connected two colourings by a path in the hypercube of all colourings (Claim~3 there; compare Lemma~\ref{lem:mixedexist}). In these terms, Hao, Luo and M\'a\v{c}ajov\'a show that the boundary between the two classes is empty when the classes are at least three apart; we analyse the boundary when they are separated by the single value $n/2$, where their induction fails exactly when the two first flips are adjacent. The descent itself is the recolouring step in the standard proof of Lov\'asz's theorem on partitions with bounded induced degrees~\cite{lovasz-1966-decomposition} (see~\cite[Theorem~20]{wood-2018-defective-clustered}), and Esperet, Mazzuoccolo and Tarsi use it for cubic graphs~\cite[p.~6, before Conjecture~10]{esperet-2017-flows-bisections}.

\emph{Relation to the work of Liu.} Liu's proof of the bridgeless Ban--Linial conjecture~\cite{liu-2026-exact-bisections} appeared on 9 December 2026, while this paper was being completed. It starts from the same point, found independently, and we describe the common part precisely. Liu also uses the descending flips of Hao, Luo and M\'a\v{c}ajov\'a: his cost is our energy, his sinks are our terminal states, and he calls a colouring mixed when it descends to sinks of both majorities. He also minimizes the cost over mixed colourings~\cite[Section~3.1, (5)]{liu-2026-exact-bisections}. His proof of~\cite[Lemma~3.1]{liu-2026-exact-bisections} analyses the first descending moves of a least mixed colouring in the same way as our Lemma~\ref{lem:CF}. Moves that lead to opposite majorities occur at adjacent vertices of one colour and of monochromatic degree two. Reversing such a pair gives another least mixed colouring, which is our pivot (Lemma~\ref{lem:pivot}). The marked-edge bound excludes a $P_4$, and what remains is a monochromatic $P_5$ whose middle vertex and its three neighbours form a claw. Deleting the claw leaves a balanced exterior in which the six neighbours of the claw are distinct and monochromatically isolated (his \emph{least fork}; compare our Lemmas~\ref{lem:thirdarm}--\ref{lem:star} and Remark~\ref{rem:Hbisection}). The colourings of the claw of energy $\Ez$ give two-step descents to both majorities, as in Theorem~\ref{thm:orbit}~\cite[after the definition of a least fork]{liu-2026-exact-bisections}. His two colourings that ``agree off a four-vertex star, but have opposite majorities'' are the two colourings in which the centre has one colour and the three arms the other; one of them is our associated terminal colouring $Q$ of Section~\ref{sec:closure}. Thus Liu's Lemma~3.1 and our Lemma~\ref{lem:CF} to Theorem~\ref{thm:orbit} are in substance the same result, and the mountain-pass idea behind them should be credited to both works. The hypotheses differ. Liu assumes that $G$ is bridgeless and has no $2$-bisection, and he uses that $G$ has no $4$-cycle, which Section~2 of~\cite{liu-2026-exact-bisections} derives for a smallest counterexample; this excludes a monochromatic $4$-cycle in a least mixed colouring and separates the six neighbours of the claw. We assume only~\Hyp. We exclude a monochromatic $4$-cycle by a strong $3$-bisection that~\Hyp\ forbids and the marked-edge bound (Step~7 of the proof of Lemma~\ref{lem:CF}), and we separate the six ports by Lemmas~\ref{lem:thirdarm} and~\ref{lem:xney}. Liu also uses non-descending walks below the least mixed cost~\cite[Section~3.1 and Lemma~3.2]{liu-2026-exact-bisections}, which we do not need. A related statement is~\cite[Lemma~3.2(iii)]{liu-2026-exact-bisections}: for a least fork, on a three-vertex path of matched vertices of the exterior whose consecutive vertices have different colours, the two ends are matched to each other. Our Lemma~\ref{lem:F} excludes the same local configuration, a matched vertex whose two neighbours of the other colour are matched but are not partners, and it is used in Lemmas~\ref{lem:newends} and~\ref{lem:32}(i). The conditions and the methods differ. Liu's statement concerns the exterior of a least fork under his hypotheses, and its proof is a non-descending walk below the least mixed cost. Lemma~\ref{lem:F} applies to every vertex of the colour of the long path of a critical state whose monochromatic component is an edge. It assumes only~\Hyp, and its proof uses the purity of states of energy $\Ez$ that are not critical. After the claw the arguments diverge. Liu proceeds by good centres and linked pairs of stars~\cite[Lemmas~3.4--3.6]{liu-2026-exact-bisections}, a maximum linked component and the passivity of its boundary~\cite[Section~4]{liu-2026-exact-bisections}, a computer-assisted calculation for strips of pentagons of every length~\cite[Section~5 and Appendix~A]{liu-2026-exact-bisections}, and a terminal classification that leaves only the Petersen graph~\cite[Section~6]{liu-2026-exact-bisections}. This yields the stronger conclusion $\Bs(G)\le2$ for connected bridgeless graphs other than the Petersen graph. The present paper proceeds by the endpoint observation and the port types, where a path of order four is used; the far second flip lemma; polarization; and the closure of the critical centres with one fixed terminal colouring, followed by a count of edges. This route is computer-free and covers every cubic graph, including graphs with bridges and disconnected graphs. Also specific to this paper are the statement that every strong bisection of the Petersen graph has type $P_4+P_1$ (Theorem~\ref{thm:sharp}), the algorithm of Theorem~\ref{thm:algo}, and the results on regular graphs in Section~\ref{sec:higher}. Liu asks whether his $2$-bisections can be found in polynomial time~\cite[Section~9]{liu-2026-exact-bisections}; Theorem~\ref{thm:algo} answers the analogous question for strong $4$-bisections.

\emph{Subsequent work.} After the first version of this paper appeared on 11 December 2026, Frijio~\cite{frijio-2026-external-bisections} proved the stronger conjecture of Esperet, Mazzuoccolo and Tarsi for connected loopless cubic multigraphs with a perfect matching, other than the Petersen graph. Cui~\cite[Theorems~1.4 and~1.12, Corollary~1.13]{cui-2026-no-2-bisection} then gave a combinatorial classification of the connected cubic graphs without a $2$-bisection and proved that every connected cubic graph other than the Petersen graph has a strong $3$-bisection with at most one $P_3$ in each class. In particular, the questions on the values of $\mathsf{B}^{*}$ posed in the first version of this paper are now answered (Section~\ref{sec:open}). Our proof of Theorem~\ref{thm:main}, its refinement in Corollary~\ref{cor:onepath}, and the constructive argument of Section~\ref{sec:algo} do not use these subsequent results.

\emph{Background.} For cubic graphs a $2$-bisection is automatically strong~\cite[Remark~2.15(i)]{abreu-2019-colourings-cubic-isomorphic} (Lemma~\ref{lem:profile}(a)), so $\Bs(G)\le2$ if and only if $G$ has a $2$-bisection. The Ban--Linial conjecture, that every bridgeless cubic graph other than the Petersen graph has a $2$-bisection~\cite{ban-2016-internal-partitions} (see~\cite[Conjecture~1.1]{abreu-2019-colourings-cubic-isomorphic}), has been proved for connected graphs by Liu, as quoted above; earlier it was known for several families of snarks, including treelike snarks~\cite{zerafa-2022-ban-linial-treelike-snarks} and families of Halin snarks~\cite{li-2026-ban-linial-halin-snarks}. Esperet, Mazzuoccolo and Tarsi proved that every cubic graph has a $3$-bisection~\cite{esperet-2017-flows-bisections}; Cui and Liu extended this to subcubic graphs~\cite{cui-2020-3-bisections-subcubic}, and Mattiolo and Mazzuoccolo gave a short proof for cubic multigraphs, with subcubic graphs as a corollary~\cite{mattiolo-2021-3-bisections}. For subcubic graphs both papers use a wider notion of bisection: when the order is odd, the two classes may differ in size by one. Our definition requires equal classes, which is the same for graphs of even order. The edge analogue of Ando's conjecture, Wormald's conjecture that the edges of a cubic graph on $4m$ vertices can be split into two isomorphic linear forests, was proved for large connected cubic graphs by Kronenberg, Letzter, Pokrovskiy and Yepremyan~\cite{kronenberg-2022-isomorphic-linear-forests}, and Schreib found a disconnected counterexample~\cite{schreib-2026-wormald-counterexample}. Esperet, Mazzuoccolo and Tarsi constructed an infinite family of connected cubic graphs with bridges and without a $2$-bisection~\cite[Proposition~8]{esperet-2017-flows-bisections}; Abreu et al.\ denote them $T_{ijk}$ and show that they have strong $3$-bisections~\cite[Proposition~2.13 and Remark~2.15(ii)]{abreu-2019-colourings-cubic-isomorphic}. By computer, Abreu et al.\ found that exactly $34$ connected cubic graphs on at most $32$ vertices have no $2$-bisection, and that all of them except the Petersen graph have a strong $3$-bisection~\cite[Observations~4.1 and~4.3]{abreu-2019-colourings-cubic-isomorphic}. A \emph{$2$-quasi-bisection} is a colouring with all monochromatic components of order at most two whose colour classes differ in size by at most two; Esperet, Mazzuoccolo and Tarsi conjectured that every cubic graph has one~\cite[Conjecture~10]{esperet-2017-flows-bisections}. For cubic graphs this is equivalent to Conjecture~3 of Ban and Linial~\cite{ban-2016-internal-partitions}, that every cubic graph has an external partition whose classes differ in size by at most two; DeVos and Nurse, who proved it for two special classes of cubic graphs~\cite{devos-2025-ban-linial-conjecture}, refer to this statement as the Ban--Linial conjecture, and Tang, Hao, Luo and Zhang extended their result to a larger class~\cite{tang-2026-quasi-bisections-decompositions}. The conjecture was proved by two of the present authors~\cite[Theorems~1 and~2]{mamleev-2026-cubic-quasi-bisection}, for cubic graphs and more generally for subcubic graphs of even order, with a Lean formalisation. A later, independent proof by Hao, Luo and M\'a\v{c}ajov\'a covers all subcubic graphs, including those of odd order, and shows that consecutive attainable sizes of a colour class differ by at most two~\cite[Theorem~2.1 and Corollary~2.2]{hao-2026-quasi-bisections-subcubic}. These results are context only; the proofs below do not use them. Statement numbers in~\cite{abreu-2019-colourings-cubic-isomorphic} and~\cite{esperet-2017-flows-bisections} refer to the arXiv versions listed in the bibliography.

\emph{Computer use.} Theorems~\ref{thm:main}, \ref{thm:algo} and~\ref{thm:sharp} and Proposition~\ref{prop:4reg} are proved by hand, and no step of their proofs uses a computer. Our computations (Appendix~\ref{app:supp}) include an independent reproduction, for all $7{,}875{,}918$ connected cubic graphs on at most $22$ vertices, of part of the search of Abreu et al.: the Petersen graph is the only one with $\Bs=4$.

\subsection{Overview of the proof}\label{subsec:overview}
Let $G$ be a connected cubic graph without a strong $4$-bisection.

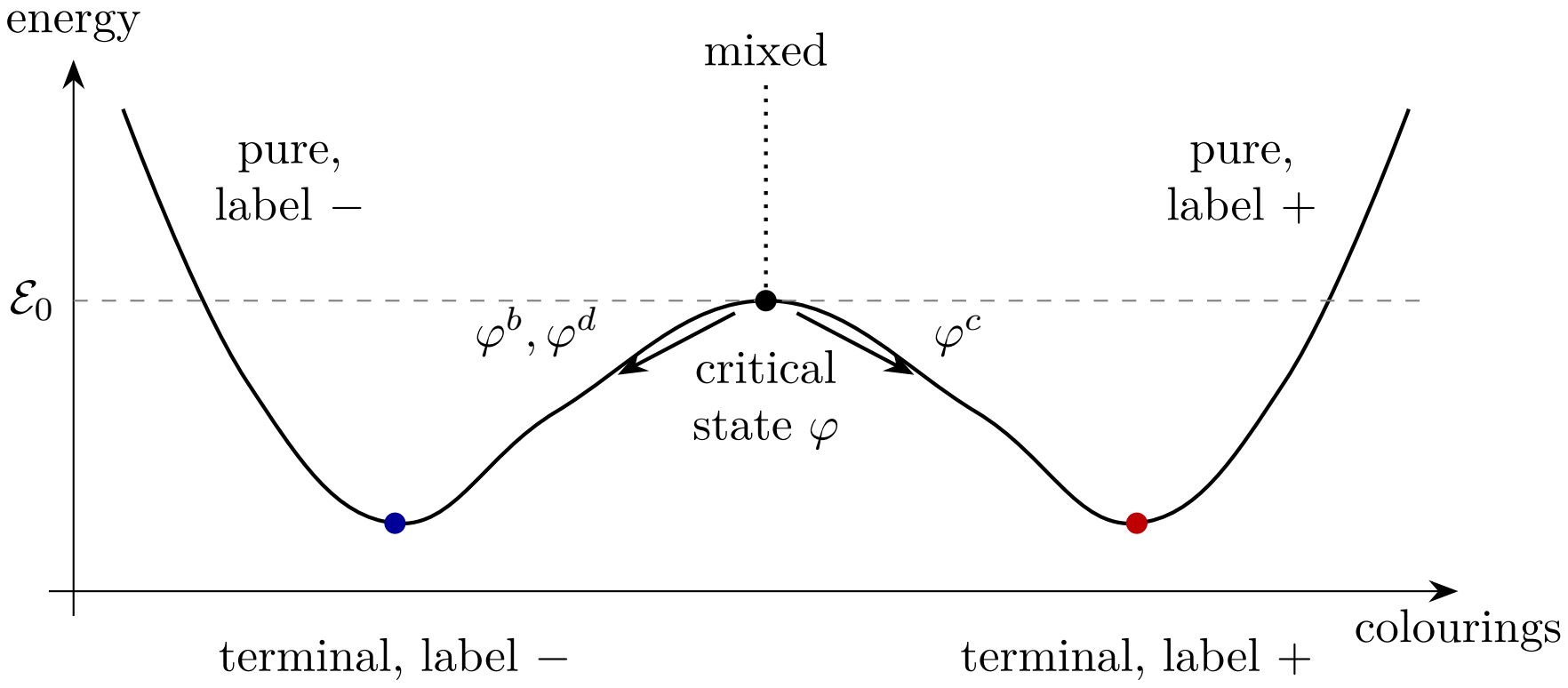
\begin{figure}[t]
\centering
\begin{tikzpicture}[scale=0.92,>={Stealth[length=2.2mm]}]
  \draw[->] (0,-0.2) -- (0,4.3) node[above,font=\small] {energy};
  \draw[->] (-0.2,0) -- (11.2,0) node[below,font=\small] {colourings};
  \draw[thick] plot[smooth,tension=0.7] coordinates {(0.4,3.9) (1.4,1.7) (2.6,0.55) (3.9,1.45) (5.6,2.35) (7.3,1.45) (8.6,0.55) (9.8,1.7) (10.8,3.9)};
  \draw[dashed,gray] (0,2.35) node[left,font=\small,black] {$\Ez$} -- (11,2.35);
  \draw[dotted,thick] (5.6,2.35) -- (5.6,4.1) node[above,font=\small] {mixed};
  \node[circle,fill=black,inner sep=1.6pt] (crit) at (5.6,2.35) {};
  \node[font=\small,align=center] at (5.6,1.55) {critical\\ state $\varphi$};
  \draw[->,thick] (5.35,2.25) -- (4.4,1.75) node[above left,font=\small] {$\varphi^b,\varphi^d$};
  \draw[->,thick] (5.85,2.25) -- (6.8,1.75) node[above right,font=\small] {$\varphi^c$};
  \node[circle,fill=blue!60!black,inner sep=1.6pt] at (2.6,0.55) {};
  \node[circle,fill=red!75!black,inner sep=1.6pt] at (8.6,0.55) {};
  \node[font=\small,align=center] at (2.6,-0.55) {terminal, label $-$};
  \node[font=\small,align=center] at (8.6,-0.55) {terminal, label $+$};
  \node[font=\small,align=center] at (1.75,3.3) {pure,\\ label $-$};
  \node[font=\small,align=center] at (9.45,3.3) {pure,\\ label $+$};
\end{tikzpicture}
\caption{A schematic of the energy landscape under \Hyp. Descent by eligible flips leads from a pure colouring to terminal colourings of one label. Mixed colourings separate the two basins, and a critical state is a mixed colouring of minimum energy $\Ez$. Its eligible children $\varphi^b,\varphi^d$ and $\varphi^c$ are pure with opposite labels (Lemma~\ref{lem:CF}), and pivots (Lemma~\ref{lem:pivot}) move from one critical state to another at energy $\Ez$.}
\label{fig:landscape}
\end{figure}

\emph{1. The landscape} (Section~\ref{sec:landscape}). The label of a terminal colouring is its majority colour. Mixed colourings exist, because reversing all colours reverses the label and the hypercube of all colourings is connected (Lemma~\ref{lem:mixedexist}). A critical state is the lowest point of the boundary, a mountain pass between the two basins (Figure~\ref{fig:landscape}).

\emph{2. The lowest pass is a single $P_5$} (Lemma~\ref{lem:CF}). In a critical state the eligible vertices are the three internal vertices $b,c,d$ of a monochromatic path $a-b-c-d-e$, all other monochromatic components have order at most two, the other-coloured neighbours of $b$ and $d$ are isolated and that of $c$ is matched. Flipping $c$ leads into one basin, flipping $b$ or $d$ into the other.

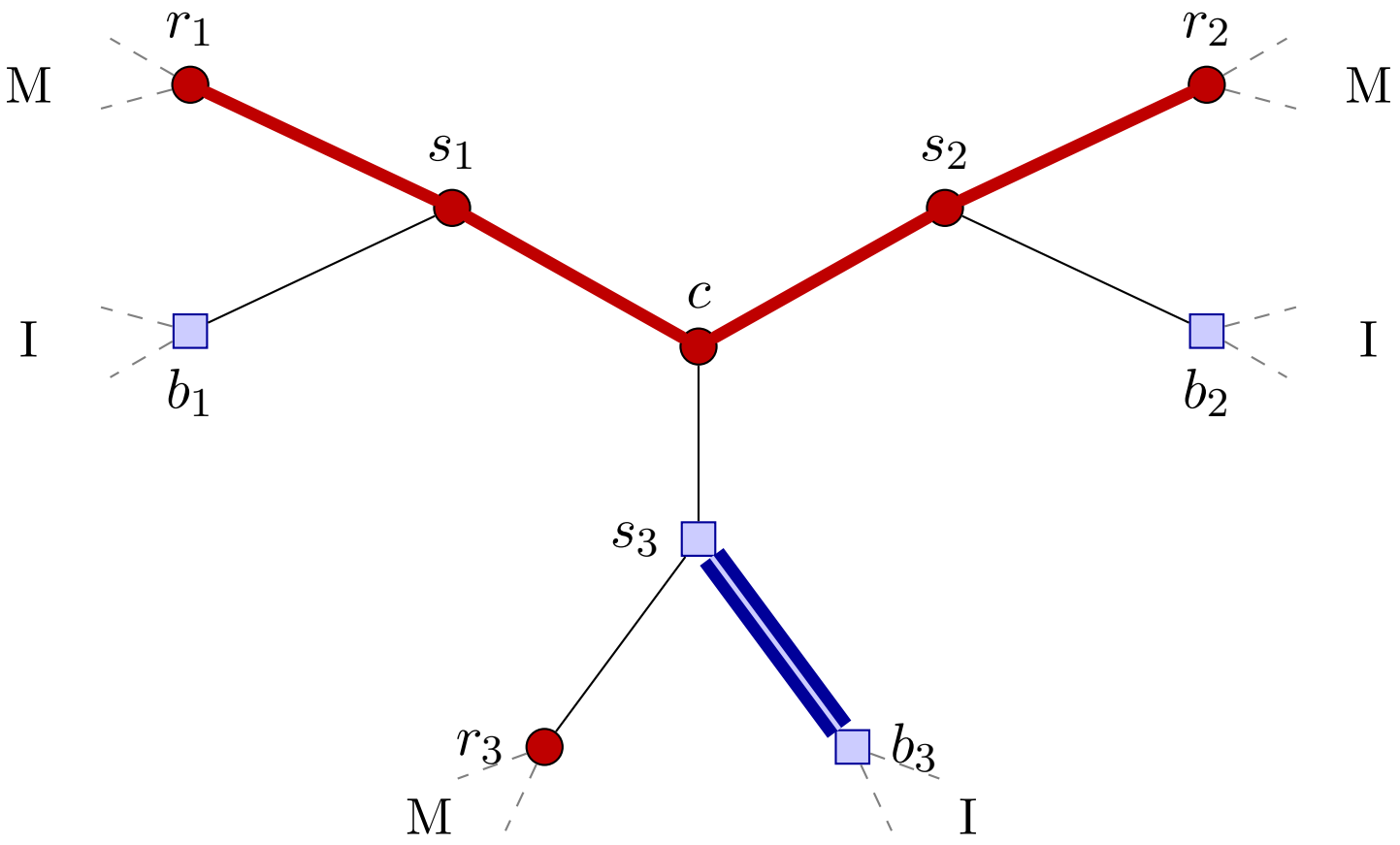
\begin{figure}[t]
\centering
\begin{tikzpicture}[scale=1.05,
  rv/.style={circle,fill=red!75!black,draw=black,inner sep=0pt,minimum size=7pt},
  bv/.style={rectangle,fill=blue!20,draw=blue!60!black,inner sep=0pt,minimum size=6.5pt},
  redpath/.style={line width=2.4pt,red!75!black,line join=round,line cap=round},
  bluepath/.style={line width=2.4pt,blue!60!black,double=blue!20,double distance=0.9pt,line join=round},
  stub/.style={dashed,gray}]
  \node[rv,label=above:{$c$}] (c) at (0,0) {};
  \node[rv,label=above:{$s_1$}] (s1) at (-1.6,0.9) {};
  \node[rv,label=above:{$s_2$}] (s2) at (1.6,0.9) {};
  \node[bv,label=left:{$s_3$}] (s3) at (0,-1.25) {};
  \node[rv,label=above:{$r_1$}] (r1) at (-3.3,1.7) {};
  \node[bv,label=below:{$b_1$}] (b1) at (-3.3,0.1) {};
  \node[rv,label=above:{$r_2$}] (r2) at (3.3,1.7) {};
  \node[bv,label=below:{$b_2$}] (b2) at (3.3,0.1) {};
  \node[rv,label=left:{$r_3$}] (r3) at (-1.0,-2.6) {};
  \node[bv,label=right:{$b_3$}] (b3) at (1.0,-2.6) {};
  \draw[redpath] (r1)--(s1)--(c)--(s2)--(r2);
  \draw[bluepath] (s3)--(b3);
  \draw (s1)--(b1); \draw (s2)--(b2); \draw (c)--(s3); \draw (s3)--(r3);
  \foreach \v/\a in {r1/150,r1/195,r2/30,r2/345,b1/165,b1/210,b2/15,b2/330,r3/200,r3/245,b3/295,b3/340}
     \draw[stub] (\v)--++(\a:0.6);
  \node[font=\small] at (-4.35,1.7) {M};
  \node[font=\small] at (4.35,1.7) {M};
  \node[font=\small] at (-4.35,0.05) {I};
  \node[font=\small] at (4.35,0.05) {I};
  \node[font=\small] at (-1.75,-3.05) {M};
  \node[font=\small] at (1.75,-3.05) {I};
\end{tikzpicture}
\caption{The orbit state $\varphi_{\R,3}$ of a critical star. Red vertices are drawn as dark discs and blue vertices as light squares. The bold path $r_1-s_1-c-s_2-r_2$ is the red long path, and $s_3b_3$ is a blue edge component. Dashed stubs lead to the two neighbours of each port in $H=G-K$; the letters give the port types after polarization (Theorem~\ref{thm:polar}), here with red ports of type M and blue ports of type I. The six ports are independent (Corollary~\ref{cor:indep}).}
\label{fig:star}
\end{figure}

\emph{3. Passes come in orbits of six on a claw} (Section~\ref{sec:critical}). Flipping the centre $c$ together with an inner vertex (a \emph{pivot}) gives another critical state. The pivots generate six critical states on the claw $K=N[c]$, the \emph{critical star}; its six outside neighbours are the \emph{ports} (Figure~\ref{fig:star}).

\emph{4. The ports are rigid and polarized} (Sections~\ref{sec:ports}--\ref{sec:farflip}). The \emph{endpoint observation} (Lemma~\ref{lem:endpoint}) says that the two contacts of an endpoint of the long path are both isolated or both matched; it is the only step that uses a path of order four. From it, each port has a type (I or M), and all ports of one colour have type~M while those of the other colour have type~I (Theorem~\ref{thm:polar}); in particular the six ports are independent. The far second flip lemma (Lemma~\ref{lem:F}) excludes the paths of order five that would otherwise appear.

\emph{5. Passes propagate with a fixed terminal colouring} (Section~\ref{sec:closure}). Each star has an \emph{associated terminal colouring} $Q$. Transport through a port of type~M (Lemma~\ref{lem:31}) and promotion of the neighbours of a port of type~I (Lemma~\ref{lem:34}) produce new critical stars with the \emph{same} $Q$. Hence the set $\mathcal C$ of their centres, together with $N(\mathcal C)$, is closed under taking neighbours, and covers $G$.

\emph{6. Counting.} In $Q$ every vertex of $\mathcal C$ is red and isolated and every vertex of $N(\mathcal C)$ is blue and matched, with two red neighbours. Counting bichromatic edges gives $3|\mathcal C|=2|N(\mathcal C)|$, and $|N(\mathcal C)|-|\mathcal C|=2$ by~\eqref{eq:Q}; so $n=10$. Then the ten vertices of one star exhaust $G$, and the ports have neighbours among themselves, contrary to step~4.

Every contradiction is reached by a purity, structure or counting argument, or by a balanced recolouring that is a strong bisection; Table~\ref{tab:audit} lists the latter.

\emph{Organization.} Section~\ref{sec:prelim} fixes notation and the profile identity. Sections~\ref{sec:landscape}--\ref{sec:closure} prove Theorem~\ref{thm:main} and Corollary~\ref{cor:onepath}. Section~\ref{sec:sharp} proves Theorem~\ref{thm:sharp}, Section~\ref{sec:higher} treats regular graphs of higher degree, Section~\ref{sec:algo} proves Theorem~\ref{thm:algo}, and Section~\ref{sec:open} records the resolved classification questions, a conditional profile reduction of the Petersen conjecture to single blocks, and finite results. The Supplementary material (Appendix~\ref{app:supp}) contains a table of notation, the list of all recolourings used in the proof, the list of all uses of minimality with their replacements in the algorithm, the table of starred procedures, a summary of the method in general terms, a worked example on the Petersen graph, and the computations.

\section{Preliminaries}\label{sec:prelim}

Throughout, $G$ is a finite simple cubic graph with $n$ vertices; $n$ is even. We do not consider cubic multigraphs; simplicity is used, for example, in the proof of Lemma~\ref{lem:cross}. We write $N(v)$ for the neighbourhood of $v$, $N(X)=\bigcup_{v\in X}N(v)\setminus X$ and $N[X]=X\cup N(X)$. We write $P_k$ for a path with $k$ vertices; $P_1$ is a single vertex. A \emph{linear forest} is a graph whose components are paths.

A \emph{state} is a map $\sigma\colon V(G)\to\{\text{red},\text{blue}\}$. We write $R_\sigma$ and $B_\sigma$ for its colour classes and $e_\sigma(R)$, $e_\sigma(B)$ for the numbers of red and blue edges, that is, edges with both ends red or both ends blue; such edges are \emph{monochromatic}. The \emph{monochromatic components} of $\sigma$ are the components of $G[R_\sigma]$ and $G[B_\sigma]$. For $X\subseteq V(G)$, $\sigma^X$ is the state obtained from $\sigma$ by reversing the colours of the vertices in $X$; we write $\sigma^{u}$, $\sigma^{u,v}$ and so on. The \emph{monochromatic degree} $d_\sigma(v)$ of $v$ is the number of neighbours of $v$ of its own colour. A vertex $v$ is \emph{isolated} in $\sigma$ (\emph{red-isolated} or \emph{blue-isolated}, according to its colour) if $d_\sigma(v)=0$, and \emph{matched} in $\sigma$ if its monochromatic component is an edge $vv'$; then $v'$ is its \emph{partner}. Two matched vertices of the same colour are adjacent only if they are partners. In statements we usually say \emph{monochromatically isolated} or \emph{matched}; in proofs, where the colour is known, we say \emph{red-isolated}, \emph{blue-matched} and so on. For a set $Y\subseteq V(G)$, a vertex of $Y$ is isolated or matched \emph{in $Y$} (or in $G[Y]$) if this holds for its monochromatic component in $G[Y]$. A state is \emph{balanced} if $|R_\sigma|=|B_\sigma|$; a balanced state is a bisection.

Counting edge ends in each colour class gives $3|R_\sigma|=2e_\sigma(R)+e(R_\sigma,B_\sigma)$ and $3|B_\sigma|=2e_\sigma(B)+e(R_\sigma,B_\sigma)$, hence
\begin{equation}\label{eq:cubic}
3\bigl(|R_\sigma|-|B_\sigma|\bigr)=2\bigl(e_\sigma(R)-e_\sigma(B)\bigr)\qquad\text{for every state $\sigma$.}
\end{equation}

\begin{lemma}[Profile identity; for (a) see also {\cite[Remark~2.15(i) and the proof of Proposition~2.3]{abreu-2019-colourings-cubic-isomorphic}}]\label{lem:profile}
Let $\sigma$ be a balanced state in which both colour classes induce linear forests, and let $p_R(k)$ and $p_B(k)$ be the numbers of red and blue components of order $k$. If $p_R(k)=p_B(k)$ for every $k\ge 3$, then $\sigma$ is a strong bisection. In particular:
\begin{enumerate}
\item[(a)] a balanced state whose monochromatic components all have order at most two is a strong $2$-bisection;
\item[(b)] if $k\ge 3$ and a balanced state has exactly one monochromatic component of order at least three in each colour, both of them paths $P_k$, then it is a strong $k$-bisection.
\end{enumerate}
\end{lemma}

\begin{proof}
Put $\delta_k=p_R(k)-p_B(k)$. Balance gives $\sum_k k\delta_k=0$, and~\eqref{eq:cubic} gives $e_\sigma(R)=e_\sigma(B)$, that is, $\sum_k(k-1)\delta_k=0$. Subtracting, $\sum_k\delta_k=0$, and solving for $\delta_1,\delta_2$ gives
\[
\delta_2=-\sum_{k\ge 3}(k-1)\delta_k,\qquad \delta_1=\sum_{k\ge 3}(k-2)\delta_k.
\]
So $\delta_k=0$ for $k\ge3$ forces $\delta_1=\delta_2=0$, and the two linear forests have the same multiset of component orders, hence are isomorphic.
\end{proof}

\begin{hypothesis}\label{hyp}
For a cubic graph $G$, hypothesis \Hyp\ states: \emph{$G$ has no strong $4$-bisection.}
\end{hypothesis}

More generally, write (H$_k$) for the hypothesis that $G$ has no strong $k$-bisection. Thus \Hyp\ is (H$_4$), and Remark~\ref{rem:why4} considers (H$_3$).

Sections~\ref{sec:landscape}--\ref{sec:closure} assume \Hyp\ and derive a contradiction when $G$ is connected. Connectivity is used only in the final count, in the proof of Theorem~\ref{thm:main} in Section~\ref{sec:closure}; all lemmas of Sections~\ref{sec:landscape}--\ref{sec:closure} hold for every cubic graph satisfying \Hyp. Whenever we reach a contradiction by a balanced recolouring, we say which paths it has; all of them have order at most four, and Table~\ref{tab:audit} in the Supplementary material lists them. Table~\ref{tab:notation} there collects the notation used in Sections~\ref{sec:landscape}--\ref{sec:closure}.

\section{The energy landscape}\label{sec:landscape}

Several of the definitions and results of this section also appear in~\cite[Sections~2--3]{hao-2026-quasi-bisections-subcubic}: the flips and terminal colourings, the marked-edge bound~\cite[Lemma~3.1]{hao-2026-quasi-bisections-subcubic}, the purity argument of Lemma~\ref{lem:basic} (compare Claim~2 in the proof of~\cite[Theorem~2.1]{hao-2026-quasi-bisections-subcubic}, for two classes at least three apart) and the hypercube argument of Lemma~\ref{lem:mixedexist} (compare Claim~3 there). The descent itself is the recolouring step in the standard proof of a theorem of Lov\'asz~\cite{lovasz-1966-decomposition} (see~\cite[Theorem~20]{wood-2018-defective-clustered}) and is used for cubic graphs in~\cite[p.~6, before Conjecture~10]{esperet-2017-flows-bisections}; see Section~\ref{subsec:relation}.

The \emph{energy} of a state $\sigma$ is the number $\En(\sigma)=e_\sigma(R)+e_\sigma(B)$ of its monochromatic edges. A vertex $v$ is \emph{eligible} in $\sigma$ if $d_\sigma(v)\ge 2$. Since $v$ has $3-d_\sigma(v)$ neighbours of the other colour,
\begin{equation}\label{eq:flip}
\En(\sigma^v)-\En(\sigma)=3-2d_\sigma(v),
\end{equation}
so flipping an eligible vertex lowers the energy by $1$ or $3$. A state is \emph{terminal} if it has no eligible vertex, that is, if all its monochromatic components have order at most two. A \emph{descendant} of $\sigma$ is a state obtained from $\sigma$ by a sequence of zero or more flips of eligible vertices; an \emph{eligible child} of $\sigma$ is a state $\sigma^v$ with $v$ eligible in $\sigma$. Let $\Td(\sigma)$ be the set of terminal descendants of $\sigma$. Thus $\Td(\sigma)=\{\sigma\}$ if $\sigma$ is terminal, and
\[
\Td(\sigma)=\bigcup_{v\text{ eligible in }\sigma}\Td(\sigma^v)\qquad\text{if $\sigma$ is not terminal.}
\]
Since eligible flips lower the energy, every sequence of eligible flips is finite, and $\Td(\sigma)\neq\emptyset$.

\emph{Under \Hyp, no terminal state is balanced}, by Lemma~\ref{lem:profile}(a). A terminal state $\tau$ is \emph{positive}, $\lab(\tau)=+$, if $|R_\tau|>|B_\tau|$, and \emph{negative}, $\lab(\tau)=-$, otherwise. A state $\sigma$ is \emph{pure} if all states of $\Td(\sigma)$ have the same label, which is then the \emph{label} $\lab(\sigma)$ of $\sigma$, and \emph{mixed} otherwise.

\begin{lemma}\label{lem:basic}
Assume \Hyp.
\begin{enumerate}
\item[(a)] Every descendant of a pure state is pure and has the same label. Two pure states with a common descendant have the same label.
\item[(b)] Let $u\ne v$ be eligible in $\sigma$, and suppose $u\not\sim v$, or $u\sim v$ and $u,v$ have different colours. Then $v$ is eligible in $\sigma^u$ and $u$ is eligible in $\sigma^v$, so $\sigma^{u,v}$ is an eligible child of both $\sigma^u$ and $\sigma^v$. In particular, if $\sigma^u$ and $\sigma^v$ are pure, then $\lab(\sigma^u)=\lab(\sigma^v)$.
\end{enumerate}
\end{lemma}

\begin{proof}
(a) If $\sigma'$ is a descendant of $\sigma$, then $\Td(\sigma')\subseteq\Td(\sigma)$, and $\Td(\sigma')\ne\emptyset$. (b) Flipping $u$ changes $d(v)$ only if $u\sim v$; if moreover $u,v$ have different colours, then after the flip $u$ has the colour of $v$ and $d(v)$ increases by one. The rest follows from~(a).
\end{proof}

We say that $u$ and $v$ \emph{commute} in $\sigma$ when the hypothesis of Lemma~\ref{lem:basic}(b) holds.

\begin{lemma}[Mixed states exist]\label{lem:mixedexist}
Under \Hyp, $G$ has a mixed state.
\end{lemma}

\begin{proof}
Suppose all states are pure. Let $\sigma$ be a state and $v$ a vertex. By~\eqref{eq:flip} the energies of $\sigma$ and $\sigma^v$ differ by an odd number. If $d_\sigma(v)\ge 2$, then $\sigma^v$ is an eligible child of $\sigma$; otherwise $d_{\sigma^v}(v)=3-d_\sigma(v)\ge 2$ and $\sigma$ is an eligible child of $\sigma^v$. Either way $\sigma$ and $\sigma^v$ have the same label by Lemma~\ref{lem:basic}(a). As the hypercube of all states is connected, all states have the same label. But if $\tau$ is terminal, the state $\bar\tau$ obtained by reversing all colours is terminal, it is its own unique terminal descendant, and $|R_{\bar\tau}|=|B_\tau|$; since neither is balanced, $\lab(\bar\tau)=-\lab(\tau)$, a contradiction.
\end{proof}

Let $\Ez$ be the minimum energy of a mixed state; it is well defined, as a minimum over a finite set that is non-empty by Lemma~\ref{lem:mixedexist}. (For the Petersen graph, whose labels are defined because it has no $2$-bisection, $\Ez=5$; see Section~\ref{subsec:example}.) A \emph{critical state} is a mixed state of energy $\Ez$. By the definition of $\Ez$:
\begin{equation}\label{eq:P}
\text{every state of energy $<\Ez$ is pure, and every state of energy $\Ez$ is pure or critical.}
\end{equation}

\begin{lemma}[Marked-edge bound, {\cite[Lemma~3.1]{hao-2026-quasi-bisections-subcubic}}]\label{lem:marked}
Let $\sigma$ be a state, and let $M_R$ and $M_B$ be sets of $m_R$ red and $m_B$ blue monochromatic edges such that the monochromatic edges outside $M_R\cup M_B$ form a graph of maximum degree at most one. Then every $\tau\in\Td(\sigma)$ satisfies
\[
|R_\sigma|-m_R\;\le\;|R_\tau|\;\le\;|R_\sigma|+m_B.
\]
\end{lemma}

\begin{proof}
Induction on $\En(\sigma)$. If $\sigma$ is terminal, $\Td(\sigma)=\{\sigma\}$. Otherwise let $v$ be eligible, say red, with $d=d_\sigma(v)\ge 2$. As at most one red edge at $v$ is unmarked, at least $d-1\ge1$ red edges at $v$ lie in $M_R$. In $\sigma^v$ these red edges disappear, and the $3-d\le 1$ edges from $v$ to blue neighbours become blue monochromatic edges; we add them to $M_B$. The unmarked monochromatic edges of $\sigma^v$ are among those of $\sigma$, so they still form a graph of maximum degree at most one. Thus $\sigma^v$ satisfies the hypothesis with $|R_{\sigma^v}|=|R_\sigma|-1$, $m_R'\le m_R-1$ and $m_B'\le m_B+1$, and by induction every $\tau\in\Td(\sigma^v)$ satisfies $|R_\sigma|-m_R\le |R_{\sigma^v}|-m'_R\le|R_\tau|\le |R_{\sigma^v}|+m_B'\le |R_\sigma|+m_B$. Blue flips are symmetric. Since $\Td(\sigma)=\bigcup_v\Td(\sigma^v)$, the claim follows.
\end{proof}

We use the bound mostly in the following form.

\begin{corollary}\label{cor:onemark}
Assume \Hyp. Let $\sigma$ be a state with a monochromatic edge $f$ such that the other monochromatic edges form a graph of maximum degree at most one.
\begin{enumerate}
\item[(a)] If $f$ is red and $|R_\sigma|\le n/2$, or if $|R_\sigma|\le n/2-1$, then $\sigma$ is pure and negative.
\item[(b)] If $f$ is blue and $|R_\sigma|\ge n/2$, or if $|R_\sigma|\ge n/2+1$, then $\sigma$ is pure and positive.
\end{enumerate}
\end{corollary}

\begin{proof}
(a) Lemma~\ref{lem:marked}, with $f$ as the only marked edge, gives $|R_\tau|\le|R_\sigma|\le n/2$ for every $\tau\in\Td(\sigma)$ in the first case, and $|R_\tau|\le|R_\sigma|+1\le n/2$ in the second. Equality would give a balanced terminal state, which \Hyp\ excludes. (b) is symmetric.
\end{proof}

We apply Corollary~\ref{cor:onemark} mostly to balanced states whose only monochromatic component of order at least three is a $P_3$: such a state is negative if the $P_3$ is red and positive if it is blue.

\section{Critical states and the critical star}\label{sec:critical}

\begin{lemma}[Critical form]\label{lem:CF}
Assume \Hyp, and let $\varphi$ be a critical state. After a possible exchange of the colour names, the following hold.
\begin{enumerate}
\item[(i)] The red monochromatic components are one path $a-b-c-d-e$ and otherwise edges and isolated vertices; the blue components are edges and isolated vertices.
\item[(ii)] $|R_\varphi|=n/2+1$.
\item[(iii)] The blue neighbour $x$ of $b$ and the blue neighbour $y$ of $d$ are blue-isolated. The blue neighbour $w$ of $c$ is blue-matched; its partner is denoted $w'$.
\item[(iv)] $\varphi^b$ and $\varphi^d$ are pure and negative, and $\varphi^c$ is pure and positive.
\item[(v)] The eligible vertices of $\varphi$ are exactly $b$, $c$ and $d$.
\end{enumerate}
\end{lemma}

We call $a-b-c-d-e$ the \emph{long path} of $\varphi$, its colour the \emph{majority colour}, $c$ the \emph{centre}, $b$ and $d$ the \emph{inner vertices} and $a,e$ the \emph{endpoints}; the neighbours of a vertex of the long path that have the other colour are its \emph{contacts}. When the long path is blue, every statement below holds with the two colours and the two labels exchanged; we say that it holds \emph{with colours exchanged}. Part~(v) says in particular that \emph{a critical state has exactly three eligible vertices, and they have the same colour}.

\begin{proof}
\emph{Step 1.} Every eligible child of $\varphi$ has energy less than $\Ez$ and is therefore pure. Since $\varphi$ is mixed and $\Td(\varphi)$ is the union of the $\Td(\varphi^v)$, the set $L$ of eligible vertices splits into two non-empty classes $L^+$ and $L^-$ according to the label of $\varphi^v$.

\emph{Step 2.} Let $u\in L^+$ and $v\in L^-$. By Lemma~\ref{lem:basic}(b), $u$ and $v$ do not commute; so $u\sim v$ and $u,v$ have the same colour.

\emph{Step 3.} For such $u,v$ we have $d_\varphi(u)=d_\varphi(v)=2$. If both have monochromatic degree three, then after flipping one of them the other still has monochromatic degree two, so $\varphi^{u,v}$ is a common eligible child of $\varphi^u$ and $\varphi^v$, which is impossible. If $d_\varphi(u)=3$ and $d_\varphi(v)=2$, then $u$ has monochromatic degree two in $\varphi^v$, and in $\varphi^{v,u}$ the vertex $v$ again has monochromatic degree two (its edge to $u$ is still monochromatic, its other monochromatic edge has become bichromatic and its bichromatic edge monochromatic). So $\varphi^v\to\varphi^{v,u}\to\varphi^u$ is a descending sequence of eligible flips, with energies $\Ez-1$, $\Ez-2$, $\Ez-3$, and $\varphi^u$ is a descendant of $\varphi^v$; again $\lab(\varphi^u)=\lab(\varphi^v)$, a contradiction.

\emph{Step 4.} Every eligible vertex lies in one of the classes and so has an opposite-class neighbour of its own colour. By Steps~2 and~3, all eligible vertices have the same colour, say red after renaming, and all have monochromatic degree exactly two. Hence the monochromatic graph has maximum degree two, every vertex of $L^+$ is adjacent to every vertex of $L^-$, and $|L^+|,|L^-|\le 2$. All eligible vertices lie in one red component $C$, whose vertices of degree two are exactly the vertices of $L$, and every other monochromatic component has order at most two. If $C$ is a cycle, all its vertices are eligible, so $C$ is a triangle or a $4$-cycle. If $C$ is a path, its internal vertices form a subpath on $|L|\in\{2,3,4\}$ vertices containing a spanning complete bipartite graph $K_{|L^+|,|L^-|}$. A path contains no $4$-cycle, so $|L|\le 3$, and $C$ is a $P_4$ or a $P_5$; for $P_5$ the middle vertex forms one class and the other two internal vertices the other. (In particular $C$ is not a $P_3$, which has only one eligible vertex, nor a $P_6$.)

\emph{Step 5.} If $C=P_4$, deleting its middle edge leaves maximum degree one, so by Lemma~\ref{lem:marked} every $\tau\in\Td(\varphi)$ has $|R_\tau|\in\{|R_\varphi|-1,|R_\varphi|\}$. No such pair of consecutive integers contains both a value above $n/2$ and a value below $n/2$, so $\varphi$ is not mixed. If $C$ is a $P_5$, a triangle or a $4$-cycle, deleting two red edges suffices, so $|R_\tau|\in[|R_\varphi|-2,|R_\varphi|]$; mixedness forces $|R_\varphi|=n/2+1$.

\emph{Step 6: $C$ is not a triangle.} Let $u$ be a vertex of the triangle and $g$ its blue neighbour. The state $\varphi^u$ is balanced, its red triangle has become an edge, and $u$ joins the blue component of $g$. If $g$ is blue-isolated, $\varphi^u$ is a balanced terminal state, excluded by \Hyp\ [audit row~2]. If $g$ is blue-matched, with partner $g'$, then the only long component of $\varphi^u$ is the blue path $u-g-g'$, and Corollary~\ref{cor:onemark} makes $\varphi^u$ positive. So all eligible children are positive, and $\varphi$ is not mixed.

\emph{Step 7: $C$ is not a $4$-cycle.} Let $C=u_1u_2u_3u_4$; opposite vertices are non-adjacent, since each $u_i$ has exactly two red neighbours. Let $g_i$ be the blue neighbour of $u_i$. If some $g_i$ is blue-matched, with partner $g_i'$, then $\varphi^{u_i}$ is balanced and its only long components are the red path $C-u_i$ and the blue path $u_i-g_i-g_i'$, both $P_3$; by Lemma~\ref{lem:profile}(b) it is a strong $3$-bisection [row~4]. So all $g_i$ are blue-isolated. Flipping $u_1$ and then $u_3$ (which is still eligible) gives a descendant $\varphi^{u_1,u_3}$ of $\varphi^{u_1}$ with $n/2-1$ red vertices, in which $u_2,u_4$ are red-isolated and the blue vertices $u_1,u_3$ are joined to $g_1,g_3$; there is at most one blue $P_3$, namely $u_1-g_1-u_3$ when $g_1=g_3$, and all other components have order at most two. Deleting the blue edge $u_1g_1$ leaves maximum monochromatic degree one, so by Corollary~\ref{cor:onemark}(a) the state $\varphi^{u_1,u_3}$ is negative, and hence so is $\varphi^{u_1}$; by symmetry every $\varphi^{u_i}$ is negative, and $\varphi$ is not mixed.

\emph{Step 8: $C=a-b-c-d-e$ is a $P_5$.} It is an induced path: $b,c,d$ have exactly two red neighbours, and since $C$ is a path component, its endpoints $a$ and $e$ have monochromatic degree one, which excludes the chord $ae$. Its eligible vertices are $b,c,d$, with classes $\{c\}$ and $\{b,d\}$. If the blue neighbour $x$ of $b$ were blue-matched, with partner $x'$, then $\varphi^b$ would be balanced with long components the red $P_3$ $c-d-e$ and the blue $P_3$ $b-x-x'$ ($a$ becomes red-isolated), a strong $3$-bisection [row~5]. So $x$ is blue-isolated, and likewise $y$. If the blue neighbour $w$ of $c$ were blue-isolated, $\varphi^c$ would be a balanced terminal state [row~6]. So $w$ is blue-matched. Finally, $\varphi^c$ is balanced and its only long component is the blue path $c-w-w'$, so it is positive by Corollary~\ref{cor:onemark}; $\varphi^b$ and $\varphi^d$ are balanced and their only long components are the red paths $c-d-e$ and $a-b-c$, so they are negative.
\end{proof}

\begin{lemma}[Pivots]\label{lem:pivot}
Assume \Hyp. If $u,v$ are adjacent internal vertices of the long path of a critical state $\varphi$, then $\varphi^{u,v}$ is critical.
\end{lemma}

\begin{proof}
Both have monochromatic degree two. Flipping $u$ lowers the energy by one and reduces the monochromatic degree of $v$ to one, so flipping $v$ then raises it by one: $\En(\varphi^{u,v})=\Ez$. In $\varphi^{u,v}$ the vertices $u,v$ again have the same colour and monochromatic degree two: their common edge is still monochromatic, and their other two edges have exchanged their status. So $\varphi^v$ and $\varphi^u$ are among the eligible children of $\varphi^{u,v}$. One of $u,v$ is the centre and the other an inner vertex, so these children are pure with opposite labels by Lemma~\ref{lem:CF}(iv). Hence $\varphi^{u,v}$ is mixed, and critical.
\end{proof}

\begin{lemma}[The third arm]\label{lem:thirdarm}
Assume \Hyp\ and let $\varphi$ be critical, with the notation of Lemma~\ref{lem:CF}. The red neighbour $t\ne c$ of $w$ is a red-isolated vertex not on the long path.
\end{lemma}

Note that $w$, being blue-matched, has exactly two red neighbours, $c$ and $t$.

\begin{proof}
By Lemma~\ref{lem:pivot}, $\psi=\varphi^{c,d}$ is critical. Its long path is the blue path $w'-w-c-d-y$; its centre is $c$ and its inner vertices are $w$ and $d$. By Lemma~\ref{lem:CF}(iii) with colours exchanged, the contact $t$ of the inner vertex $w$ is red-isolated in $\psi$. Now $t\ne c,d$ (blue in $\psi$); $t\ne b$, since otherwise $w$ would be the blue neighbour $x$ of $b$, which is blue-isolated while $w$ is matched; and $t\ne a$, because $a$ keeps its red neighbour $b$ in $\psi$. The state $\psi$ does not exclude $t=e$, so we use the other pivot $\varphi^{b,c}$, which is critical with blue long path $x-b-c-w-w'$; there $t$ is again red-isolated, while the red edge $de$ survives, so $t\ne e$. Finally, $t$ is not adjacent to $c$ or $d$ (as $N(c)=\{b,d,w\}$ and $N(d)=\{c,e,y\}$), so its red neighbours are the same in $\varphi$ and $\psi$: none.
\end{proof}

\begin{lemma}\label{lem:xney}
Assume \Hyp. In Lemma~\ref{lem:CF}, $x\ne y$.
\end{lemma}

\begin{proof}
In the critical state $\psi=\varphi^{c,d}$, the contact of the centre $c$ is the red vertex $b$, whose partner is $a$, and the third neighbour of $b$ is $x$. Lemma~\ref{lem:thirdarm} applied to $\psi$ (with colours exchanged) says that $x$ is blue-isolated in $\psi$. If $x=y$, then $x$ would be an endpoint of the blue long path $w'-w-c-d-y$ of $\psi$, a contradiction.
\end{proof}

\subsection{The critical star}
Let $\varphi$ be critical, in the notation of Lemmas~\ref{lem:CF} and~\ref{lem:thirdarm}. Put
\[
(s_1,s_2,s_3)=(b,d,w),\qquad (r_1,r_2,r_3)=(a,e,t),\qquad (b_1,b_2,b_3)=(x,y,w'),
\]
$K=\{c,s_1,s_2,s_3\}$ and $H=G-K$, coloured as in $\varphi$. The vertices $s_i$ are the \emph{branches}, and the six vertices $r_i$ (red) and $b_i$ (blue) are the \emph{ports}.

\begin{lemma}\label{lem:star}
Assume \Hyp. $K$ induces a claw with centre $c$ and $N(s_i)=\{c,r_i,b_i\}$ for $i=1,2,3$. The six ports are distinct and lie outside $K$, so $N(K)$ is the set of ports. Each port is monochromatically isolated in $H$, and every monochromatic component of $H$ has order at most two.
\end{lemma}

\begin{proof}
The long path is induced, so $b\not\sim d$; $w\not\sim b,d$ because $w\ne x,y$ ($x,y$ are isolated, $w$ is matched) and $w$ is blue. The ports $a,e,t$ are distinct red vertices outside $K$ (Lemma~\ref{lem:thirdarm}); $x,y,w'$ are distinct blue vertices outside $K$ (Lemma~\ref{lem:xney}; $x,y$ are isolated and $w'$ is matched). In $\varphi$, $a$ and $e$ have only the red neighbours $b$ and $d$, $t$ has none, $x$ and $y$ have no blue neighbours, and $w'$ has only $w$; so all ports are monochromatically isolated in $H$. The monochromatic components of $\varphi$ that avoid $K$ have order at most two, and the long path and the edge $ww'$ meet $H$ in isolated vertices.
\end{proof}

For $\mathrm{X}\in\{\R,\B\}$ and $j\in\{1,2,3\}$, let $\varphi_{\mathrm X,j}$ be the state that agrees with $\varphi$ on $V(H)$, gives $c$ the colour red if $\mathrm{X}=\R$ and blue if $\mathrm{X}=\B$, gives $s_j$ the other colour, and gives the other two branches the colour of $c$. Thus $\varphi=\varphi_{\R,3}$. These are the six \emph{orbit states} of the \emph{critical star} $(K,H)$.

\begin{theorem}[Six-state orbit]\label{thm:orbit}
Assume \Hyp. All six orbit states are critical. If $\{i,j,k\}=\{1,2,3\}$, the long path of $\varphi_{\R,j}$ is the red path $r_i-s_i-c-s_k-r_k$, and $s_jb_j$ is a blue edge component; the long path of $\varphi_{\B,j}$ is the blue path $b_i-s_i-c-s_k-b_k$, and $s_jr_j$ is a red edge component. All other monochromatic components of an orbit state have order at most two. The colour of $c$ is the majority colour.
\end{theorem}

\begin{proof}
The component descriptions follow from Lemma~\ref{lem:star}. Let $\{i,j,k\}=\{1,2,3\}$. In $\varphi_{\R,j}$, the vertices $c$ and $s_i$ are adjacent internal vertices of the long path, and $\varphi_{\R,j}^{c,s_i}=\varphi_{\B,k}$; likewise $\varphi_{\B,j}^{c,s_i}=\varphi_{\R,k}$. So, by Lemma~\ref{lem:pivot}, criticality passes along the sequence
\[
\varphi_{\R,3}\xrightarrow{\,s_1\,}\varphi_{\B,2}\xrightarrow{\,s_3\,}\varphi_{\R,1}\xrightarrow{\,s_2\,}\varphi_{\B,3}\xrightarrow{\,s_1\,}\varphi_{\R,2}\xrightarrow{\,s_3\,}\varphi_{\B,1}\xrightarrow{\,s_2\,}\varphi_{\R,3},
\]
where each arrow is the pivot at $c$ and the indicated branch, and starts at the critical state $\varphi$.
\end{proof}

\begin{remark}\label{rem:Hbisection}
The colouring of $H$ is a strong $2$-bisection of $H$, in the sense that its two colour classes have the same size and induce isomorphic graphs whose components have at most two vertices. Since $H$ is not cubic, Lemma~\ref{lem:profile} does not apply directly, and we argue as follows. Both colour classes of $H$ have $n/2-2$ vertices, since $K$ contains three red vertices and one blue vertex. By~\eqref{eq:cubic} in $G$, $e_\varphi(R)-e_\varphi(B)=3$, and deleting $K$ removes the four red monochromatic edges $ab,bc,cd,de$ and the one blue monochromatic edge $ww'$; so $H$ has equal numbers of red and of blue monochromatic edges. All monochromatic components of $H$ have order at most two (Lemma~\ref{lem:star}), so each colour class induces a matching together with isolated vertices; the two matchings have the same number of edges, hence the two classes have the same number of isolated vertices, and the two induced subgraphs are isomorphic.
\end{remark}

\subsection{Body vertices}
A \emph{body vertex} of the star is a vertex of $H$ that is not a port. Since $N(K)$ is the set of ports (Lemma~\ref{lem:star}), \emph{a body vertex has no neighbour in $K$}. The following lemma isolates a step used in Section~\ref{sec:closure}.

\begin{lemma}[Body components]\label{lem:body}
Assume \Hyp. Let $\sigma$ be any state that agrees with $\varphi$ on $V(H)$; for instance an orbit state. Then the monochromatic component of a body vertex in $\sigma$ consists of body vertices and is the same as in $\varphi$.
\end{lemma}

\begin{proof}
A body vertex $v$ has no neighbour in $K$, so its monochromatic neighbours lie in $H$. None of them is a port, since a port is monochromatically isolated in $H$. So the monochromatic neighbours of $v$ are body vertices, coloured alike in $\sigma$ and $\varphi$, and the claim follows by induction along the component.
\end{proof}

\section{Port restrictions}\label{sec:ports}

We assume \Hyp\ and keep the notation of Section~\ref{sec:critical}.

\begin{lemma}[Endpoint observation]\label{lem:endpoint}
Let $\varphi$ be critical with red long path $a-b-c-d-e$. The two blue neighbours of $a$ are both blue-isolated or both blue-matched in $\varphi$. The same holds for $e$.
\end{lemma}

\begin{proof}
The endpoint $a$ has the single red neighbour $b$, so its other two neighbours $g_1,g_2$ are blue. Suppose $g_1$ is blue-isolated and $g_2$ is blue-matched, with partner $g_2'$. Then $\varphi^a$ is balanced, its long components are the red path $b-c-d-e$ and the blue path $g_1-a-g_2-g_2'$, both $P_4$, and all other components have order at most two. By Lemma~\ref{lem:profile}(b) this is a strong $4$-bisection, contrary to \Hyp\ [row~7].
\end{proof}

This is the only step of the proof of Theorem~\ref{thm:main} that needs a path of order four; see Remark~\ref{rem:why4}.

\begin{lemma}[No cross-port edges]\label{lem:cross}
If $i\ne j$, then $r_i\not\sim b_j$.
\end{lemma}

\begin{proof}
Suppose $r_i\sim b_j$, and let $k$ be the third index. In both orbit states $\varphi_{\R,j}$ and $\varphi_{\R,k}$ the vertex $r_i$ is an endpoint of the red long path, and its neighbours other than $s_i$ are $b_j$ and a blue vertex $z\in V(H)$. The blue neighbour $b_j$ is matched (to $s_j$) in $\varphi_{\R,j}$ and isolated in $\varphi_{\R,k}$. By Lemma~\ref{lem:endpoint}, $z$ must also be matched in $\varphi_{\R,j}$ and isolated in $\varphi_{\R,k}$. But the two states differ only at $s_j,s_k$, so the only blue vertices of $H$ whose status differs between them are $b_j$ (matched, then isolated) and $b_k$ (isolated, then matched). Since $z\ne b_j$, no such $z$ exists.
\end{proof}

The two neighbours in $H$ of a port have the colour opposite to the port, since ports are monochromatically isolated in $H$.

\begin{corollary}[Port types]\label{cor:types}
\begin{enumerate}
\item[(a)] For every port, its two neighbours in $H$ are either both monochromatically isolated in $H$ or both monochromatically matched in $H$. We say that the port has \emph{type~I} or \emph{type~M}, respectively.
\item[(b)] If $r_i$ is an endpoint of the long path of an orbit state $\varphi_{\R,j}$ ($j\ne i$), then each blue neighbour of $r_i$ in $H$ has the same status (isolated or matched) in $\varphi_{\R,j}$ as in $H$; the same holds with colours exchanged.
\item[(c)] If $r_i\sim b_i$, both $r_i$ and $b_i$ have type~I.
\end{enumerate}
\end{corollary}

\begin{proof}
(b) The only blue vertex of $K$ in $\varphi_{\R,j}$ is $s_j$, whose only blue neighbour in $H$ is $b_j$; so the only blue vertex of $H$ whose status differs between $\varphi_{\R,j}$ and $H$ is $b_j$, and $r_i\not\sim b_j$ by Lemma~\ref{lem:cross}. (a) follows from~(b) and Lemma~\ref{lem:endpoint}, using for each port an orbit state in which it is an endpoint. (c) $b_i$ is a blue-isolated neighbour of $r_i$ in $H$, and $r_i$ a red-isolated neighbour of $b_i$ in $H$.
\end{proof}

Part~(b) is used in Lemma~\ref{lem:transport}.

\begin{corollary}[Central-edge separation]\label{cor:central}
In Lemma~\ref{lem:CF}, neither endpoint $a,e$ is adjacent to $w$ or to $w'$. Hence the blue edge $ww'$ is not the blue component of any blue neighbour of $a$ or $e$.
\end{corollary}

\begin{proof}
$N(w)=\{c,w',t\}$, and $a,e\notin\{c,t\}$ by Lemma~\ref{lem:thirdarm}. Since $w'=b_3$, $a=r_1$ and $e=r_2$, Lemma~\ref{lem:cross} gives $a,e\not\sim w'$.
\end{proof}

\begin{lemma}\label{lem:mixedI}
If $r_i$ and $b_k$ both have type~I and $i\ne k$, then $G$ has a strong $3$-bisection. Consequently, under \Hyp\ every critical star has a port of type~M.
\end{lemma}

\begin{proof}
Let $j$ be the third index and start from $\varphi_{\R,k}$, whose red long path is $r_i-s_i-c-s_j-r_j$ and in which $s_kb_k$ is a blue edge. Flip $c$, $r_i$ and $b_k$; the result $\sigma$ is balanced. In $\sigma$, $s_i$ is red-isolated and $s_jr_j$ is a red edge component ($r_j\not\sim b_k$ by Lemma~\ref{lem:cross}). The red vertex $b_k$ is joined to its two neighbours in $H$, which are red and red-isolated (type~I); they are not $r_i$ or $r_j$ (Lemma~\ref{lem:cross}), and if one of them is $r_k$, that vertex was red-isolated as well. So they form a red $P_3$ with $b_k$ in the middle. The blue vertex $r_i$ is joined to its two neighbours in $H$, which are blue-isolated (type~I) and different from $b_k$ (Lemma~\ref{lem:cross}), giving a blue $P_3$. The blue edge $s_kb_k$ is replaced by the blue edge $cs_k$. All other components have order at most two, and Lemma~\ref{lem:profile}(b) gives a strong $3$-bisection [row~8]. If all six ports had type~I, we could take $r_1$ and $b_2$.
\end{proof}

\begin{lemma}\label{lem:partners}
Let $\varphi$ be critical with red long path $a-b-c-d-e$, and suppose the two blue neighbours $\alpha,\beta$ of $a$ are blue-matched. Then $\alpha$ and $\beta$ are not partners.
\end{lemma}

\begin{proof}
Suppose $\alpha\sim\beta$. Put $\eta=\varphi^a$; by~\eqref{eq:flip}, $\En(\eta)=\Ez+1$. In $\eta$ the red long component is $b-c-d-e$, and $\{a,\alpha,\beta\}$ is a blue triangle component. The state $\eta$ is balanced, but it is not a strong bisection, because of the triangle, and the argument uses only its labels. By Corollary~\ref{cor:central}, $\{\alpha,\beta\}\cap\{w,w'\}=\emptyset$; also $\alpha,\beta\ne x,y$ (isolated), so $\alpha,\beta\notin N(b)\cup N(c)\cup N(d)$.

The state $\eta^c$ has energy $\Ez$ and contains the blue triangle and the disjoint blue path $c-w-w'$. It is not of the form of Lemma~\ref{lem:CF}, hence not critical, hence pure by~\eqref{eq:P}. Its eligible child at $a$ is $\varphi^c$, so $\lab(\eta^c)=+$. Likewise $\eta^d$ has energy $\Ez$ and contains the triangle, so it is pure, and its eligible child $\varphi^d$ makes it negative.

Now consider $\eta^\alpha$, of energy $\Ez$. Let $\rho_\alpha$ be the neighbour of $\alpha$ other than $a$ and $\beta$; it is red. In $\eta^\alpha$ the red vertex $\alpha$ is joined to $\rho_\alpha$, and $\rho_\alpha\notin\{b,c,d\}$. If $\rho_\alpha\ne e$, then $\eta^\alpha$ still has the red component $b-c-d-e$ of order four and is not critical. If $\rho_\alpha=e$, its red long path is $b-c-d-e-\alpha$, whose inner vertex $c$ has the blue-matched contact $w$, contrary to Lemma~\ref{lem:CF}(iii); so again $\eta^\alpha$ is not critical. Hence $\eta^\alpha$ is pure. Since $\alpha\not\sim c,d$, the vertex $\alpha$ commutes in $\eta$ with $c$ and with $d$, so by Lemma~\ref{lem:basic}(b) $\lab(\eta^\alpha)=\lab(\eta^c)=+$ and $\lab(\eta^\alpha)=\lab(\eta^d)=-$, a contradiction.
\end{proof}

\begin{lemma}[Transport]\label{lem:transport}
Let $\varphi$ be critical with red long path $a-b-c-d-e$, and suppose the blue neighbours $\alpha,\beta$ of $a$ are blue-matched in $\varphi$, with partners $\alpha',\beta'$; by Corollary~\ref{cor:types}(b), this is the case when $a$, as a port of the star of $\varphi$, has type~M. Then $\psi=\varphi^{a,d}$ is critical, with blue long path $\alpha'-\alpha-a-\beta-\beta'$. In particular, the neighbour of $\alpha$ other than $a$ that is red in $\varphi$ is red-isolated in $\psi$, and likewise for $\beta$.
\end{lemma}

\begin{proof}
By Lemma~\ref{lem:partners}, $\alpha\alpha'$ and $\beta\beta'$ are distinct blue edge components. Put $\eta=\varphi^a$, of energy $\Ez+1$; its long components are the red path $b-c-d-e$ and the blue path $\alpha'-\alpha-a-\beta-\beta'$. It is balanced, but not a strong $4$-bisection, since the blue path has five vertices. As in Lemma~\ref{lem:partners}, $\alpha,\beta\notin N(b)\cup N(c)\cup N(d)$, and $\{\alpha,\alpha'\},\{\beta,\beta'\}$ are disjoint from $\{w,w'\}$ (Corollary~\ref{cor:central}).

The state $\eta^c$ has energy $\Ez$ and two long components, the blue path through $a$ and the blue path $c-w-w'$; so it is pure, and through its eligible child $\varphi^c$ it is positive. The state $\eta^\alpha$ has energy $\Ez$ and the blue $P_3$ $a-\beta-\beta'$ besides a red component containing $b-c-d-e$, so it is not critical and is pure; since $\alpha$ commutes with $c$ in $\eta$, $\lab(\eta^\alpha)=\lab(\eta^c)=+$. If $\eta^d$ were pure, its eligible child $\varphi^d$ would make it negative, while $\alpha$ commutes with $d$ in $\eta$, which would make it positive. Hence $\eta^d=\psi$ is mixed of energy $\Ez$, that is, critical. Its long path is the blue path displayed. The neighbour of $\alpha$ other than $a$ that is red in $\varphi$ is not $d$, since $\alpha\notin N(d)$; so it is red in $\psi$ and is the contact of the inner vertex $\alpha$ of $\psi$, and the last assertion is Lemma~\ref{lem:CF}(iii) with colours exchanged.
\end{proof}

\section{The far second flip and polarized stars}\label{sec:farflip}

The following lemma is the step that excludes paths of order five in Lemmas~\ref{lem:newends} and~\ref{lem:32}.

\begin{lemma}[Far second flip]\label{lem:F}
Assume \Hyp. Let $\varphi$ be a critical state, and let $\kappa$ be the colour of its long path. Let $g$ be a vertex of colour $\kappa$ whose monochromatic component is an edge $gg'$, and let $p,q$ be the two neighbours of $g$ of the other colour. If $p$ and $q$ are both monochromatically matched, then they are partners.
\end{lemma}

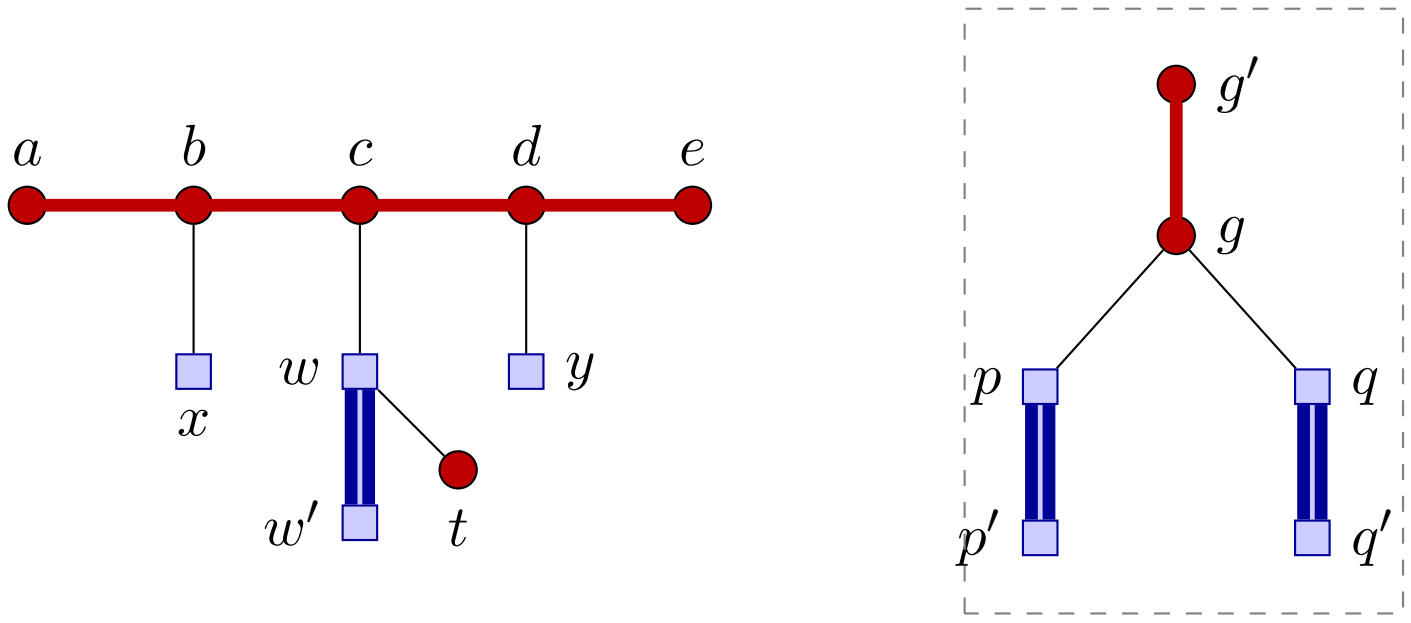
\begin{figure}[ht]
\centering
\begin{tikzpicture}[scale=1.0,
  rv/.style={circle,fill=red!75!black,draw=black,inner sep=0pt,minimum size=7pt},
  bv/.style={rectangle,fill=blue!20,draw=blue!60!black,inner sep=0pt,minimum size=6.5pt},
  redpath/.style={line width=2.4pt,red!75!black,line join=round,line cap=round},
  bluepath/.style={line width=2.4pt,blue!60!black,double=blue!20,double distance=0.9pt,line join=round}]
  \foreach \nm/\xx in {a/0,b/1.1,c/2.2,d/3.3,e/4.4} \node[rv,label=above:{$\nm$}] (\nm) at (\xx,0) {};
  \draw[redpath] (a)--(b)--(c)--(d)--(e);
  \node[bv,label=below:{$x$}] (x) at (1.1,-1.1) {};
  \node[bv,label=right:{$y$}] (y) at (3.3,-1.1) {};
  \node[bv,label=left:{$w$}] (w) at (2.2,-1.1) {};
  \node[bv,label=left:{$w'$}] (wp) at (2.2,-2.1) {};
  \node[rv,label=below:{$t$}] (t) at (2.85,-1.75) {};
  \draw (b)--(x); \draw (d)--(y); \draw (c)--(w); \draw (w)--(t);
  \draw[bluepath] (w)--(wp);
  \node[rv,label=right:{$g$}] (g) at (7.6,-0.2) {};
  \node[rv,label=right:{$g'$}] (gp) at (7.6,0.8) {};
  \draw[redpath] (g)--(gp);
  \node[bv,label=left:{$p$}] (p) at (6.7,-1.2) {};
  \node[bv,label=right:{$q$}] (q) at (8.5,-1.2) {};
  \node[bv,label=left:{$p'$}] (pp) at (6.7,-2.2) {};
  \node[bv,label=right:{$q'$}] (qp) at (8.5,-2.2) {};
  \draw (g)--(p); \draw (g)--(q);
  \draw[bluepath] (p)--(pp); \draw[bluepath] (q)--(qp);
  \draw[dashed,gray] (6.2,-2.7) rectangle (9.1,1.3);
\end{tikzpicture}
\caption{The configuration excluded by Lemma~\ref{lem:F}, in a critical state with red long path $a-b-c-d-e$: a red edge component $gg'$ such that the two blue neighbours $p,q$ of $g$ are blue-matched on distinct edges $pp'$ and $qq'$ (the boxed configuration, on the vertices $g,g',p,q,p',q'$). The proof flips $g$ and then $p$.}
\label{fig:F}
\end{figure}

Since two matched vertices of the same colour are adjacent only if they are partners, the excluded configuration is: $p$ and $q$ are matched, on two distinct edges $pp'$ and $qq'$, and $p\not\sim q$ (Figure~\ref{fig:F}).

\begin{proof}
We give the proof for $\kappa$ red, in the notation $a,b,c,d,e,x,y,w,w',t$ of Lemmas~\ref{lem:CF} and~\ref{lem:thirdarm}. For $\kappa$ blue the same proof applies with colours and labels exchanged; it uses only Lemma~\ref{lem:CF}(iii) and Lemma~\ref{lem:thirdarm} (in~(F0)), the fact that $\varphi^c$ and $\varphi^b$ are pure with opposite labels (Lemma~\ref{lem:CF}(iv)), and Lemma~\ref{lem:CF}(v), all of which hold with colours exchanged. Suppose that $p$ and $q$ are blue-matched, with partners $p'$ and $q'$, and $p\not\sim q$.

\emph{(F0) Positions.} We have $N[\{b,c,d\}]=\{a,b,c,d,e,x,y,w\}$, and these eight vertices are distinct, by Lemmas~\ref{lem:CF} and~\ref{lem:star}. Its red vertices form the long path, and the red component of $g$ is an edge, so $g\notin N[\{b,c,d\}]$. Its blue vertices are $x$ and $y$, which are blue-isolated and so differ from $p,q$, and $w$. If $p=w$, then the red neighbour $g$ of $w$ would be $c$ or $t$; but $g\ne c$, and $t$ is red-isolated (Lemma~\ref{lem:thirdarm}) while $g$ is not. So $p\ne w$, and likewise $q\ne w$. Hence \emph{none of $g,p,q$ equals or is adjacent to $b$, $c$ or $d$.}

\emph{(F1)} Let $\eta=\varphi^g$. Since $d_\varphi(g)=1$, $\En(\eta)=\Ez+1$. In $\eta$ the vertex $g$ is blue with blue neighbours $p$ and $q$; the vertex $p$ is blue with blue neighbours $p'$ and $g$, and its third neighbour $p''$ is red (as $p$ was blue-matched); $q$ is blue with blue neighbours $q'$ and $g$; and $b,c,d$ still have red degree two.

\emph{(F2) $\eta^c$ is pure and $\lab(\eta^c)=\lab(\varphi^c)$.} Flipping $c$, of red degree two, gives $\En(\eta^c)=\Ez$. In $\eta^c$ the vertex $w$ has the blue neighbours $c$ and $w'$, so it is eligible (its blue degree rose by one when $c$ turned blue). The blue degrees of $g$, $p$ and $q$ are two, as in $\eta$, since none of them is adjacent to $c$ by~(F0). The four vertices $w,g,p,q$ are distinct by~(F0) ($g$ is red in $\varphi$, $w$ is blue). So $\eta^c$ has at least four eligible vertices; by Lemma~\ref{lem:CF}(v) it is not critical, and by~\eqref{eq:P} it is pure. The vertex $g$ is eligible in $\eta^c$, and $(\eta^c)^g=\varphi^c$. Hence $\lab(\eta^c)=\lab(\varphi^c)=+$.

\emph{(F3) $\eta^b$ is pure and $\lab(\eta^b)=\lab(\varphi^b)$.} The vertex $b$ has red degree two in $\eta$ (its red neighbours $a,c$ are unchanged, as $g\not\sim b$ by~(F0)), so by~\eqref{eq:flip} flipping $b$ lowers the energy by one, and $\En(\eta^b)=\Ez$. In $\eta^b$ the vertex $d$ is red and eligible (red neighbours $c,e$), and $g$ is blue and eligible (blue neighbours $p,q$). By Lemma~\ref{lem:CF}(v), $\eta^b$ is not critical, so it is pure, and through its eligible child $(\eta^b)^g=\varphi^b$ it has label $\lab(\varphi^b)=-$.

\emph{(F4) $\eta^p$ is critical.} The vertex $p$ has blue degree two in $\eta$; after the flip its only red neighbour is $p''$, so $\En(\eta^p)=\Ez$. By~(F0), $p\notin N[\{b,c\}]$. Hence $c$ is eligible in $\eta^p$ and $p$ is eligible in $\eta^c$, so $\eta^{p,c}$ is an eligible child of both $\eta^p$ and $\eta^c$, and $\emptyset\ne\Td(\eta^{p,c})\subseteq\Td(\eta^p)\cap\Td(\eta^c)$ consists of positive states. In the same way $\eta^{p,b}$ is an eligible child of both $\eta^p$ and $\eta^b$, so $\Td(\eta^p)$ contains negative states. Thus $\eta^p$ is mixed of energy $\Ez$, that is, critical.

\emph{(F5) Contradiction.} In $\eta^p$ the vertex $c$ is red with red neighbours $b$ and $d$. The vertex $q$ is blue with blue neighbours $g$ and $q'$: neither is $p$, because $q\not\sim p$, so the flip at $p$ does not change them. So $\eta^p$ is a critical state with eligible vertices of both colours, contrary to Lemma~\ref{lem:CF}(v).
\end{proof}

\begin{lemma}[New endpoints have type~I]\label{lem:newends}
Assume \Hyp, and let $\varphi$, $\alpha,\beta,\alpha',\beta'$ and $\psi=\varphi^{a,d}$ be as in Lemma~\ref{lem:transport}. In the critical star of $\psi$, the ports $\alpha'$ and $\beta'$ have type~I.
\end{lemma}

\begin{proof}
The critical star of $\psi$ has centre $a$, branches $\alpha,\beta,b$ and claw $K'=\{a,\alpha,\beta,b\}$; we write $H'=G-K'$, coloured by $\psi$. Let $K=\{c,b,d,w\}$, $H$ and the ports $a,e,t$ (red) and $x,y,w'$ (blue) be as in Section~\ref{sec:critical}, for $\varphi$. By symmetry we treat $\alpha'$. It is an endpoint of the blue long path of $\psi$, so its two neighbours $p,q$ other than $\alpha$ are red in $\psi$. They do not lie in $K'$: the vertices $a,\alpha,\beta$ are blue in $\psi$, and if $p=b$ (or $q=b$), then $\alpha'$ would be a blue neighbour of $b$ in $\psi$ other than $a$; as $N(b)=\{a,c,x\}$ and $c$ is red in $\psi$, this would give $\alpha'=x$; but $x$ is blue-isolated in $\varphi$ (Lemma~\ref{lem:CF}(iii)), whereas $\alpha'$ is blue-matched in $\varphi$, with partner $\alpha$ (Lemma~\ref{lem:transport}). Hence $p,q\in V(H')$. By Corollary~\ref{cor:types}(a) applied to $\psi$, the port $\alpha'$ has type~I or type~M. Suppose it has type~M: $p$ and $q$ are red-matched in $H'$, with partners $p'$ and $q'$ in $H'$.

\emph{(a) $\alpha$ and $\alpha'$ are body vertices of $K$.} The only blue vertex of $K$ in $\varphi$ is $w$, and $N(w)=\{c,w',t\}$ does not contain the red vertex $a$ ($a\ne c,t$ by Lemma~\ref{lem:thirdarm}); so $\alpha\ne w$. If $\alpha'=w$, then $\alpha=w'$ would be adjacent to $a$, contrary to Lemma~\ref{lem:cross} ($a=r_1$, $w'=b_3$). So $\alpha,\alpha'\in V(H)$, and $\alpha\alpha'$ is a blue edge of $H$. Every port is monochromatically isolated in $H$ (Lemma~\ref{lem:star}), so neither $\alpha$ nor $\alpha'$ is a port. In particular $\alpha$ is not a port, so its blue degree in $\varphi$ equals that in $H$, and $\alpha\alpha'$ is a blue edge component of $\varphi$.

\emph{(b) $p,p',q,q'$ are body vertices of $K$, and $pp'$, $qq'$ are red edge components of $\varphi$.} The vertex $p$ is adjacent to the body vertex $\alpha'$, so $p\notin K$. As $\psi$ and $\varphi$ differ only at $a$ and $d$, and $p\ne a$ ($a\in K'$) and $p\ne d$ ($d\in K$), $p$ is red in $\varphi$. The red ports of $K$ are $a$, $e$ and $t$, and $p\ne a$. In passing from $\varphi$ to $\psi$ only $a$ and $d$ are recoloured, both from red to blue, so red degrees do not increase; $e$ had the single red neighbour $d$, and $t$ had none (Lemma~\ref{lem:thirdarm}), so $e$ and $t$ are red-isolated in $\psi$. (Explicitly, $t\not\sim a,d$ and $e\not\sim a$, since $N(a)=\{b,\alpha,\beta\}$ and $N(d)=\{c,e,y\}$.) But $p$ has the red neighbour $p'$ in $\psi$. Hence $p$ is a body vertex. The same argument applies to $p'$ (adjacent to the body vertex $p$, red in $\psi$, in $H'$, not red-isolated in $\psi$), and to $q,q'$.

A body vertex of $K$ has no neighbour in $K$, so it is not adjacent to $b$ or $d$; and $p,p'\notin N(a)=\{b,\alpha,\beta\}$, since $p,p'$ are red in $\varphi$ and lie outside $K$. So the red neighbours of $p$ and $p'$ are the same in $\varphi$ and $\psi$. In $\psi$ the red degree of $p$ is one: in $H'$ its only red neighbour is $p'$, and of the vertices of $K'$, $a,\alpha,\beta$ are blue in $\psi$ and $b$ is not adjacent to $p$. The same holds for $p'$. Hence $pp'$ is a red edge component of $\varphi$, and likewise $qq'$.

\emph{(c) $p\not\sim q$.} By~(b), $p$ and $q$ are red-matched in $\psi$, and they are the two contacts of the endpoint $\alpha'$ of the blue long path of $\psi$. By Lemma~\ref{lem:partners} applied to $\psi$ with colours exchanged, they are not partners, so they are not adjacent, and $pp'\ne qq'$.

\emph{(d) Contradiction.} Let $\varphi_{\B}$ be any orbit state of the star of $\varphi$ with blue centre, for example $\varphi_{\B,1}$. It is critical with a blue long path (Theorem~\ref{thm:orbit}). The six vertices $\alpha,\alpha',p,p',q,q'$ are body vertices of $K$, so by Lemma~\ref{lem:body} their monochromatic components in $\varphi_{\B}$ are those in $\varphi$: $\alpha'\alpha$ is a blue edge component, the two red neighbours $p,q$ of $\alpha'$ are red-matched on the distinct edges $pp'$ and $qq'$, and $p\not\sim q$. This contradicts Lemma~\ref{lem:F}, applied to $\varphi_{\B}$ with $\kappa$ blue and $g=\alpha'$. Hence $\alpha'$ has type~I.
\end{proof}

\begin{theorem}[Polarized critical stars]\label{thm:polar}
Assume \Hyp. Every critical star has exactly one of the following type assignments:
\begin{itemize}
\item all three red ports have type~M and all three blue ports have type~I;
\item all three blue ports have type~M and all three red ports have type~I.
\end{itemize}
\end{theorem}

\begin{proof}
Suppose that the red port $r_i$ has type~M, and let $j,k$ be the other indices. In the orbit state $\varphi_1=\varphi_{\R,k}$ the red long path is $r_i-s_i-c-s_j-r_j$, and the blue neighbours $\alpha,\beta$ of $r_i$ are blue-matched (Corollary~\ref{cor:types}(b)). By Lemma~\ref{lem:transport}, $\psi=\varphi_1^{r_i,s_j}$ is critical, with centre $r_i$ and branches $\alpha,\beta,s_i$.

In the star of $\psi$, the old centre $c$ is a red port (adjacent to the branch $s_i$). Its two other neighbours $s_j,s_k$ are blue in $\psi$ and matched there to $b_j$ and $b_k$: indeed $s_j$ has the red neighbours $c,r_j$, and $b_j$ has no blue neighbour besides $s_j$, as its neighbours in $H$ are red and $b_j\not\sim r_i$ (Lemma~\ref{lem:cross}); the same holds for $s_k,b_k$. Also $b_j,b_k\notin\{\alpha,\beta\}$ by Lemma~\ref{lem:cross}. So $c$ has type~M in the star of $\psi$.

Pivot the centre $r_i$ of $\psi$ with its inner vertex $\alpha$ (Lemma~\ref{lem:pivot}): the state $\theta=\psi^{r_i,\alpha}=\varphi_1^{s_j,\alpha}$ is critical, in the same star as $\psi$, with red long path $c-s_i-r_i-\alpha-\rho_\alpha$, where $\rho_\alpha$ is the red neighbour of $\alpha$ other than $r_i$. Its endpoint $c$ has type~M, with blue contacts $s_j,s_k$ and partners $b_j,b_k$. Lemma~\ref{lem:transport} applied to $\theta$ at the endpoint $c$ gives the critical state
\[
\theta^{c,\alpha}=\varphi_1^{c,s_j}=\varphi_{\B,i},
\]
which belongs to the original orbit and has the blue long path $b_j-s_j-c-s_k-b_k$. By Lemma~\ref{lem:newends} (applied to $\theta$), $b_j$ and $b_k$ have type~I in the star of $\varphi_{\B,i}$, which is the original star with the original colouring of $H$. So $b_j$ and $b_k$ have type~I.

If some red port $r_m$ had type~I, then $m\ne j$ or $m\ne k$, and Lemma~\ref{lem:mixedI} would give a strong $3$-bisection. So all red ports have type~M. If some blue port had type~M, the same argument with colours exchanged would give two red ports of type~I. So all blue ports have type~I. If instead some blue port has type~M, the second assignment follows in the same way. By Lemma~\ref{lem:mixedI} some port has type~M, so one of the two cases occurs.
\end{proof}

\begin{corollary}[Independent ports]\label{cor:indep}
Assume \Hyp. No two ports of a critical star are adjacent.
\end{corollary}

\begin{proof}
Two ports of the same colour are not adjacent, because ports are monochromatically isolated in $H$. Ports $r_i,b_j$ with $i\ne j$ are not adjacent by Lemma~\ref{lem:cross}. An edge $r_ib_i$ would give both ports type~I (Corollary~\ref{cor:types}(c)), whereas by Theorem~\ref{thm:polar} one of them has type~M.
\end{proof}

\section{Closure of the critical centres}\label{sec:closure}

Throughout, $G$ satisfies \Hyp. Connectivity is used only in the final count (Section~\ref{subsec:finalcount}); Lemmas~\ref{lem:31}--\ref{lem:34} do not use it.

\subsection{The associated terminal colouring}
Let $\sigma$ be a critical state whose long path $a-b-c-d-e$ is red. Its \emph{associated terminal colouring} is $Q(\sigma)=\sigma^{b,d}$, obtained by reversing its two inner vertices. If $\sigma=\varphi_{\R,j}$ is a red-centred orbit state of a critical star, then $Q(\sigma)$ colours $c$ red, the three branches blue and $H$ as in the star; this does not depend on $j$, and we call it the associated terminal colouring of the star. By Lemma~\ref{lem:star} and Remark~\ref{rem:Hbisection}, $Q=Q(\varphi_{\R,j})$ is terminal, $c$ and the red ports are red-isolated in $Q$, each $s_ib_i$ is a blue edge component of $Q$, and
\begin{equation}\label{eq:Q}
|R_Q|=n/2-1,\qquad |B_Q|=n/2+1,\qquad \En(Q)=\Ez-2,
\end{equation}
the last because $s_i$ and then $s_k$ have red degree two when they are flipped.

By Theorem~\ref{thm:polar}, after exchanging the colour names if necessary, we fix a critical star $(K,H)$ whose red ports have type~M and whose blue ports have type~I, and we let $Q$ be its associated terminal colouring. Body vertices are as in Section~\ref{sec:critical}; since $Q$ agrees with the orbit states on $V(H)$, Lemma~\ref{lem:body} applies to $Q$. In $Q$ each blue port $b_i$ is matched to $s_i$, and its other two neighbours are red, red-isolated in $H$ (type~I) and body vertices (they are not ports by Corollary~\ref{cor:indep}, and not in $K$); hence they are red-isolated in $Q$.

\begin{definition*}[Admissible star]
Let $Q$ be fixed as above. A critical star is \emph{admissible} if its associated terminal colouring is $Q$, its red ports have type~M and its blue ports have type~I.
\end{definition*}

All results of this section hold for every admissible star, with the same $Q$; the star fixed above is admissible.

\begin{lemma}[Transport with fixed terminal colouring]\label{lem:31}
Each red port $r_i$ of an admissible star is the centre of an admissible star.
\end{lemma}

\begin{proof}
Let $\{i,j,k\}=\{1,2,3\}$ and $\varphi_1=\varphi_{\R,k}$, so that $Q=\varphi_1^{s_i,s_j}$. Let $\alpha,\beta$ be the blue neighbours of $r_i$, which are blue-matched since $r_i$ has type~M. As in the proof of Theorem~\ref{thm:polar}, $\theta=\varphi_1^{s_j,\alpha}$ is critical, with red long path $c-s_i-r_i-\alpha-\rho_\alpha$, centre $r_i$ and inner vertices $s_i$ and $\alpha$. Its associated terminal colouring is $\theta^{s_i,\alpha}=\varphi_1^{s_i,s_j}=Q$. In its star, the red port $c$ has the two blue neighbours $s_j,s_k$ outside the claw, matched to $b_j,b_k$, so $c$ has type~M (proof of Theorem~\ref{thm:polar}), and Theorem~\ref{thm:polar} gives red ports of type~M and blue ports of type~I.
\end{proof}

\subsection{Propagation beyond a blue port}
Fix an admissible star, a blue port $b_i$, and let $u,u'$ be the two red neighbours of $b_i$ other than $s_i$. They are body vertices and red-isolated in $Q$. If $v$ is a blue $Q$-matched neighbour of $u$, then $v$ has exactly two red neighbours, $u$ and another vertex $\rho(v)$, its \emph{far neighbour}.

\begin{lemma}\label{lem:32}
For every blue $Q$-matched neighbour $v$ of $u$, the far neighbour $\rho=\rho(v)$ is red-isolated in $Q$.
\end{lemma}

\begin{proof}
\emph{Case 0: $v$ is a blue port $b_k$} (this includes $v=b_i$). Then $v$ is not in $K$, since $u$ is a body vertex. The red neighbours of $v$ are its two neighbours in $H$, namely $u$ and $\rho$ (its neighbour $s_k$ is blue in $Q$). They are red-isolated in $H$ (type~I) and are body vertices (Corollary~\ref{cor:indep}), so they are red-isolated in $Q$.

\emph{Otherwise $v$ is a body vertex.} Suppose that $\rho$ is red-matched in $Q$, with partner $\rho'$, and let $z$ be the blue neighbour of $\rho$ other than $v$. Then:
\begin{itemize}
\item the $Q$-partner $v'$ of $v$ is a body vertex: the blue vertices of $K$ are the $s_k$, whose $Q$-partners are the ports $b_k$, and the blue ports are $Q$-matched to the $s_k$;
\item $\rho$ and $\rho'$ are body vertices: $c$ and the red ports are red-isolated in $Q$, and the other vertices of $K$ are blue;
\item $z$ is a body vertex: $z\notin K$ since $\rho$ is a body vertex, and if $z=b_k$ then $\rho$ would be a red neighbour in $H$ of a port of type~I, hence red-isolated in $Q$;
\item if $z$ is $Q$-matched, its partner $z'$ is a body vertex, as for $v'$.
\end{itemize}
There are three cases.

\emph{(i) $z$ is blue-matched in $Q$ and $z\ne v'$.} Let $\varphi$ be a red-centred orbit state; it is critical with a red long path. The vertices $\rho,\rho',v,v',z,z'$ are body vertices, so by Lemma~\ref{lem:body} their components in $\varphi$ are those in $Q$: $\rho\rho'$ is a red edge component, $v$ and $z$ are blue-matched (with partners $v'$ and $z'$), and $v\not\sim z$, because adjacent blue-matched vertices are partners and $z\ne v'$. The two blue neighbours of $\rho$ are $v$ and $z$. This contradicts Lemma~\ref{lem:F}, applied with $\kappa$ red, $g=\rho$, $p=v$ and $q=z$. (Explicitly: in $\eta=\varphi^{\rho}$, the vertex $v$ is blue with blue neighbours $v'$ and $\rho$; it is not adjacent to $c$ or to the inner vertices, so they commute with $v$; $\En(\eta^v)=\Ez$, since after the flip the only red neighbour of $v$ is $u$; and in $\eta^v$ the vertex $z$ is blue and eligible, with blue neighbours $\rho$ and $z'$, while $c$ is red and eligible.)

\emph{(ii) $z$ is blue-isolated in $Q$, or (iii) $z=v'$.} Let $\varphi=\varphi_{\R,j}$, with red long path $r_\ell-s_\ell-c-s_m-r_m$, $\{j,\ell,m\}=\{1,2,3\}$, and let $\eta=\varphi^\rho$, of energy $\Ez+1$. The vertex $\rho$ is not adjacent to the long path, which is unchanged in $\eta$. Besides it, $\eta$ has the blue component $v'-v-\rho-z$ (a $P_4$) in case~(ii), or the blue triangle $vv'\rho$ in case~(iii); these consist of body vertices. The state $\eta^c$ has energy $\Ez$ and also contains the blue path $c-s_j-b_j$, so it is not critical and is pure; its eligible child at $\rho$ is $\varphi^c$, so it is positive. The state $\eta^{s_\ell}$ has energy $\Ez$ and contains the red path $c-s_m-r_m$ besides the blue component of $\rho$, so it is not critical and is pure; through its eligible child $\varphi^{s_\ell}$ it is negative. The vertex $v$ is eligible in $\eta$ (blue neighbours $v'$ and $\rho$) and, being a body vertex, commutes with $c$ and $s_\ell$. Hence $\chi=\eta^v=\varphi^{\rho,v}$ has terminal descendants of both labels; its energy is $\Ez$, so it is critical.

In $\chi$ the vertices $s_\ell,c,s_m$ still have red degree two, so by Lemma~\ref{lem:CF}(v) they are the eligible vertices of $\chi$. The red ports $r_\ell,r_m$ are not among them, so by Lemma~\ref{lem:CF}(v) they have red degree at most one in $\chi$, hence exactly one (their red neighbours $s_\ell,s_m$). So the long path of $\chi$ is $r_\ell-s_\ell-c-s_m-r_m$, and the contact of its centre is $s_j$. So $\chi$ has the same claw $K$ and the same ports as $\varphi$, and its colouring of $H$ differs from that of $\varphi$ only at $\rho$ and $v$. In $\chi$ the red vertex $u$ has exactly one red neighbour, $v$, which lies in $H$. The red vertex $u'$ has no red neighbour: it was red-isolated in $Q$, and it is not adjacent to $v$, since $N(v)=\{u,v',\rho\}$, $u'\ne u$, $u'$ is red while $v'$ is blue, and $u'$ is $Q$-isolated while $\rho$ is $Q$-matched. So the blue port $b_i$ of the star of $\chi$ has one red-matched and one red-isolated neighbour in $H$, contrary to Corollary~\ref{cor:types}(a) for $\chi$. No recolouring is declared in cases~(ii) and~(iii).
\end{proof}

\begin{lemma}\label{lem:33}
All three neighbours of $u$ are blue-matched in $Q$.
\end{lemma}

\begin{proof}
The neighbours of $u$ are blue, since $u$ is red-isolated in $Q$; one of them is $b_i$, which is matched. All recolourings below are balanced by~\eqref{eq:Q}, and their components are disjoint because $u'$ is a body vertex and each of the vertices $z$, $z_1$, $z_2$ below is a blue isolate of $Q$. A neighbour of $u$ other than $b_i$ may be a blue port $b_k$ ($k\ne i$); the recolourings below remain valid in that case, $s_k$ becoming a blue isolate.

If the two neighbours of $u$ other than $b_i$ are blue-isolated, say $z_1$ and $z_2$, choose $j\ne i$ and consider $Q^{b_i,s_j,u}$. Its only red component of order three is $c-s_j-r_j$, its only blue component of order three is $z_1-u-z_2$, and the red edge $b_iu'$ is separate; this is a strong $3$-bisection [row~9].

Suppose now that the other neighbours are a blue isolate $z$ and a blue-matched vertex $v$. By Lemma~\ref{lem:32} the far neighbour $\rho=\rho(v)$ is red-isolated in $Q$. Since $u$ is a body vertex, $v\ne s_i$, so $b_i$ and $v$ are not partners. If $\rho\ne u'$, then in $Q^{b_i,v,u}$ the new red edges $b_iu'$ and $v\rho$ are disjoint and the new blue edge is $uz$; this is a balanced state with all components of order at most two, a strong $2$-bisection [row~10]. If $\rho=u'$, consider $Q^{v,s_i,u}$: its only red component of order three is $c-s_i-r_i$, its only blue one is $z-u-b_i$, and $vu'$ is a separate red edge; a strong $3$-bisection [row~11].
\end{proof}

\begin{lemma}[Promotion to a critical centre]\label{lem:34}
The vertex $u$ is the centre of an admissible star. The same holds for $u'$.
\end{lemma}

\begin{proof}
Write $N(u)=\{b_i,v_1,v_2\}$. By Lemmas~\ref{lem:33} and~\ref{lem:32}, all three are blue-matched in $Q$ and their far neighbours $u'$, $\rho_1=\rho(v_1)$ and $\rho_2=\rho(v_2)$ are red-isolated in $Q$. The partner $s_i$ of $b_i$ is not a neighbour of $u$, so the only possible pair of partners among the three neighbours is $\{v_1,v_2\}$.

First suppose that no two of $b_i,v_1,v_2$ are partners. For two of them, $p$ and $q$, the state $Q^{p,q}$ has energy $\Ez$ (each flip raises the energy by one) and $n/2+1$ red vertices. If $p$ and $q$ had the same far neighbour $\rho^*$, the red component of $Q^{p,q}$ containing $u$ would be the $4$-cycle $u\,p\,\rho^*q$, and the third neighbour $g$ of $u$ would still be blue-matched, with partner $g'$; then $Q^{p,q,u}$ is balanced, with the red path $p-\rho^*-q$ and the blue path $u-g-g'$ as its only long components, a strong $3$-bisection [row~12]. So $u'$, $\rho_1$ and $\rho_2$ are distinct.

Consequently $\sigma=Q^{b_i,v_1}$ has the red path $u'-b_i-u-v_1-\rho_1$ and otherwise only components of order at most two. The contacts of its inner vertices $b_i$ and $v_1$ are $s_i$ and the partner $v_1'$ of $v_1$, both now blue-isolated; the contact of its centre $u$ is $v_2$, still blue-matched. Flipping the centre gives a balanced state whose only long component is the blue path $u-v_2-v_2'$, so it is positive by Corollary~\ref{cor:onemark}. Flipping an inner vertex gives a balanced state whose only long component is a red $P_3$ ($u-v_1-\rho_1$ or $u'-b_i-u$), so it is negative. Hence $\sigma$ is mixed of energy $\Ez$, that is, critical, with centre $u$.

It remains to exclude the case that $v_1$ and $v_2$ are partners. In $Q^{b_i,v_1}$ the remaining blue neighbour $v_2$ of $u$ is then blue-isolated. If $\rho_1\ne u'$, the red component containing $u$ is the path $u'-b_i-u-v_1-\rho_1$, and flipping its centre $u$ gives a balanced state with all components of order at most two, a strong $2$-bisection [row~13]. Hence $\rho_1=u'$, and symmetrically $\rho_2=u'$. Then $u$ and $u'$ are both adjacent to $b_i,v_1,v_2$, there is the edge $v_1v_2$, and the only edge leaving these five vertices is $b_is_i$. Reverse all five colours in $Q$: the edge $v_1v_2$ becomes a red edge component, $u$ and $u'$ become blue-isolated, $b_i$ becomes red-isolated, and $s_i$ loses its partner and becomes blue-isolated. Three blue and two red vertices have changed colour, so the state is balanced with all components of order at most two, a strong $2$-bisection [row~14].

So the critical state is $\sigma=Q^{b_i,v_1}$, with centre $u$, red long path, and inner vertices $b_i,v_1$, so $Q(\sigma)=Q$. Its claw is $K^*=\{u,b_i,v_1,v_2\}$, and $s_i$ is one of its blue ports. The neighbours $c$ and $r_i$ of $s_i$ outside $K^*$ are red-isolated in $G-K^*$ coloured by $\sigma$: they were red-isolated in $Q$, and every new red incidence in $\sigma$ involves $b_i$ or $v_1$, which lie in $K^*$. So $s_i$ has type~I, and Theorem~\ref{thm:polar} shows that the star of $\sigma$ is admissible. Exchanging the roles of $u$ and $u'$ proves the last assertion.
\end{proof}

\subsection{Proof of Theorem~\ref{thm:main}}\label{subsec:finalcount}
\begin{proof}[Proof of Theorem~\ref{thm:main}]
Suppose first that $G$ is connected and has no strong $4$-bisection. By Lemma~\ref{lem:mixedexist}, $G$ has a critical state, hence a critical star (Section~\ref{sec:critical}), and by Theorem~\ref{thm:polar}, after exchanging colour names, an admissible star with associated terminal colouring $Q$. Let $\mathcal C$ be the set of centres of admissible stars; it is not empty. Every $c^*\in\mathcal C$ is red and red-isolated in $Q$, since $Q$ colours $c^*$ red and its three branches blue. Put $\mathcal N=N(\mathcal C)$. Every vertex of $\mathcal N$ is a branch of an admissible star, so it is blue and blue-matched in $Q$.

Let $c^*\in\mathcal C$, with branches $s_i^*$ and ports $r_i^*,b_i^*$. By Lemma~\ref{lem:31}, $r_i^*\in\mathcal C$. By Lemma~\ref{lem:34}, the two red neighbours of $b_i^*$ other than $s_i^*$ lie in $\mathcal C$, so $b_i^*\in\mathcal N$. Thus every vertex of $\mathcal N$ has its two red neighbours in $\mathcal C$ and its blue partner in $\mathcal N$, and every vertex of $\mathcal C$ has its three neighbours in $\mathcal N$. So no edge leaves $\mathcal C\cup\mathcal N$, and since $G$ is connected, $V(G)=\mathcal C\cup\mathcal N$, $R_Q=\mathcal C$ and $B_Q=\mathcal N$.

Counting the bichromatic edges of $Q$ from both sides gives $3|R_Q|=2|B_Q|$, and $|B_Q|-|R_Q|=2$ by~\eqref{eq:Q}. Hence $|R_Q|=4$, $|B_Q|=6$ and $n=10$. But a critical star already has ten distinct vertices, its centre, three branches and six ports, so these are all the vertices of $G$; then each port has its two neighbours outside $K$ among the other ports, contrary to Corollary~\ref{cor:indep}. This contradiction proves the theorem for connected graphs.

In general, every component of a cubic graph is a cubic graph, of even order. Choose a strong $4$-bisection $R_i\cup B_i$ of each component $G_i$. Then $R=\bigcup R_i$ and $B=\bigcup B_i$ form a bisection of $G$, and $G[R]=\bigcup G_i[R_i]\cong\bigcup G_i[B_i]=G[B]$ are linear forests with all paths of order at most four.
\end{proof}

\begin{corollary}\label{cor:onepath}
Every finite simple cubic graph admits a strong $4$-bisection in which each colour class has at most one component of order greater than two. Equivalently, $G[R]\cong G[B]\cong aP_1\sqcup bP_2\sqcup F$ for some $a,b\ge0$ and $F\in\{\varnothing,P_3,P_4\}$.
\end{corollary}

\begin{proof}
Suppose first that $G$ is connected, and assume, instead of~\Hyp, the weaker hypothesis that $G$ has no strong $4$-bisection with the additional property. We repeat Sections~\ref{sec:landscape}--\ref{sec:closure} under this hypothesis, keeping all definitions of Section~\ref{sec:prelim}; only the hypothesis to be contradicted changes. As recorded in Section~\ref{sec:audit}, the proof uses~\Hyp\ only to exclude the balanced recolourings of Table~\ref{tab:audit}; every other step is a purity, structure or counting argument. A balanced terminal state has no component of order greater than two, so it is still excluded; hence labels are defined, Corollary~\ref{cor:onemark} holds, and mixed and critical states exist as before (rows~1 and~3). For each of the other rows, the step of the proof that declares it names the monochromatic components of order at least three and shows that all others have order at most two. Rows~2, 6, 10, 13 and~14 have none. Rows~4, 5, 8, 9, 11 and~12 have exactly one $P_3$ in each colour. Row~7 has exactly one $P_4$ in each colour. So every recolouring of Table~\ref{tab:audit} has the additional property and is excluded by the weaker hypothesis, and the proof of Section~\ref{subsec:finalcount} gives a contradiction as before.

Now let $G$ be arbitrary, with components $G_1,\dots,G_m$. For each $i$ fix a bisection $\sigma_i$ of $G_i$ as in the connected case, and a terminal descendant $\tau_i$ of $\sigma_i$. In each colour of $\sigma_i$, mark the middle edge of the component $P_4$, or one edge of the component $P_3$, if there is one. The unmarked monochromatic edges form a matching, and at most one edge of each colour is marked, so Lemma~\ref{lem:marked}, which does not assume~\Hyp, gives $\bigl||R_{\tau_i}|-|V(G_i)|/2\bigr|\le1$. As $|V(G_i)|$ is even, $|R_{\tau_i}|-|B_{\tau_i}|\in\{-2,0,2\}$. Keep every balanced $\tau_i$, which is a strong $2$-bisection of $G_i$ by Lemma~\ref{lem:profile}(a), and pair the remaining indices, leaving at most one unpaired. Within a pair, reverse all colours of one member if both have the same imbalance; the two terminal colourings then form a balanced terminal colouring of the union of the two components, which is a strong $2$-bisection of that cubic graph by Lemma~\ref{lem:profile}(a). On the unpaired component, if any, use $\sigma_i$. The union of these colourings is a bisection of $G$, its two colour classes induce isomorphic linear forests, being unions of isomorphic pieces, and only the unpaired component can contribute a component of order greater than two, at most one in each colour.
\end{proof}

For connected bridgeless graphs other than the Petersen graph, Liu's theorem~\cite[Theorem~1.1 and Corollary~7.1]{liu-2026-exact-bisections} gives a $2$-bisection, which is a strong $2$-bisection by Lemma~\ref{lem:profile}(a), so Corollary~\ref{cor:onepath} holds with $F=\varnothing$.

\begin{question}\label{q:noP3}
Does every cubic graph have a strong $4$-bisection as in Corollary~\ref{cor:onepath} with $F\in\{\varnothing,P_4\}$, that is, with no component $P_3$ in either colour class?
\end{question}

\begin{remark}\label{rem:noP3}
Question~\ref{q:noP3} reduces to connected cubic graphs with a bridge. For a connected bridgeless graph other than the Petersen graph, Liu's theorem gives $F=\varnothing$, as just noted; for the Petersen graph, Theorem~\ref{thm:sharp} gives $F=P_4$; and for a disconnected graph, the pairing in the proof of Corollary~\ref{cor:onepath} uses the colouring of the connected case on at most one component. Hence a positive answer for connected graphs gives one for all cubic graphs. Cui's classification~\cite[Theorem~1.12]{cui-2026-no-2-bisection} further reduces the question to the two families $\mathcal F_3,\mathcal F_9$ of connected graphs with bridges and without a $2$-bisection; his Theorem~1.4, which allows $P_3$, does not by itself answer this question.

\computed\ The answer is positive for every connected cubic graph with at most $22$ vertices ($7{,}875{,}918$ graphs in the census of Section~\ref{subsec:census}). Indeed, the census gives a $2$-bisection for every such graph except the Petersen graph and $T_{000}$, and Theorem~\ref{thm:sharp} handles the former. For $T_{000}$, exhaustive enumeration in its archived graph6 labelling, with vertex $0$ red, gives $288$ bisections having no $P_3$ and at most one $P_4$ in each class; for example, the red set is $\{0,4,10,13,14,15,16,17,19,20,21\}$, using the labelling in \texttt{n22\_bstar3.g6}. The common profile for this witness is $5P_1\sqcup P_2\sqcup P_4$.

The available bridge-tree experiments yield additional positive examples: direct verification of archived graph and colouring pairs confirms $27{,}997$ input records (not necessarily distinct isomorphism classes) with $2$-bisections in the four families listed in the supplementary README, with orders up to $232$. The archived summary for the separate experiment with $30{,}000$ tree-of-blocks inputs of order at most $120$ also reports a $2$-bisection in every case, but the complete input and witness lists for that run are not in the archive. We do not treat that summary as an independently replayed check. The new checker and its log are in the supplementary directory \texttt{experiments/independent}.
\end{remark}

Corollary~\ref{cor:onepath} can be restated as follows: one can delete at most one vertex from each colour class, the same number from both, so that the remaining induced subgraphs are isomorphic unions of edges and isolated vertices. Indeed, delete an internal vertex of the red and of the blue component $F$ in corresponding positions; a $P_3$ leaves two isolated vertices and a $P_4$ an edge and an isolated vertex. By Theorem~\ref{thm:sharp}, the Petersen graph needs a component $F=P_4$, and so one deletion from each class. The pairing argument also gives a sufficient condition for $\Bs(G)\le2$: \emph{if the number of components of $G$ without a $2$-bisection is even, then $G$ has a strong $2$-bisection.} Indeed, take a $2$-bisection of every other component; on a component without a $2$-bisection the terminal colouring $\tau_i$ above is unbalanced, so every such component is paired.

\section{Sharpness: the Petersen graph}\label{sec:sharp}

\begin{theorem}\label{thm:sharp}
Every strong bisection of the Petersen graph induces $P_4+P_1$ in each colour class. In particular, the Petersen graph has no strong $3$-bisection, equivalently no $3$-bisection with isomorphic parts, and it has a strong $4$-bisection.
\end{theorem}

The two forms of the second assertion are equivalent because the Petersen graph has girth five, so every connected subgraph with at most three vertices is a path.

\begin{proof}[Proof of Theorem~\ref{thm:sharp}]
Let $P$ be the Petersen graph. It is strongly regular with parameters $(10,3,0,1)$: adjacent vertices have no common neighbour, and two distinct non-adjacent vertices have exactly one. Let $R\cup B$ be a bisection of $P$ and, for a vertex $v$, let $d_R(v)=|N(v)\cap R|$. Counting the pairs $(\{x,y\},v)$ with $x\ne y$ in $R$ and $v\in N(x)\cap N(y)$ in two ways gives
\begin{equation}\label{eq:petersen}
\binom{5}{2}-e(R)=\sum_{v\in V(P)}\binom{d_R(v)}{2}.
\end{equation}
Now let $R\cup B$ be a strong bisection, and let $p_k$ be the number of components of order $k$ of $P[R]\cong P[B]$, for $k\ge1$. Then $\sum_k kp_k=5$ and $e(R)=\sum_k(k-1)p_k$. On the right of~\eqref{eq:petersen}, a vertex $v\in R$ contributes one if it is an internal vertex of a red path and nothing otherwise, $\sum_{k\ge2}(k-2)p_k$ in total. A vertex $v\in B$ has $d_R(v)=3-d_B(v)$, so it contributes $3$ if it is blue-isolated, $1$ if it has blue degree one and $0$ if it has blue degree two; this is $3p_1+2\sum_{k\ge2}p_k$ in total, since every blue path with at least two vertices has two ends. Hence~\eqref{eq:petersen} becomes $10-\sum_{k\ge2}(k-1)p_k=\sum_{k\ge2}(k-2)p_k+3p_1+2\sum_{k\ge2}p_k$, that is,
\begin{equation}\label{eq:petersen2}
3p_1+\sum_{k\ge2}(2k-1)p_k=10.
\end{equation}
Subtracting $2\sum_k kp_k=10$ gives $p_1=\sum_{k\ge2}p_k$: there are as many isolated vertices as paths with at least two vertices. Hence $5=p_1+\sum_{k\ge2}kp_k\ge p_1+2\sum_{k\ge2}p_k=3p_1$, and $p_1\le1$. As $p_1=0$ would give no components at all, $p_1=1$, and the remaining four vertices form a single path. So every strong bisection of $P$ induces $P_4+P_1$ in each colour class. (For strong $3$-bisections, \eqref{eq:petersen2} reads $3(p_1+p_2)+5p_3=10$, which has no solution with $p_1+2p_2+3p_3=5$.) In particular $P$ has no strong $3$-bisection, and, as noted after Theorem~\ref{thm:sharp}, no $3$-bisection with isomorphic parts. On the other hand, with outer cycle $0\,1\,2\,3\,4$, spokes $\{i,i+5\}$ and inner cycle $5\,7\,9\,6\,8$, the red set $\{0,1,2,3,9\}$ induces $P_4+P_1$ (the path $0\,1\,2\,3$ and the vertex $9$), and the blue set $\{4,5,6,7,8\}$ induces $P_4+P_1$ (the path $7\,5\,8\,6$ and the vertex $4$); Figure~\ref{fig:petersen}(b) shows another example. So $\Bs(P)=4$. Together with Theorem~\ref{thm:main}, $\Bs(G)\le4$ for all cubic $G$.
\end{proof}

\begin{remark}[Why four and not three]\label{rem:why4}
Under the hypothesis that $G$ has no strong $3$-bisection, rows~1--6 of Table~\ref{tab:audit} remain valid, so Lemmas~\ref{lem:basic}--\ref{lem:marked}, Corollary~\ref{cor:onemark}, Lemmas~\ref{lem:CF}--\ref{lem:star}, Theorem~\ref{thm:orbit}, Lemma~\ref{lem:body} and Lemma~\ref{lem:F} still hold. The argument breaks at row~7, the endpoint observation, on which Lemma~\ref{lem:cross} and everything after it depend. It must break somewhere, since the Petersen graph has no strong $3$-bisection (Theorem~\ref{thm:sharp}), and it breaks exactly there: \computed\ in the Petersen graph every endpoint of every critical state is inhomogeneous, and the endpoint flip of Lemma~\ref{lem:endpoint} is a strong $4$-bisection with long components $P_4+P_4$ (Sections~\ref{subsec:example} and~\ref{subsec:landscapes}).
\end{remark}

\section{Regular graphs of higher degree}\label{sec:higher}

Call a bisection $V(G)=R\cup B$ \emph{isomorphic} if $G[R]\cong G[B]$. Feinsilber showed that for every $d\ge5$ there is a connected $d$-regular graph of even order without an isomorphic bisection~\cite[Theorem~4]{feinsilber-2026-regular-without-bisections}; more precisely, he gives one of every even order $n\ge2d^2+200$, and of every even order $n\ge4d+8$ when $d$ is even. His graphs attach a dense block of odd order ($K_{d+1}$ minus an edge for even $d$) to a sparse $d$-regular graph in which all triangles (and, for $d=5$, all induced $4$-cycles) lie in the block, and his key lemma~\cite[Lemma~1]{feinsilber-2026-regular-without-bisections} assumes $d\ge5$; the case $d=4$ is not covered there. The case $d\ge5$ of Corollary~\ref{cor:regular} below is Feinsilber's theorem, and we have no construction of our own for it. What this section adds is the case $d=4$: the graph $G_{12}$, the proof of Proposition~\ref{prop:4reg}, and the computations after Corollary~\ref{cor:regular}. Let $G_{12}$ be the graph on the vertex set $\{0,\dots,11\}$ with the $24$ edges
\begin{center}
$05,\ 06,\ 08,\ 09,\ 15,\ 16,\ 18,\ 1\,10,\ 27,\ 29,\ 2\,10,\ 2\,11,$\\ $37,\ 39,\ 3\,10,\ 3\,11,\ 47,\ 49,\ 4\,10,\ 4\,11,\ 56,\ 58,\ 68,\ 7\,11.$
\end{center}
It is connected and $4$-regular. Its graph6 code \texttt{K?BEHrEmBoFG} encodes exactly this labelled edge list, in the standard graph6 order of the vertices $0,\dots,11$.

\begin{proposition}\label{prop:4reg}
The graph $G_{12}$ has no isomorphic bisection.
\end{proposition}

\begin{proof}
Let $W=\{0,1,5,6,8\}$, $T=\{5,6,8\}$, $U=V(G_{12})\setminus W=X\cup Y$ with $X=\{2,3,4\}$ and $Y=\{7,9,10,11\}$. Then $G_{12}[W]$ is $K_5$ minus the edge $01$, and $T$ is a triangle all of whose neighbours lie in $W$; $X$ is independent and complete to $Y$; the only edge inside $Y$ is $7\,11$; and the only edges between $W$ and $U$ are $09$ and $1\,10$. We use three facts.
\begin{itemize}
\item[(F1)] \emph{Every triangle lies in $W$ or in $U$.} A triangle meeting both sets has two edges between them that share a vertex, but $09$ and $1\,10$ are disjoint.
\item[(F2)] \emph{The triangles in $U$ are exactly $\{7,11,x\}$, $x\in X$.} Such a triangle has at most one vertex in the independent set $X$, so it contains an edge inside $Y$, namely $7\,11$, and the common neighbours of $7$ and $11$ are the vertices of $X$.
\item[(F3)] \emph{The copies of $K_4$ are exactly $T\cup\{0\}$ and $T\cup\{1\}$.} By (F1) a $K_4$ lies in $W$ or in $U$. In $U$ it would contain two triangles $\{7,11,x\}$, $\{7,11,x'\}$ with $xx'$ an edge, which is impossible; in $W$ it avoids the non-edge $01$.
\end{itemize}
For $S\subseteq V(G_{12})$ let $t(S)$ be the number of triangles of $G_{12}[S]$, and let $t_U(S)$ be the number of those inside $U$; by (F2), $t_U(S)=|X\cap S|$ if $7,11\in S$ and $t_U(S)=0$ otherwise. In particular $t_U(R)$ and $t_U(B)$ are not both nonzero.

Suppose that $G_{12}[R]\cong G_{12}[B]$ with $|R|=|B|=6$. Since $|W|=5$, we may assume that $a=|R\cap W|\ge3$; then $|R\cap U|=6-a$ and $|B\cap U|=a+1$.

\emph{Case $a=5$.} $R\supseteq T\cup\{0\}$ contains a $K_4$ and $B\subseteq U$ does not, by (F3).

\emph{Case $a=4$.} If $T\subseteq R$, then $R$ also contains $0$ or $1$, so $G_{12}[R]$ contains a $K_4$, while $B\cap W$ is a single vertex and $G_{12}[B]$ has no $K_4$ by (F3). Otherwise $R\cap W=\{0,1,s,s'\}$ and $B\cap W=\{s''\}$ with $T=\{s,s',s''\}$. All neighbours of $s''$ lie in $R$, so $s''$ is isolated in $G_{12}[B]$, and $G_{12}[R]$ has an isolated vertex $u$. Since $0\,s\,1$ is a path and $ss'$ an edge, and $9\sim0$, $10\sim1$, we have $u\in R\cap U\setminus\{9,10\}$. The triangles $\{0,s,s'\}$ and $\{1,s,s'\}$ give $t(R)\ge2$, while $t(B)=t_U(B)$ by (F1). Hence $t_U(B)\ge2$, so $7,11\in B$ and $|X\cap B|\ge2$. Thus $u\in X$ and $X\cap R=\{u\}$, so the second vertex of $R\cap U$, which is not in $X\cup\{7,11\}$, lies in $\{9,10\}$ and is adjacent to $u$, a contradiction.

\emph{Case $a=3$.} Here $|R\cap U|=3$, $|B\cap U|=4$ and $|R\cap T|\in\{1,2,3\}$.

\emph{(i) $R\cap W=T$.} By (F1), $t(R)=1+t_U(R)$ and $t(B)=t_U(B)$, because $01$ is not an edge. So $t_U(B)\ge1$, hence $t_U(R)=0$ and $t_U(B)=1$: $B\cap U=\{7,11,x,y\}$ with $x\in X$ and $y\in\{9,10\}$. The other vertex $w$ of $\{9,10\}$ lies in $R$. In $G_{12}[B]$, the only possible neighbour of $0$ is $9$ and that of $1$ is $10$, so $0$ or $1$ is isolated. But $G_{12}[R]$ is the triangle $T$ together with a path $x_1\,w\,x_2$, where $X\setminus\{x\}=\{x_1,x_2\}$, and has no isolated vertex.

\emph{(ii) $R\cap W=\{0,1,s\}$ with $s\in T$.} The two vertices of $B\cap T$ are adjacent and all their other neighbours lie in $R$, so they form a component of order two of $G_{12}[B]$. Hence $G_{12}[R]$ has a component $\{p,q\}$ of order two. As $0\,s\,1$ is a path, $p,q\in R\cap U$, and as $9\sim0$, $10\sim1$, neither is $9$ or $10$; so $pq$ is $7\,11$ or $xy$ with $x\in X$, $y\in\{7,11\}$. The third vertex $s_0$ of $R\cap U$ is adjacent to neither $p$ nor $q$. If $pq=xy$, this fails both for $s_0\in X$ (adjacent to $y$) and for $s_0\in Y$ (adjacent to $x$). So $pq=7\,11$ and $s_0\in\{9,10\}$. Then $G_{12}[R]$ is a path on four vertices plus an edge, with maximum degree two, while $B=(T\setminus\{s\})\cup X\cup\{s_0'\}$, where $\{s_0,s_0'\}=\{9,10\}$, induces $K_2+K_{1,3}$, with maximum degree three.

\emph{(iii) $R\cap W=\{s,s',z\}$ with $s,s'\in T$ and $z\in\{0,1\}$.} Let $B\cap W=\{s'',z'\}$, and for $c\in\{0,1\}$ let $n(c)$ be its neighbour in $U$, so $n(0)=9$ and $n(1)=10$. As in~(i), $t(R)=1+t_U(R)$ and $t(B)=t_U(B)$, so $B\cap U=\{7,11,x,y\}$ with $x\in X$, $y\in\{9,10\}$, and $R\cap U=\{x_1,x_2,w\}$ with $\{x,x_1,x_2\}=X$ and $\{y,w\}=\{9,10\}$. The edges of $G_{12}[R]$ are those of the triangle $s\,s'\,z$, the edges $wx_1$ and $wx_2$, and $zw$ if $w=n(z)$. The edges of $G_{12}[B]$ are $s''z'$, those of the triangle $7\,11\,x$, the edge $xy$, and $z'y$ if $y=n(z')$; and $w=n(z)$ if and only if $y=n(z')$. If $w=n(z)$, the degree sequences are $(3,3,2,2,1,1)$ for $R$ and $(3,2,2,2,2,1)$ for $B$. If $w\ne n(z)$, the components of $G_{12}[R]$ have orders $3,3$ and those of $G_{12}[B]$ have orders $4,2$.

Every case gives a contradiction.
\end{proof}

\begin{corollary}\label{cor:regular}
Fix a nonnegative integer $d$. Every $d$-regular graph of even order has an isomorphic bisection if and only if $d\le3$. More precisely, for every $d\ge4$ there is a connected $d$-regular graph of even order with no isomorphic bisection; for $d\ge5$ this is due to Feinsilber~\cite[Theorem~4]{feinsilber-2026-regular-without-bisections}.
\end{corollary}

\begin{proof}
For $d=0$ any bisection is isomorphic, and for $d=1$ one may put one end of each edge in each class. For $d=2$ the graph is a disjoint union of cycles, with an even number of odd cycles; colour each even cycle alternately, and pair the odd cycles, colouring each alternately except for one monochromatic edge, which is red in one cycle of the pair and blue in the other. Both classes then induce a matching with the same number of edges plus isolated vertices, and they have the same size. For $d=3$ this is Ando's conjecture (Corollary~\ref{cor:answers}). For $d=4$ take $G_{12}$ (Proposition~\ref{prop:4reg}), and for $d\ge5$ use~\cite[Theorem~4]{feinsilber-2026-regular-without-bisections}.
\end{proof}

\computed\ The graph $G_{12}$ is the smallest connected example: among the connected $4$-regular graphs of even order at most $12$ (generated by \texttt{geng -c -d4 -D4}~\cite{mckay-2014-practical-graph-isomorphism}; there are $1$, $6$, $59$ and $1544$ of them on $6$, $8$, $10$ and $12$ vertices), an exhaustive check of all bisections shows that $G_{12}$ is the only one without an isomorphic bisection. Without connectivity, the order $12$ is still the smallest possible. A component of a $4$-regular graph has at least five vertices, so the only disconnected $4$-regular graph of order at most $10$ is $K_5\sqcup K_5$. It has an isomorphic bisection: put one copy of $K_5$ in each class. Order $12$, however, does not single out $G_{12}$ among all $4$-regular graphs. The disjoint union of the octahedron with itself has an isomorphic bisection. The two graphs $K_5\sqcup H$, where $H$ is one of the two $4$-regular graphs on seven vertices, have none.

\begin{remark}\label{rem:feinsilber}
The graph $G_{12}$ was found by this exhaustive search, but it has the same shape as Feinsilber's construction for even $d$~\cite[proof of Theorem~4]{feinsilber-2026-regular-without-bisections}. Let $H_7$ be the $4$-regular graph obtained from $K_{3,4}$, with parts $X$ and $Y$ as in the proof of Proposition~\ref{prop:4reg}, by adding the perfect matching $\{7\,11,\ 9\,10\}$ of $Y$. Then $G_{12}$ arises from $H_7$ by deleting the edge $9\,10$, adding the block $G_{12}[W]=K_5-01$ and adding the edges $09$ and $1\,10$; Feinsilber does the same with $K_{d+1}$ minus an edge and a triangle-free circulant. For $d=4$ his argument does not apply as stated: his Lemma~1 assumes $d\ge5$, and the auxiliary graph $H_7$ has the triangles $\{7,11,x\}$, $x\in X$, outside the block. The proof of Proposition~\ref{prop:4reg} handles these triangles through (F2) and~(F3).
\end{remark}

\section{An algorithm}\label{sec:algo}

The proof of Theorem~\ref{thm:main} works with a mixed state of minimum energy among all mixed states, and such a state cannot be found by inspecting states one at a time. In this section we prove Theorem~\ref{thm:algo} by replacing the global minimum with a local certificate. We do not assume \Hyp. The algorithm follows the proof of Sections~\ref{sec:critical}--\ref{sec:closure}. Whenever the proof uses that a state of energy at most $\Ez$ is pure, the algorithm checks the corresponding claim by computing descents. A failed check yields a strong $4$-bisection or an M-object of lower energy, from which the algorithm starts again. Since the energy is at most $3n/2$, this happens at most $3n/2$ times. We write $\Star{X}$ for the procedure that replaces a result $\mathrm X$ of Sections~\ref{sec:critical}--\ref{sec:closure}; the names are those of Table~\ref{tab:starred}.

\subsection{Descents and certificates}\label{subsec:cert}
Fix the following \emph{descent} $D$. Given a state $\sigma$, it puts the eligible vertices on a stack in increasing order of index, in time $O(n)$. It then repeatedly pops a vertex, flips it if it is still eligible, and in that case pushes the flipped vertex and its three neighbours, the only vertices whose monochromatic degree has changed. It stops at a terminal state $D(\sigma)$. By~\eqref{eq:flip} it makes at most $\En(\sigma)\le 3n/2$ flips, so it runs in time $O(n)$. Fix the vertex order throughout and break any remaining ties by this order, including choices of components, ports and eligible children. Start from the all-red colouring when an arbitrary starting state is needed. The descent $D$ is deterministic and commutes with colour reversal, since eligibility and the stack operations depend only on whether adjacent colours agree.

A \emph{certificate} at $\sigma$ is an explicit sequence of eligible flips that leads from $\sigma$ to a terminal state $\tau$. If $\tau$ is balanced, it is a strong $2$-bisection by Lemma~\ref{lem:profile}(a) [row~1], and the algorithm outputs it; this test is made for every certificate that the algorithm computes, and we do not repeat it. Otherwise the certificate has the \emph{sign} $+$ if $|R_\tau|>n/2$ and $-$ if $|R_\tau|<n/2$. We write $\ell(\sigma)$ for the sign of the certificate given by the descent from $\sigma$, and call the computation of $\ell(\sigma)$ the computation of one certificate; it takes time $O(n)$.

\begin{definition*}
An \emph{M-object} is a state $\sigma$ together with certificates at $\sigma$ of both signs; its \emph{level} is $\En(\sigma)$. A state $\sigma$ is \emph{normal} if it has eligible vertices $u,v$ with $\ell(\sigma^u)=+$ and $\ell(\sigma^v)=-$; then $\sigma$, with the certificates $u\cdot D(\sigma^u)$ and $v\cdot D(\sigma^v)$, is an M-object.
\end{definition*}

Under \Hyp\ every M-object is mixed. An M-object is not terminal, since the only certificate at a terminal state is the empty one, so its level lies in $[2,3n/2]$. In each analysis round the algorithm holds a normal state $\varphi$, and $h=\En(\varphi)$ is the \emph{current level}. A procedure \emph{returns} if it outputs a bisection of the form in Corollary~\ref{cor:onepath} (OUTPUT), or if it produces an M-object of level less than $h$ (LOWER).

\begin{lemma}[Normalisation]\label{lem:normal}
Let $\sigma$ be an M-object. With at most two further certificates one obtains OUTPUT, an M-object of level less than $\En(\sigma)$, or the conclusion that $\sigma$ is normal.
\end{lemma}

\begin{proof}
Let $u_+$ and $u_-$ be the first flips of the two certificates $C_+$ and $C_-$. If $u_+=u_-$, the remainders of $C_+$ and $C_-$ are certificates of both signs at $\sigma^{u_+}$. Otherwise compute $\ell(\sigma^{u_+})$. If it is $-$, then $\sigma^{u_+}$, with the remainder of $C_+$ and its own descent, is an M-object. Otherwise compute $\ell(\sigma^{u_-})$. If it is $+$, the same holds for $\sigma^{u_-}$; if it is $-$, then $\sigma$ is normal. Whenever the procedure returns a new M-object, its level is less than $\En(\sigma)$.
\end{proof}

\begin{lemma}[Inheritance]\label{lem:inherit}
Let $Y$ be obtained from $\sigma$ by an explicit sequence $S$ of eligible flips. If $\ell(Y)\ne\ell(\sigma)$, then $\sigma$, with the certificates $D(\sigma)$ and $S\cdot D(Y)$, is an M-object. Consequently, if $\sigma$ and $\sigma'$ have an explicit common descendant $Z$ and $\ell(\sigma)\ne\ell(\sigma')$, then comparing $\ell(Z)$ with $\ell(\sigma)$ and $\ell(\sigma')$ makes one of $\sigma,\sigma'$ an M-object.
\end{lemma}

\begin{proof}
Both sequences are certificates at $\sigma$, and their signs differ. For the second assertion, $\ell(Z)$ differs from one of $\ell(\sigma)$ and $\ell(\sigma')$.
\end{proof}

\begin{lemma}[Certified signs]\label{lem:certsign}
Let $\sigma$ satisfy the hypothesis of Corollary~\ref{cor:onemark}(a), without assuming \Hyp. Then every certificate at $\sigma$ has sign $-$ or ends at a balanced terminal state [row~3]. The same holds for Corollary~\ref{cor:onemark}(b) and the sign $+$.
\end{lemma}

\begin{proof}
The proof of Lemma~\ref{lem:marked} does not use \Hyp, and it bounds $|R_\tau|$ for every terminal descendant $\tau$, so in particular for the end of every certificate. The bound $|R_\tau|\le n/2$ is the one in the proof of Corollary~\ref{cor:onemark}.
\end{proof}

We then call $\sigma$ \emph{certified negative} (or \emph{certified positive}); this constrains the sign of any unbalanced terminal outcome. Whenever a value of $\ell$ is needed, including at the ends of a chain or to certify normality, run $D$ unless the value is already known. Output a balanced terminal outcome immediately. Only after this test may the sign constraint be used as an equality for $\ell$.

\begin{lemma}[Chains]\label{lem:chain}
Let $P_1,P_2,P_3$ be states of energy $h$, and let $Y_0,\dots,Y_3$ be states such that $Y_{i-1}$ and $Y_i$ are eligible children of $P_i$ for $i=1,2,3$, with $\ell(Y_0)=+$ and $\ell(Y_3)=-$. Computing $\ell(Y_1)$ and $\ell(Y_2)$ gives the first $i$ with $\ell(Y_{i-1})\ne\ell(Y_i)$, and then $P_i$ is a normal state of level $h$.
\end{lemma}

The proof is immediate.

\begin{lemma}[Start]\label{lem:start}
With $O(\log n)$ certificates one obtains OUTPUT or an M-object.
\end{lemma}

\begin{proof}
Let $\tau=D(\sigma_0)$ for any state $\sigma_0$; if $\tau$ is balanced, output it. Otherwise let $\bar\tau$ be $\tau$ with all colours reversed. It is terminal, and $\ell(\bar\tau)=-\ell(\tau)$. Recolour the vertices one at a time to obtain a path $\tau=\sigma'_0,\sigma'_1,\dots,\sigma'_n=\bar\tau$ in the hypercube. Binary search with $O(\log n)$ certificates gives an $i$ with $\ell(\sigma'_i)\ne\ell(\sigma'_{i+1})$; it needs no monotonicity, only that the two ends of the current interval have opposite values of $\ell$. The two states differ at one vertex $v$, which by~\eqref{eq:flip} is eligible in exactly one of them; call it $P$. Then $P$, with the certificates $D(P)$ and $v\cdot D(P^v)$, is an M-object.
\end{proof}

\subsection{Translation of the proof}\label{subsec:translate}
In a \emph{round}, the algorithm runs a procedure $\textsc{Analyze}(\varphi)$ on the current normal state $\varphi$. It follows Sections~\ref{sec:critical}--\ref{sec:closure}, reading ``critical state'' as ``normal state of level $h$ on which $\Star{CF}$ has run without returning''. The proof uses the minimality of $\Ez$ in five ways, and each is replaced as follows.
\begin{enumerate}
\item[(T1)] \emph{Purity below $\Ez$}: a state of energy less than $\Ez$ has the label of an explicit descendant, or of a state with which it has an explicit common descendant. The algorithm computes both values of $\ell$; a mismatch is LOWER by Lemma~\ref{lem:inherit}, since both states have energy less than $h$.
\item[(T2)] \emph{Corollary~\ref{cor:onemark}}: the state is certified (Lemma~\ref{lem:certsign}), and the bound itself costs no descent. Evaluate signs as specified after Lemma~\ref{lem:certsign}.
\item[(T3)] \emph{Hypothesis~\Hyp}: a recolouring declared in Table~\ref{tab:audit} to be a strong bisection is output. Its structural preconditions have been established by the procedures already run, so it is one by Lemma~\ref{lem:profile}.
\item[(T4)] \emph{A state $P$ of energy $\Ez$ that is not of critical form is pure.} In every instance (Lemmas~\ref{lem:partners}, \ref{lem:transport}, \ref{lem:F} and~\ref{lem:32}(ii)(iii)) the proof then uses only that two named eligible children of $P$ have equal labels, and $P$ is a parent in a chain as in Lemma~\ref{lem:chain} whose ends are certified with opposite signs. The algorithm evaluates the chain. If it breaks at $P$, then $P$ is a normal state of level $h$ that violates one of the conclusions (i), (iii) or~(v) of Lemma~\ref{lem:CF}, as the proof shows; so $\Star{CF}(P)$ returns, since otherwise it would establish these conclusions.
\item[(T5)] \emph{A mixed state of energy $\Ez$ is critical.} The proof exhibits two eligible children with opposite labels, by (T1), (T2) and~(T4). The algorithm evaluates them: either the state is normal of level $h$, or a check fails and the procedure returns.
\end{enumerate}
Every contradiction in Sections~\ref{sec:critical}--\ref{sec:closure} is derived from finitely many label claims of these kinds, together with structural facts. The algorithm evaluates every claim on the single function $\ell$. If all of them held, $\ell$ would take two values at one state, or a certified state would have a certificate of the wrong sign, and neither is possible. So some claim fails, and a failed claim gives OUTPUT or LOWER. Moreover, $\Star{CF}$ computes only the values of $\ell$ on states of energy less than $h$ and tests recolourings; it never calls a procedure at level $h$. Within a local call, first obtain the critical form, then the orbit and port types for each star whose types are used. In particular run $\Star{Orbit}$ and $\Star{Types}$ on a transported star before using its types. The proof of $\Star{Polar}$ uses transport and $\Star{Newends}$, neither of which calls $\Star{Polar}$ on the new star. The latter uses only orbit and type checks, $\Star{Partners}$ and $\Star{F}$ besides structural tests. At a break in a chain the procedure runs $\Star{CF}$ on the parent, and in $\Star{32}$ then $\Star{Orbit}$ and $\Star{Types}$ on it (Section~\ref{subsec:starred}); none of these runs a chain at a new star. Thus these local checks have bounded depth. Propagation to further centres is handled by the queue below.

\subsection{The starred procedures}\label{subsec:starred}
Each result $\mathrm X$ of Sections~\ref{sec:critical}--\ref{sec:farflip} asserts a structural property of a critical state, or that a named state is critical. Its starred version $\Star{X}$, applied to a normal state of level $h$ on which the procedures for the results used in the proof of $\mathrm X$ have run, either returns or establishes this property (respectively, that the named state is normal of level $h$). Table~\ref{tab:starred} lists the procedures; Table~\ref{tab:minuse} in the Supplementary material lists every use of minimality, purity or \Hyp\ in Sections~\ref{sec:landscape}--\ref{sec:closure} with its replacement.

\emph{The critical form.} Let $\varphi$ be normal of level $h$, with set $L$ of eligible vertices. $\Star{CF}(\varphi)$ computes $\ell(\varphi^u)$ for all $u\in L$, which gives the classes $L^+$ and $L^-$ of Step~1 of the proof of Lemma~\ref{lem:CF}; both are non-empty by normality. In Step~2, if $u\in L^+$ and $v\in L^-$ commute, or both have monochromatic degree three, it computes $\ell(\varphi^{u,v})$, and Lemma~\ref{lem:inherit} makes $\varphi^u$ or $\varphi^v$ an M-object of level less than $h$. In Step~3, for degrees $(3,2)$, it compares $\ell(\varphi^{v,u})$ with $\ell(\varphi^v)$ and with $\ell(\varphi^u)$ along the descent $\varphi^v\to\varphi^{v,u}\to\varphi^u$, with the same result. Step~4 is structural. In Step~5, Lemma~\ref{lem:marked} bounds the ends of all certificates, and $\varphi$ has certificates of both signs; so $C\ne P_4$ and $|R_\varphi|=n/2+1$, with no computation. In Step~6, row~2 is tested; if it fails, every child is certified positive, which contradicts $L^-\ne\emptyset$, so the triangle does not occur. In Step~7, row~4 is tested; otherwise $\varphi^{u_i,u_{i+2}}$ is certified negative, and comparing it with $\ell(\varphi^{u_i})$ gives LOWER or $\ell(\varphi^{u_i})=-$ for all $i$, which contradicts $L^+\ne\emptyset$. In Step~8, rows~5 and~6 are tested; otherwise (i)--(v) hold, with~(iv) in the form ``$\varphi^b,\varphi^d$ are certified negative and $\varphi^c$ is certified positive''. The cost is $|L|+O(1)$ certificates.

\emph{Chains at level $h$.} The four instances of (T4) are the following; in each, the parents are the states of energy $h$ named in the proof, and the ends are certified by $\Star{CF}(\varphi)$.
\begin{itemize}
\item $\Star{Partners}$ and $\Star{Transport}$ (for the endpoint $a$, $\eta=\varphi^a$): the chain $[\varphi^c,\eta^{c,\alpha},\eta^{\alpha,d},\varphi^d]$ with parents $\eta^c,\eta^\alpha,\eta^d$. In Lemma~\ref{lem:partners} all three parents violate~(i) or~(iii), so $\Star{Partners}$ always returns. In Lemma~\ref{lem:transport} the parents $\eta^c$ and $\eta^\alpha$ violate~(i); a break at $\eta^d$ makes $\psi=\eta^d$ normal of level $h$, and $\Star{CF}(\psi)$ gives its long path $\alpha'-\alpha-a-\beta-\beta'$ or returns.
\item $\Star{F}$ ($\eta=\varphi^g$): the chain $[\varphi^c,\eta^{c,p},\eta^{p,b},\varphi^b]$ with parents $\eta^c,\eta^p,\eta^b$, all of which violate~(v) by~(F2)--(F5). So $\Star{F}$ always returns.
\item $\Star{32}$, cases~(ii) and~(iii) ($\eta=\varphi^\rho$): the chain $[\varphi^c,\eta^{c,v},\eta^{v,s_\ell},\varphi^{s_\ell}]$ with parents $\eta^c,\chi=\eta^v,\eta^{s_\ell}$. The parents $\eta^c$ and $\eta^{s_\ell}$ violate~(i). A break at $\chi$ makes $\chi$ normal of level $h$; then $\Star{CF}(\chi)$ gives its long path, and then $\Star{Orbit}(\chi)$ and $\Star{Types}(\chi)$ return, the latter by row~$7$ at the orbit state of $\chi$ in which $b_i$ is an endpoint. So $\Star{32}$ always returns in these cases.
\end{itemize}
\subsection{The closure search}\label{subsec:closuresearch}
After $\Star{CF}$, $\Star{Orbit}$, $\Star{Types}$ and $\Star{Polar}$ have run on $\varphi$, the algorithm exchanges the colour names if necessary, so that the red ports of the star of $\varphi$ have type~M and its blue ports type~I, and computes the associated terminal colouring $Q$ of Section~\ref{sec:closure}. It is explicit, and $\En(Q)=h-2$ by~\eqref{eq:Q}, a structural fact. An \emph{admissible star} is now the star of a normal state of level $h$ on which $\Star{CF}$, $\Star{Orbit}$ and $\Star{Polar}$ have run, with associated terminal colouring $Q$, red ports of type~M and blue ports of type~I. Every orbit state of an admissible star is obtained from $Q$ by recolouring two vertices of the claw: two branches for the three red-centred orbit states, and the centre and one branch for the three blue-centred ones; all six are normal at level $h$ and have passed $\Star{CF}$, as verified by $\Star{Orbit}$. An admissible star is determined by its centre, since its branches are the neighbours of the centre and its orbit states are determined by $Q$.

The search keeps a queue of admissible stars, starting with the star of $\varphi$. For each star in the queue it runs $\Star{31}$ at the three red ports, and $\Star{34}$ (with $\Star{32}$ and $\Star{33}$) at the two red neighbours in $H$ of each of the three blue ports. Each call returns or produces an admissible star with a new or known centre, and stars with new centres are added to the queue. As centres are distinct vertices, at most $n$ stars are processed, each with $O(1)$ calls.

Suppose that the queue empties without a return, and let $\mathcal C$ be the set of centres found. Then every fact used in the proof of Theorem~\ref{thm:main} in Section~\ref{subsec:finalcount} holds for the explicit graph $G$, colouring $Q$ and set $\mathcal C$: $\mathcal C\ne\emptyset$; every centre is red-isolated in $Q$; for every star found, its red ports and the red neighbours of its blue ports lie in $\mathcal C$; $G$ is connected; \eqref{eq:Q} holds; and the ports of the first star are independent, by $\Star{Types}$ and $\Star{Polar}$. The count of Section~\ref{subsec:finalcount} then gives a contradiction, so this case does not occur. For definiteness, the algorithm halts there with an assertion failure; by the count, this line is never executed. Hence $\textsc{Analyze}(\varphi)$ always returns.

\subsection{Proof of Theorem~\ref{thm:algo}}\label{subsec:algoproof}
\emph{The algorithm.} If $G$ is disconnected, run the connected algorithm on each component, retaining its output. Compute one additional terminal descent from each retained bisection and combine the results by the pairing rule in Corollary~\ref{cor:onepath}. Each extra descent is on its own component. This adds $O(n)$ time in total and preserves the bounds on the number and length of descents, since $\sum_i |V(G_i)|^j\le n^j$ for $j=2,3$. For connected $G$:
\begin{enumerate}
\item obtain OUTPUT or an M-object by Lemma~\ref{lem:start};
\item given an M-object, apply Lemma~\ref{lem:normal} until it gives OUTPUT or a normal state $\varphi$;
\item run $\textsc{Analyze}(\varphi)$: on OUTPUT stop, and on LOWER return to step~2 with the M-object produced.
\end{enumerate}

\emph{Correctness.} For a connected input, every output is a balanced terminal state (rows~1 and~3 of Table~\ref{tab:audit}), which is a strong $2$-bisection by Lemma~\ref{lem:profile}(a), or a recolouring of rows~2 and~4--14, applied to a state computed by the algorithm. Its structural preconditions have been established by the starred procedures that precede it, so it is a strong $k$-bisection with $k\le4$, exactly as in Table~\ref{tab:audit}: by Lemma~\ref{lem:profile}(a) for rows~2, 6, 10, 13 and~14, whose monochromatic components all have order at most two, and by Lemma~\ref{lem:profile}(b) for the other rows. The row classification in Corollary~\ref{cor:onepath} gives the extra restriction on both forests. For disconnected inputs the pairing argument proves the same restriction. As a safeguard, the algorithm checks the output, including this restriction, directly in time $O(n)$ and halts with an assertion failure if the check fails; by the above, this never happens.

\emph{Termination.} Each LOWER has level less than $h$, and Lemma~\ref{lem:normal} never raises the level, so successive normal states $\varphi$ have strictly decreasing levels. Levels are integers in $[2,3n/2]$, so there are at most $3n/2$ rounds, and each round returns by Section~\ref{subsec:closuresearch}.

\emph{Cost.} In a round, $\Star{CF}(\varphi)$ computes at most $|L|+O(1)\le n+O(1)$ certificates; its test of the pairs in $L^+\times L^-$ takes time $O(n)$, since a vertex fails to commute only with its neighbours. For each vertex of $L^+$ it suffices to inspect the first four vertices of $L^-$, or all of them if fewer. Among four at least one commutes, in which case the procedure returns immediately. If none commute across the classes, both classes have size at most three. Every other state examined in the round is obtained by $O(1)$ recolourings from a \emph{reference state}: from $\varphi$ until $Q$ is known, and from $Q$ afterwards, since every orbit state of an admissible star differs from $Q$ at exactly two vertices of its claw (Section~\ref{subsec:closuresearch}). After $\Star{CF}(\varphi)$, the state $\varphi$ has exactly three eligible vertices, and $Q$ has none. A recolouring changes the eligibility only of the recoloured vertex and its three neighbours, so a state at Hamming distance $k$ from the reference state has at most $3+4k$ eligible vertices, and every later call of $\Star{CF}$ computes $O(1)$ certificates. With at most $n$ stars and $O(1)$ calls per star, a round computes $O(n)$ certificates and $O(n)$ local structural tests. Even allowing $O(n)$ per call to materialise a colouring and list its eligible vertices, the total cost of one round is $O(n^2)$. Lemma~\ref{lem:start} computes $O(\log n)$ certificates, and each application of Lemma~\ref{lem:normal} two. In total the algorithm computes $O(n^2)$ certificates, each in time $O(n)$, and runs in time $O(n^3)$. \qed

The bound $3+4k$ is used only for the cost; without it each call of $\Star{CF}$ computes $O(n)$ certificates, and the time is $O(n^4)$.

\computed\ We also ran an experimental prototype. It implements the procedures up to Lemma~\ref{lem:F}, but not Lemma~\ref{lem:newends}, the polarization of Theorem~\ref{thm:polar} or the closure search. Its descent flips the eligible vertex of smallest index first, and it finds an M-object by a linear scan of the path of Lemma~\ref{lem:start}, where the algorithm uses a stack and binary search. It was run exhaustively on small graphs and, as a repeated-round experimental prototype through Lemma~\ref{lem:F}, from random starts on large graphs, and no failure was found (Section~\ref{subsec:repro}). These runs test the prototype only. The correctness and the running time of the algorithm are proved above and do not rest on them.

\section{Classification questions, a conditional reduction and finite results}\label{sec:open}

This section has three parts. Section~\ref{subsec:openq} records the classification questions from the first version and their subsequent resolution, Section~\ref{subsec:finite} reports finite computations, and Section~\ref{subsec:reduction} proves a conditional reduction of Conjecture~\ref{conj:petersen} to a statement about a single block. Further problems are in Section~\ref{subsec:further}. The profile condition in Section~\ref{subsec:reduction} remains a separate question, even though its intended consequence is now known.

\subsection{The classification questions of the first version}\label{subsec:openq}
By Theorems~\ref{thm:main} and~\ref{thm:sharp}, $\Bs(G)\in\{1,2,3,4\}$ for every cubic graph $G$, and the following problem and conjecture were posed in the first version of this paper.

\begin{problem}\label{prob:four}
Determine all connected cubic graphs $G$ with $\Bs(G)=4$.
\end{problem}

The conjecture proposed in the first version was as follows.

\begin{conjecture}\label{conj:petersen}
The Petersen graph is the only connected cubic graph $G$ with $\Bs(G)=4$; equivalently, given Liu's theorem, every connected cubic graph with a bridge has a strong $3$-bisection.
\end{conjecture}

Both were settled by Cui~\cite[Theorem~1.4 and Corollary~1.13]{cui-2026-no-2-bisection}. Before that result, by~\cite[Observations~4.1 and~4.3]{abreu-2019-colourings-cubic-isomorphic}, Conjecture~\ref{conj:petersen} was known for all connected cubic graphs with at most $32$ vertices; Abreu et al.\ remark that $k=3$ suffices in all known examples except the Petersen graph~\cite[before Problem~2.18]{abreu-2019-colourings-cubic-isomorphic}. Our proof of Theorem~\ref{thm:main} suggested where to look: by Remark~\ref{rem:why4}, a connected graph with $\Bs=4$ has a critical star, and some critical state has an inhomogeneous endpoint. Esperet, Mazzuoccolo and Tarsi conjectured that the Petersen graph is the only cubic graph that has a perfect matching but no $2$-bisection~\cite[Conjecture~9]{esperet-2017-flows-bisections}; for connected graphs this would imply that every graph other than the Petersen graph with $\Bs\ge3$ has a bridge. Liu's theorem~\cite[Theorem~1.1]{liu-2026-exact-bisections} gives this conclusion directly: every connected cubic graph other than the Petersen graph with $\Bs\ge3$ has a bridge. Frijio~\cite{frijio-2026-external-bisections} and Cui~\cite[Theorem~1.12]{cui-2026-no-2-bisection} subsequently proved the perfect-matching conjecture for connected cubic graphs. So, given Liu's theorem, Conjecture~\ref{conj:petersen} is equivalent to the statement that $\Bs(G)\le3$ for every connected cubic graph $G$ with a bridge.

\subsection{Finite results for building blocks}\label{subsec:finite}
Besides the census of all connected cubic graphs with at most $22$ vertices and the larger samples of Section~\ref{subsec:census}, we checked two families of building blocks of graphs with bridges. These are finite computations; they prove only the finite statements below. A colouring of a subcubic graph is \emph{valid} if every vertex has at most one neighbour of its own colour.
\begin{itemize}
\item \emph{Cores.} A \emph{core} is a connected graph $Z$ with exactly three vertices of degree two, its \emph{slots}, and all other vertices of degree three; its order is odd. For a valid colouring $\tau$ of $Z$, with red counted as $+1$ and blue as $-1$, let $q(\tau)$ be the sum of the colours of the vertices of degree three, and call $Z$ \emph{bad} if no valid colouring has $q(\tau)=0$. Replacing the central vertex of $T_{ijk}$ (Section~\ref{subsec:T000}) by a core $Z$, with the three roots joined to the three slots, one to each, gives a cubic graph $H(Z;i,j,k)$ with at least three bridges. Cores with any number of slots, bad cores and the graphs obtained by attaching modules to the slots are also treated in~\cite[Proposition~5.6]{shapko-2026-regular-graphs}. \computed\ For each odd $n$ with $5\le n\le19$ we generated all cores of order $n$ and found $1,1,2,1,3,2,5,3$ bad cores of orders $5,7,\dots,19$, that is, $18$ in all; the cores of order $19$ number $9{,}565{,}959$. \computed\ By enumeration of all colourings, every one of the $18$ bad cores has a valid colouring $\tau$ with $q(\tau)=2$ in which at least two slots are blue and some blue slot has no blue neighbour in $Z$. ``At least'' is needed: in $K_{2,3}$, the bad core of order five, $q(\tau)=2$ forces both vertices of degree three to be red, and then all three slots are blue. In each of the other $17$ bad cores, such a colouring exists with exactly two blue slots.
\item \emph{End blocks.} Call a $2$-edge-connected graph $S$ with exactly one vertex $r$ of degree two, and all other vertices of degree three, a \emph{shore}; the side of a bridge that contains its end $r$ is a shore whenever this side is $2$-edge-connected. Consider colourings of $S$ in which every monochromatic component is a path with at most three vertices and $|R|-|B|=1$, and in which $r$ is red. Say that such a colouring has \emph{type} $(1,0)$, $(1,1)$ or $(2,0)$ if, respectively, $r$ has no red neighbour and the numbers of red and blue paths on three vertices are equal; $r$ has no red neighbour and there is one more red than blue path on three vertices; or the red component of $r$ has exactly two vertices and the numbers of red and blue paths on three vertices are equal. \computed\ Every shore has a colouring of type $(1,0)$, or colourings of both types $(1,1)$ and $(2,0)$, in each of the following cases: all $87{,}341$ shores with at most $17$ vertices, of which $79{,}284$ have $17$ vertices; the $11{,}178$ shores of a second library, among them $10{,}366$ obtained from the snarks on $18$ to $26$ vertices by subdividing one edge from each edge orbit; and the modules $L'_k$ of Section~\ref{subsec:T000} for $0\le k\le8$. Each $L'_k$ with $k\le8$ has colourings of types $(1,1)$ and $(2,0)$, and one of type $(1,0)$ exactly when $k\ge2$.
\end{itemize}
The colourings of the bad cores and the modules found in these computations provide data for assembling strong $3$-bisections of the graphs $H(Z;i,j,k)$. In fact, for every one of the $18$ bad cores and for all $i,j,k\geq0$, we now have $\Bs(H(Z;i,j,k))=3$: the core criterion~\cite[Proposition~5.6]{shapko-2026-regular-graphs} excludes a $2$-bisection, and the graph is connected and has bridges, so Cui's Theorem~1.4~\cite{cui-2026-no-2-bisection} supplies a strong $3$-bisection. The enumeration of the cores is computational, but the passage to arbitrary $i,j,k$ uses these theorems, not a finite check of the resulting graphs. The programs are described in Section~\ref{subsec:repro}.

\subsection{A conditional reduction to a single block}\label{subsec:reduction}
We retain the independent conditional reduction of Conjecture~\ref{conj:petersen} to a statement about one $2$-edge-connected component with small pieces attached to it. We prove that profile statement for the components that are single vertices and verify it on a large class of graphs with bridges. The classification of $\Bs$ in~\cite{cui-2026-no-2-bisection} does not establish this profile statement.

\emph{Strong $3$-bisections.} Let $\sigma$ be a balanced state of a cubic graph in which every monochromatic component is a path with at most three vertices, and let $p_R(k)$, $p_B(k)$ be the numbers of red and blue components of order $k$. If $p_R(3)=p_B(3)$, then $\sigma$ is a strong $3$-bisection. Indeed, $|R_\sigma|=p_R(1)+2p_R(2)+3p_R(3)$ and $e_\sigma(R)=p_R(2)+2p_R(3)$, and similarly for blue. Counting edge ends gives $3|R_\sigma|=2e_\sigma(R)+e(R_\sigma,B_\sigma)$ and $3|B_\sigma|=2e_\sigma(B)+e(R_\sigma,B_\sigma)$, so balance gives $e_\sigma(R)=e_\sigma(B)$, and hence the numbers $|R_\sigma|-e_\sigma(R)$ and $|B_\sigma|-e_\sigma(B)$ of components are equal. With $p_R(3)=p_B(3)$, the equality of edge numbers gives $p_R(2)=p_B(2)$, and the equality of component numbers gives $p_R(1)=p_B(1)$. So the two linear forests are isomorphic (this is a case of Lemma~\ref{lem:profile}). Conversely, every strong $3$-bisection has these properties.

\emph{Pieces and profiles.} A \emph{piece} is a connected simple graph $X$ with one vertex $r$, the \emph{root}, of degree two and all other vertices of degree three. Let $uv$ be a bridge of a connected cubic graph. Its two \emph{sides} are the components of $G-uv$; they are pieces, rooted at $u$ and $v$. (In a disconnected graph we apply this to the component that contains the bridge.) A $2$-colouring of $X$ is \emph{admissible} if every monochromatic component is a path with at most three vertices; a monochromatic triangle is not allowed. For an admissible colouring in which $r$ is red, its \emph{entry} is the triple $(s,d,t)$, where
\begin{itemize}
\item $s\in\{1,2,3\}$ is the order of the monochromatic component of $r$;
\item $d=|R|-|B|$, counted over $V(X)$;
\item $t$ is the number of red minus the number of blue components of order three, counted over the monochromatic components that do not contain $r$.
\end{itemize}
The \emph{profile} $\operatorname{Prof}(X)$ is the set of entries of admissible colourings with $r$ red; the colourings with $r$ blue are their colour exchanges. Since $r$ has degree two, $r$ is an end of its component when $s\le2$. The \emph{star} of $X$ is
\[
\operatorname{Prof}^*(X)=\operatorname{Prof}(X)\cup\{(3,d,t-1):(1,d,t)\in\operatorname{Prof}(X)\}.
\]
We write $[A]$ for $1$ if the statement $A$ holds and $0$ otherwise.

\emph{Small pieces.} Let $K_4^{e}$ and $K_{3,3}^{e}$ be $K_4$ and $K_{3,3}$ with one edge subdivided, rooted at the subdivision vertex. Let $\Pi_{\mathrm{rung}}$ and $\Pi_{\mathrm{tri}}$ be the triangular prism with a rung, respectively an edge of a triangle, subdivided, rooted at the subdivision vertex. Let $\Theta$ be the piece obtained from a triangle $rab$ and a copy of $K_4$ minus an edge $xy$ by adding the edges $ax$ and $by$, rooted at $r$. Put
\begin{gather*}
\kappa_1=\{(1,-1,-1),(1,1,0),(3,1,0)\},\qquad
\kappa_2=\{(1,-1,-1),(1,1,1),(2,1,0)\},\\
\kappa_3=\{(1,-1,0),(1,1,1),(2,1,0),(3,1,0)\},
\end{gather*}
and $\mathcal{S}=\{K_4^{e},K_{3,3}^{e},\Pi_{\mathrm{rung}},\Theta\}$.

\begin{lemma}[Small pieces]\label{lem:smallpieces}
\begin{enumerate}
\item[(a)] Every piece has odd order at least five.
\item[(b)] \computed\ The only piece of order five is $K_4^{e}$, and the pieces of order seven are $K_{3,3}^{e}$, $\Pi_{\mathrm{rung}}$, $\Pi_{\mathrm{tri}}$ and $\Theta$.
\item[(c)] \computed\ $\operatorname{Prof}(K_4^{e})=\kappa_1$, $\operatorname{Prof}(K_{3,3}^{e})=\kappa_2$, $\operatorname{Prof}(\Pi_{\mathrm{rung}})=\operatorname{Prof}(\Theta)=\kappa_3$ and $\operatorname{Prof}(\Pi_{\mathrm{tri}})=\kappa_1\cup\{(1,1,1),(2,1,0)\}$.
\end{enumerate}
In particular, every piece of order five or seven has an entry $(s,d,t)$ with $d=1$ and $t+[s=3]=0$, namely $(1,1,0)$ or $(2,1,0)$.
\end{lemma}

\begin{proof}
(a) A piece $X$ has $(3|X|-1)/2$ edges, so $|X|$ is odd. Order one is impossible because the root has degree two, and order three because two vertices of degree three need three neighbours each. Parts~(b) and~(c) are finite computations, made by generating all pieces of order five and seven with \texttt{geng} and enumerating all $2^{|X|}$ colourings of each, with two independent programs; they are small enough to be checked by hand.
\end{proof}

\begin{lemma}[Gluing]\label{lem:glue}
Let $G$ be a connected cubic graph with a bridge $uv$, and let $P\ni u$ and $Q\ni v$ be its sides. Then $G$ has a strong $3$-bisection if and only if there are $x=(s,d,t)\in\operatorname{Prof}(P)$ and $y=(s',d',t')\in\operatorname{Prof}(Q)$ such that
\begin{itemize}
\item[(bi)] $d=d'$ and $t+[s=3]=t'+[s'=3]$; or
\item[(mono)] $s+s'\le3$, $d+d'=0$ and $t+t'+[s+s'=3]=0$.
\end{itemize}
\end{lemma}

\begin{proof}
($\Leftarrow$) In case (bi), colour $P$ by a colouring with entry $x$, so that $u$ is red, and $Q$ by the colour exchange of a colouring with entry $y$, so that $v$ is blue. The bridge is not monochromatic, so the monochromatic components of $G$ are those of the two sides, and all are paths with at most three vertices. We have $|R|-|B|=d-d'=0$, and the number of red minus the number of blue components of order three is $(t+[s=3])-(t'+[s'=3])=0$. In case (mono), colour both sides by colourings with entries $x$ and $y$, so that $u$ and $v$ are red. The components of $u$ and of $v$ merge through $uv$. Since $s,s'\le2$, both $u$ and $v$ are ends of their components, so the merged component is a path of order $s+s'\le3$, and it is a red $P_3$ exactly when $s+s'=3$. All other components are unchanged. Now $|R|-|B|=d+d'=0$, and the difference of the numbers of components of order three is $t+t'+[s+s'=3]=0$. In both cases the state is a strong $3$-bisection by the first paragraph of this subsection.

($\Rightarrow$) Take a strong $3$-bisection of $G$, and exchange the colours if necessary so that $u$ is red. A monochromatic component of $G$ meets each side in a subpath, so the restrictions to $P$ and to $Q$ are admissible; let $x$ be the entry of the restriction to $P$. If $v$ is blue, let $y$ be the entry of the colour exchange of the restriction to $Q$; reading the computation of case (bi) backwards, balance and the equality of the numbers of red and blue $P_3$ give (bi). If $v$ is red, let $y$ be the entry of the restriction to $Q$. The component through $uv$ has order $s+s'\le3$, and the computation of case (mono) gives (mono).
\end{proof}

\begin{lemma}[Replacement]\label{lem:replace}
Let $G$ be a connected cubic graph with a bridge $uv$ and sides $P\ni u$ and $Q\ni v$, and let $T$ be a piece with $\operatorname{Prof}(T)\subseteq\operatorname{Prof}^*(Q)$. Let $G'$ be obtained from $G$ by deleting $Q$ and joining $u$ to the root of $T$. If $G'$ has a strong $3$-bisection, then so does $G$.
\end{lemma}

\begin{proof}
Lemma~\ref{lem:glue} for $G'$ gives $x=(s,d,t)\in\operatorname{Prof}(P)$ and $y=(s',d',t')\in\operatorname{Prof}(T)$ satisfying (bi) or (mono). If $y\in\operatorname{Prof}(Q)$, Lemma~\ref{lem:glue} applies to $G$ with the same $x$ and $y$. Otherwise $y=(3,d',t')$ with $y^\circ=(1,d',t'+1)\in\operatorname{Prof}(Q)$. Since $s'=3$ and $s\ge1$, (mono) is impossible, so (bi) holds: $d=d'$ and $t+[s=3]=t'+1$. Then $x$ and $y^\circ$ satisfy (bi), since $t+[s=3]=(t'+1)+[1=3]$, and Lemma~\ref{lem:glue} applies to $G$.
\end{proof}

\emph{Decorated blocks.} The \emph{$2$-edge-connected components} of a graph are the components of the graph obtained by deleting all its bridges. In a cubic graph each of them is a single vertex, incident with three bridges, or a $2$-edge-connected graph with all degrees in $\{2,3\}$, whose vertices of degree two are exactly its vertices incident with a bridge; these are its \emph{ports}. Let $X$ be either a single vertex $v$ or a $2$-edge-connected simple graph with all degrees in $\{2,3\}$ and at least one vertex of degree two, whose ports are its vertices of degree two; we call such a graph $X$ a \emph{block}. Fix a \emph{parent port} $p$ of $X$. If $X$ is a single vertex, put $p=v$ and join $v$ to the roots of copies of two pieces $C_1,C_2\in\mathcal{S}$. Otherwise, join every port $q\neq p$ by a new edge to the root of a copy of a piece $C_q\in\mathcal{S}$. The resulting graph $Q(X,p,C)$ is a piece rooted at $p$, a \emph{decorated block}; the pieces $C_q$ are its \emph{children}.

\begin{conjecture}[PD$'$]\label{conj:PD}
For every decorated block $Q=Q(X,p,C)$ with $|Q|\ge9$ there is $i\in\{1,2,3\}$ with $\kappa_i\subseteq\operatorname{Prof}^*(Q)$.
\end{conjecture}

\begin{theorem}[Reduction]\label{thm:reduction}
Conjecture~\ref{conj:PD} implies that every connected cubic graph with a bridge has a strong $3$-bisection, and hence it implies Conjecture~\ref{conj:petersen}.
\end{theorem}

\begin{proof}
Assume Conjecture~\ref{conj:PD}, and let $G$ be a connected cubic graph with a bridge and without a strong $3$-bisection, of minimum order. Call a side of a bridge of $G$, rooted at its end of the bridge, a \emph{piece of $G$}.

\emph{Some piece of $G$ has order at least nine.} Otherwise let $uv$ be a bridge with sides $P$ and $Q$. By Lemma~\ref{lem:smallpieces}, both have order five or seven, and they have entries $x=(s,1,t)$ and $y=(s',1,t')$ with $t+[s=3]=0=t'+[s'=3]$. These satisfy (bi), and Lemma~\ref{lem:glue} gives a strong $3$-bisection of $G$, a contradiction.

\emph{The children.} Let $Q$ be a piece of $G$ of minimum order subject to $|Q|\ge9$, let $p$ be its root, and let $X$ be the $2$-edge-connected component of $G$ containing $p$. The bridge at $p$ separates $Q$ from the rest of $G$, so $X\subseteq Q$, and $p$ is a port of $X$. For each port $q\neq p$ of $X$ (if $X$ is a single vertex $v=p$, for each of the two bridges at $v$ other than the bridge of $Q$), the side $C_q$ of the bridge at $q$ away from $p$ is a piece of $G$ contained in $Q$ and smaller than $Q$. By the choice of $Q$ and Lemma~\ref{lem:smallpieces}, $|C_q|\in\{5,7\}$ and $C_q$ is $K_4^{e}$, $K_{3,3}^{e}$, $\Pi_{\mathrm{rung}}$, $\Pi_{\mathrm{tri}}$ or $\Theta$. Suppose that some $C_q$ is $\Pi_{\mathrm{tri}}$. Since $\operatorname{Prof}(K_4^{e})=\kappa_1\subseteq\operatorname{Prof}(\Pi_{\mathrm{tri}})\subseteq\operatorname{Prof}^*(\Pi_{\mathrm{tri}})$, we may replace $C_q$ by $K_4^{e}$. The resulting graph $G'$ is connected, simple and cubic, has a bridge, and has $|G|-2$ vertices, so it has a strong $3$-bisection, and by Lemma~\ref{lem:replace} so does $G$, a contradiction. Hence every $C_q$ lies in $\mathcal{S}$, and $Q=Q(X,p,C)$ is a decorated block with $|Q|\ge9$.

\emph{Contraction.} By Conjecture~\ref{conj:PD}, $\kappa_i\subseteq\operatorname{Prof}^*(Q)$ for some $i$. Let $T_1=K_4^{e}$, $T_2=K_{3,3}^{e}$ and $T_3=\Pi_{\mathrm{rung}}$, so that $\operatorname{Prof}(T_i)=\kappa_i$ and $|T_i|\le7<|Q|$. Replacing $Q$ by $T_i$ gives a connected simple cubic graph $G'$ with a bridge and fewer vertices than $G$. So $G'$ has a strong $3$-bisection, and by Lemma~\ref{lem:replace} so does $G$. This contradiction proves the first statement.

For the second, let $G$ be a connected cubic graph other than the Petersen graph. If $G$ has a bridge, then $\Bs(G)\le3$ by the first statement. If $G$ is bridgeless, Liu's theorem~\cite[Theorem~1.1]{liu-2026-exact-bisections} gives an \emph{exact bisection} (EB), that is, a $2$-bisection. An EB is a strong $2$-bisection by Lemma~\ref{lem:profile}(a), and a strong $2$-bisection is a strong $3$-bisection, since its components have at most two vertices. So $\Bs(G)\le3$, and the Petersen graph is the only connected cubic graph with $\Bs=4$ by Theorem~\ref{thm:sharp}.
\end{proof}

The proof uses only the minimality of $G$ and the existence of a bridge. It needs no base case from a census: the graphs $G'$ always have a bridge, so the Petersen graph never appears, and a bridge whose two sides have order at most seven already gives a strong $3$-bisection.

\begin{lemma}[Vertex blocks]\label{lem:vertexblock}
Conjecture~\ref{conj:PD} holds when $X$ is a single vertex: if $C_1,C_2\in\mathcal{S}$, then $\kappa_1\subseteq\operatorname{Prof}^*(Q(X,p,C))$.
\end{lemma}

\begin{proof}
Let $Q=Q(X,p,C)$, colour $v=p$ red, and let $c_j$ be the root of $C_j$. Colour each child by a colouring with entry $(s,d,t)\in\operatorname{Prof}(C_j)$, used in one of two ways.
\begin{itemize}
\item \emph{Bichromatic}, written $\mathrm{bi}(s,d,t)$: colour $C_j$ by the colour exchange, so that $c_j$ is blue. The child contributes $-d$ to $|R|-|B|$ and $-(t+[s=3])$ to the difference of the numbers of red and blue $P_3$, and the component of $c_j$ does not contain $v$.
\item \emph{Merged}, written $\mathrm{mg}(s,d,t)$, only if $s\le2$: $c_j$ stays red. The child contributes $+d$ and $+t$, and the component of $v$ gains the $s$ vertices of the component of $c_j$, which is attached at its end $c_j$.
\end{itemize}
The component of $v$ has order $1+\sum s$ over the merged children. If both children are merged, both have $s=1$ and $v$ is the middle vertex of a red $P_3$; if one child with $s=2$ is merged, $v$ is an end of a red $P_3$. When this order is at most three, the colouring is admissible. If $C_j$ is used with entry $(s_j,d_j,t_j)$, put $(\delta_j,\tau_j)=(-d_j,-t_j-[s_j=3])$ if it is bichromatic and $(\delta_j,\tau_j)=(d_j,t_j)$ if it is merged; then the entry of the colouring of $Q$ is $\bigl(1+\sum_{\text{merged}}s_j,\ 1+\delta_1+\delta_2,\ \tau_1+\tau_2\bigr)$. The children have profiles $\kappa_1$, $\kappa_2$ or $\kappa_3$ by Lemma~\ref{lem:smallpieces}(c), with $\kappa_3$ for both $\Pi_{\mathrm{rung}}$ and $\Theta$. Table~\ref{tab:vtable} gives, for each pair of profiles, derivations of the three entries of $\kappa_1$, the first item for $C_1$ and the second for $C_2$. In the first row, the entry $(3,1,0)$ is obtained in $\operatorname{Prof}^*(Q)$ from $(1,1,1)\in\operatorname{Prof}(Q)$; all other entries lie in $\operatorname{Prof}(Q)$.

For example, in the first row, $\mathrm{bi}(3,1,0)$ contributes $-1$ to the balance and $-(0+1)=-1$ to the $P_3$ difference, and $\mathrm{bi}(1,1,0)$ contributes $-1$ and $0$, giving the entry $(1,1-1-1,-1)=(1,-1,-1)$. In the second row, $\mathrm{bi}(1,1,0)$ contributes $-1$ and $0$, and $\mathrm{mg}(2,1,0)$ contributes $+1$ and $0$; the vertex $v$ joins the red $P_2$ of $c_2$ at its end, which gives a red $P_3$ through the root, and the entry is $(3,1-1+1,0)=(3,1,0)$. The other cells are checked in the same way.
\end{proof}

\begin{table}[ht]
\centering\small
\begin{tabular}{@{}llll@{}}
\toprule
$\operatorname{Prof}(C_1),\operatorname{Prof}(C_2)$ & $(1,-1,-1)$ & $(1,1,0)$ & $(3,1,0)$\\
\midrule
$\kappa_1,\kappa_1$ & bi$(3,1,0)$, bi$(1,1,0)$ & bi$(3,1,0)$, bi$(1,-1,-1)$ & $(1,1,1)$: bi$(1,1,0)$, bi$(1,-1,-1)$\\
$\kappa_1,\kappa_2$ & bi$(3,1,0)$, bi$(2,1,0)$ & bi$(3,1,0)$, bi$(1,-1,-1)$ & bi$(1,1,0)$, mg$(2,1,0)$\\
$\kappa_1,\kappa_3$ & bi$(3,1,0)$, bi$(2,1,0)$ & bi$(1,1,0)$, bi$(1,-1,0)$ & bi$(1,1,0)$, mg$(2,1,0)$\\
$\kappa_2,\kappa_2$ & bi$(2,1,0)$, bi$(1,1,1)$ & bi$(1,1,1)$, bi$(1,-1,-1)$ & bi$(2,1,0)$, mg$(2,1,0)$\\
$\kappa_2,\kappa_3$ & bi$(2,1,0)$, bi$(3,1,0)$ & bi$(2,1,0)$, bi$(1,-1,0)$ & bi$(2,1,0)$, mg$(2,1,0)$\\
$\kappa_3,\kappa_3$ & bi$(2,1,0)$, bi$(3,1,0)$ & bi$(2,1,0)$, bi$(1,-1,0)$ & bi$(2,1,0)$, mg$(2,1,0)$\\
\bottomrule
\end{tabular}
\caption{Derivations of the entries of $\kappa_1$ for a vertex block with children of profiles $\operatorname{Prof}(C_1)$ and $\operatorname{Prof}(C_2)$ (Lemma~\ref{lem:vertexblock}). In the first row, the entry $(3,1,0)$ is the star of the entry $(1,1,1)$ derived there.}
\label{tab:vtable}
\end{table}

\begin{corollary}\label{cor:blockclass}
\computed\ Let $\mathfrak{B}$ consist of
\begin{itemize}
\item[(i)] single vertices;
\item[(ii)] $2$-edge-connected graphs with at most three ports on at most $14$ vertices;
\item[(iii)] shores on at most $17$ vertices;
\item[(iv)] the $173$ blocks with four ports of our library \texttt{lib\_p4} (hosts the Petersen graph, $K_4$, $K_{3,3}$, the prism and the cube with four port edges, and the $4$-cycle);
\item[(v)] the shores obtained from the snarks on $18$ to $26$ vertices by subdividing one edge from each edge orbit.
\end{itemize}
Then every connected cubic graph with a bridge all of whose $2$-edge-connected components lie in $\mathfrak{B}$ has a strong $3$-bisection.
\end{corollary}

\begin{proof}
Run the proof of Theorem~\ref{thm:reduction} inside the class $\mathcal{C}$ of these graphs. The class is closed under the two replacements used there: they delete $2$-edge-connected components and add a shore of order at most seven, which lies in~(iii). The decorated block $Q(X,p,C)$ met in the proof has $X\in\mathfrak{B}$ and children in $\mathcal{S}$, so it suffices to verify Conjecture~\ref{conj:PD} for these decorated blocks. For~(i) this is Lemma~\ref{lem:vertexblock}. The other cases are finite computations, whose inputs are the profiles $\kappa_1$, $\kappa_2$, $\kappa_3$, $\operatorname{Prof}(\Pi_{\mathrm{tri}})$ and $\operatorname{Prof}(\Theta)$ of Lemma~\ref{lem:smallpieces} and the following block libraries.
\begin{itemize}
\item[(ii)] \computed\ The $13{,}065$ nontrivial blocks with one to three ports on at most $14$ vertices and the single-vertex entry already covered by (i), with every choice of the parent port and all children in $\mathcal{S}$.
\item[(iii)] \computed\ The profiles of all $91{,}724$ pieces on $9$ to $17$ vertices ($19$, $114$, $839$, $7{,}618$ and $83{,}134$ of orders $9,11,\dots,17$), computed exhaustively; each star-contains some $\kappa_i$. A shore on at most seven vertices gives a decorated block of order less than nine, for which there is nothing to prove.
\item[(iv)] \computed\ All $317$ blocks of the library \texttt{lib\_p4}, namely the $173$ blocks of~(iv) and $8$, $35$ and $101$ small blocks with one, two and three ports, with every parent port and all children in $\mathcal{S}$.
\item[(v)] \computed\ Each of the $98{,}536$ shore-profile records in the combined library star-contains some $\kappa_i$; repeated records are allowed, so this is not a count of distinct shores or isomorphism classes. The total includes $79{,}284$ records in the regenerable file \texttt{leaves\_geng17.txt} (Supplementary README). These libraries consist of shores from cubic hosts on at most $16$ vertices, the shores of~(v), and the modules $L'_k$ with $k\le8$.
\end{itemize}
In (ii) and (iv) the program computes the entries of $Q$ from the profiles of the children, since a child acts on the rest of $Q$ only through its profile, as in the proof of Lemma~\ref{lem:vertexblock}. In (ii), (iv) and (v) the programs explore a bounded window of partial colourings, so they find a subset of $\operatorname{Prof}(Q)$; a $\kappa_i$ found in its star therefore lies in $\operatorname{Prof}^*(Q)$. There were no failures.
\end{proof}

The class of Corollary~\ref{cor:blockclass} contains not only graphs whose $2$-edge-connected components are vertices and shores, but also graphs with $2$-edge-connected components with two, three or four ports. \computed\ As further evidence for Conjecture~\ref{conj:PD}, $8{,}848$ archived decorated blocks (orders $9$--$27$, of which $2{,}810$ have order at most $24$) were tested, and all of them satisfy Conjecture~\ref{conj:PD}. They were produced by a generator that takes every $2$-edge-connected graph $X$ on $4$ to $10$ vertices with two, three or four ports, every choice of the parent port and every choice of the children in~$\mathcal{S}$. The archive contains every isomorphism class of order at most $27$ that this generator produces. The generator does not produce the decorated blocks whose block is a single vertex, a triangle or a block with one port; these are covered by Lemma~\ref{lem:vertexblock} and by parts~(ii) and~(iii) of Corollary~\ref{cor:blockclass}. Conjecture~\ref{conj:PD} also holds for a random sample of $1{,}200$ of the other $24{,}012$ isomorphism classes produced by the generator, which have orders $29$ and~$31$, for $450$ random shores with hosts on $20$, $22$ and $24$ vertices, half of them bipartite, and for $44$ ladder blocks with two ports capped by a diamond, with each child in $\mathcal{S}$. No target can be dropped: among the pieces on $9$ to $13$ vertices there are pieces whose star contains $\kappa_1$ only, $\kappa_2$ only, and $\kappa_3$ only; on $15$ and $17$ vertices, $\kappa_1$ or $\kappa_2$ always suffices. In the language of this subsection, the types $(1,0)$, $(1,1)$ and $(2,0)$ of the shores in the computational evidence above are the entries $(1,1,0)$, $(1,1,1)$ and $(2,1,0)$, and Conjecture~\ref{conj:PD} for shores asks in addition for an entry $(1,-1,\cdot)$ with a blue majority.

\emph{The remaining cases of the profile condition.} By Theorem~\ref{thm:reduction} and Lemma~\ref{lem:vertexblock}, the original conditional approach would establish Conjecture~\ref{conj:petersen} by proving Conjecture~\ref{conj:PD} in the two remaining cases below. Although Conjecture~\ref{conj:petersen} is now known, these profile conditions remain open here:
\begin{itemize}
\item[(G1)] $X$ is a shore with at least $9$ vertices, that is, $X$ has exactly one port and no children; equivalently, $X$ is obtained from a bridgeless cubic multigraph on at least $8$ vertices by subdividing one edge, the result being simple;
\item[(G2)] $X$ is a $2$-edge-connected graph with at least two ports, so that $Q(X,p,C)$ has at least one child port, each child in $\mathcal{S}$.
\end{itemize}

\subsection{Further problems}\label{subsec:further}

\begin{problem}\label{prob:three}
Determine all connected cubic graphs $G$ with $\Bs(G)=3$.
\end{problem}

Problem~\ref{prob:three}, posed in the first version, was answered by Cui~\cite[Theorem~1.12 and Corollary~1.13]{cui-2026-no-2-bisection}: the graphs with $\Bs(G)=3$ are precisely the two families $\mathcal F_3$ and $\mathcal F_9$ described in Section~2 of that work. Together with his Theorem~1.4, this also proves Conjecture~\ref{conj:petersen}.

The graphs $T_{ijk}$ show that there are infinitely many connected cubic graphs with $\Bs=3$ (Section~\ref{subsec:T000}). Abreu et al.\ found that all graphs other than the Petersen graph without a $2$-bisection on at most $32$ vertices arise from some $T_{ijk}$ by replacing its central vertex by a suitable subgraph~\cite[Section~2.2]{abreu-2019-colourings-cubic-isomorphic}.

By Proposition~\ref{prop:4reg} and Corollary~\ref{cor:regular}, isomorphic bisections can fail to exist for $4$-regular graphs. For every $d\ge5$ Feinsilber's construction gives connected $d$-regular graphs without an isomorphic bisection of every sufficiently large even order~\cite{feinsilber-2026-regular-without-bisections}. Are there infinitely many connected $4$-regular graphs without an isomorphic bisection?

By Theorem~\ref{thm:algo}, a strong $4$-bisection of a cubic graph can be found in polynomial time. The algorithm uses long descents, and a question about local repair by exchanges of two vertices remains open (Question~\ref{q:reconf} in Section~\ref{subsec:reconf}).

\medskip
\noindent\textbf{Use of AI tools.}
We used multiple AI agents, including GPT Astra (OpenAI) and Claude (Anthropic), to explore proof strategies, develop and review mathematical arguments, assist with computational experiments and code, and prepare the manuscript. The agents were used together to examine proof ideas and proposed corrections. We directed the research by updating the agents' instructions as the work progressed. The authors take full responsibility for the content and results of this paper.

\bibliographystyle{amsplain}
\bibliography{refs}

\appendix
\section{Supplementary material}\label{app:supp}

This appendix collects material that supports the verification of the proofs and the computations. Table~\ref{tab:audit} records the recolourings used for Corollary~\ref{cor:onepath}. Apart from Table~\ref{tab:starred}, which details the starred procedures of Section~\ref{subsec:starred}, nothing in it is used in the proofs of Theorems~\ref{thm:main}, \ref{thm:algo} and~\ref{thm:sharp}, Proposition~\ref{prop:4reg} or Corollary~\ref{cor:regular}; the proofs that it does contain (Theorem~\ref{thm:structure}, which summarizes Sections~\ref{sec:critical}--\ref{sec:farflip}, and Proposition~\ref{prop:T000}) are complete. Statements marked \computed\ are computational.

\subsection{Notation}
\begin{table}[tbp]
\centering\small
\renewcommand{\arraystretch}{1.12}
\begin{tabular}{@{}>{\raggedright}p{3.4cm}>{\raggedright}p{9.3cm}l@{}}
\toprule
Symbol or term & Meaning & Where\\
\midrule
$\sigma,\tau,\varphi,\psi,\theta,\eta,\chi$ & states ($2$-colourings); $\tau$ terminal; $\varphi,\psi,\theta,\chi$ usually critical; $\eta$ usually of energy $\Ez+1$ & \S\ref{sec:prelim}\tabularnewline
$\sigma^X$, $\sigma^{u,v}$ & $\sigma$ with the colours of $X$, resp.\ of $u,v$, reversed & \S\ref{sec:prelim}\tabularnewline
$d_\sigma(v)$; isolated, matched, partner & monochromatic degree; $d_\sigma(v)=0$; monochromatic component an edge $vv'$, with partner $v'$ & \S\ref{sec:prelim}\tabularnewline
$p_R(k),p_B(k),\delta_k$ & numbers of red and blue components of order $k$; $\delta_k=p_R(k)-p_B(k)$ & L.~\ref{lem:profile}\tabularnewline
\Hyp, (H$_k$) & no strong $4$-bisection; no strong $k$-bisection & Hyp.~\ref{hyp}\tabularnewline
$\En(\sigma)$, $\Ez$ & energy (number of monochromatic edges); minimum energy of a mixed state & \S\ref{sec:landscape}\tabularnewline
eligible, terminal, $\Td(\sigma)$ & $d_\sigma(v)\ge2$; no eligible vertex; terminal descendants of $\sigma$ & \S\ref{sec:landscape}\tabularnewline
$\lab$; pure, mixed, critical & label ($\pm$, the majority colour) of a terminal or pure state; one label, both labels; mixed of energy $\Ez$ & \S\ref{sec:landscape}\tabularnewline
commute & the hypothesis of Lemma~\ref{lem:basic}(b) & L.~\ref{lem:basic}\tabularnewline
$a-b-c-d-e$ & long path of a critical state: endpoints $a,e$, inner vertices $b,d$, centre $c$ & L.~\ref{lem:CF}\tabularnewline
contact & neighbour of the other colour of a vertex of the long path & L.~\ref{lem:CF}\tabularnewline
$x,y,w,w',t$ & contacts of $b,d,c$; partner of $w$; the red neighbour $t\ne c$ of $w$ & L.~\ref{lem:CF}, \ref{lem:thirdarm}\tabularnewline
$K,H$; $c,s_i$ & claw $\{c,s_1,s_2,s_3\}$ and $H=G-K$; centre and branches & \S\ref{sec:critical}\tabularnewline
$r_i,b_i$ (ports) & red and blue neighbours of $s_i$ outside $K$ & \S\ref{sec:critical}\tabularnewline
$\varphi_{\R,j},\varphi_{\B,j}$ & orbit states: $c$ red, resp.\ blue, $s_j$ of the other colour & \S\ref{sec:critical}\tabularnewline
body vertex & vertex of $H$ that is not a port & \S\ref{sec:critical}\tabularnewline
type I, type M & both neighbours of a port in $H$ isolated, resp.\ matched, in $H$ & C.~\ref{cor:types}\tabularnewline
$K',H',\alpha,\beta,\alpha',\beta'$ & star of the transported state $\psi=\varphi^{a,d}$; contacts of $a$ and their partners & L.~\ref{lem:transport}, \ref{lem:newends}\tabularnewline
$Q$; admissible star & associated terminal colouring; critical star with terminal colouring $Q$, red ports of type M and blue ports of type I & \S\ref{sec:closure}\tabularnewline
$u,u',v,v',\rho(v),z$ & red neighbours of a blue port $b_i$; a blue $Q$-matched neighbour of $u$, its partner, its far neighbour; another blue vertex & \S\ref{sec:closure}\tabularnewline
$\mathcal C$, $\mathcal N$ & centres of admissible stars; $\mathcal N=N(\mathcal C)$ & \S\ref{sec:closure}\tabularnewline
$\Bs(G)$ & least $k$ with a strong $k$-bisection & \S\ref{sec:intro}\tabularnewline
\bottomrule
\end{tabular}
\caption{Notation. In Lemma~\ref{lem:F}, $g,g',p,q,p',q'$ are local names, and $p,q$ also have local meanings in Lemmas~\ref{lem:newends} and~\ref{lem:34}.}
\label{tab:notation}
\end{table}

\subsection{The recolourings used in the proof}\label{sec:audit}
The argument of Sections~\ref{sec:landscape}--\ref{sec:closure} reaches its contradictions in two ways. Most steps are purity arguments (commuting eligible flips and the inheritance of labels), structure arguments, or counting. The others exhibit a balanced recolouring and use Lemma~\ref{lem:profile} to declare it a strong bisection. Table~\ref{tab:audit} lists every recolouring declared to be a strong bisection, with its long components. Every row has matching profiles and at most one long component in each colour; thus all rows are excluded both under \Hyp\ and under the weaker hypothesis used in Corollary~\ref{cor:onepath}.

\begin{table}[t]
\centering\small
\renewcommand{\arraystretch}{1.12}
\begin{tabular}{@{}r>{\raggedright}p{3.2cm}>{\raggedright}p{4.0cm}>{\raggedright}p{2.6cm}>{\raggedright}p{2.6cm}c@{}}
\toprule
\# & Step & Recolouring & Red, order $\ge3$ & Blue, order $\ge3$ & Max\tabularnewline
\midrule
1 & \S\ref{sec:landscape} & any balanced terminal state & none & none & 2\tabularnewline
2 & L.~\ref{lem:CF}, triangle & flip a triangle vertex with isolated contact & none & none & 2\tabularnewline
3 & C.~\ref{cor:onemark} in L.~\ref{lem:CF}, \ref{lem:34} & balanced terminal descendant in a marked-edge interval & none & none & 2\tabularnewline
4 & L.~\ref{lem:CF}, $4$-cycle & flip $u_i$ (matched contact) & $P_3$ $C-u_i$ & $P_3$ $u_i\,g_i\,g_i'$ & 3\tabularnewline
5 & L.~\ref{lem:CF}, $P_5$ & flip $b$ (matched contact) & $P_3$ $c\,d\,e$ & $P_3$ $b\,x\,x'$ & 3\tabularnewline
6 & L.~\ref{lem:CF}, $P_5$ & flip $c$ (isolated contact) & none & none & 2\tabularnewline
7 & L.~\ref{lem:endpoint} & flip an inhomogeneous endpoint & $P_4$ $b\,c\,d\,e$ & $P_4$ $g_1\,a\,g_2\,g_2'$ & \textbf{4}\tabularnewline
8 & L.~\ref{lem:mixedI} & flip $c,r_i,b_k$ in $\varphi_{\R,k}$ & $P_3$ centred at $b_k$ & $P_3$ centred at $r_i$ & 3\tabularnewline
9 & L.~\ref{lem:33} & $Q^{b_i,s_j,u}$ & $P_3$ $c\,s_j\,r_j$ & $P_3$ $z_1\,u\,z_2$ & 3\tabularnewline
10 & L.~\ref{lem:33} & $Q^{b_i,v,u}$, $\rho\ne u'$ & none & none & 2\tabularnewline
11 & L.~\ref{lem:33} & $Q^{v,s_i,u}$, $\rho=u'$ & $P_3$ $c\,s_i\,r_i$ & $P_3$ $z\,u\,b_i$ & 3\tabularnewline
12 & L.~\ref{lem:34} & $Q^{p,q,u}$, equal far neighbours & $P_3$ $p\,\rho^*q$ & $P_3$ $u\,g\,g'$ & 3\tabularnewline
13 & L.~\ref{lem:34} & $Q^{b_i,v_1,u}$, partner case & none & none & 2\tabularnewline
14 & L.~\ref{lem:34} & reverse $u,u',b_i,v_1,v_2$ in $Q$ & none & none & 2\tabularnewline
\bottomrule
\end{tabular}
\caption{Every balanced recolouring declared to be a strong bisection. In the second column, L.\ stands for Lemma and C.\ for Corollary. Lemma~\ref{lem:F}, used in Lemmas~\ref{lem:newends} and~\ref{lem:32}(i), declares no recolouring. Row~7 is the only step of order four.}
\label{tab:audit}
\end{table}

All other steps declare no bisection beyond these rows. Lemma~\ref{lem:mixedexist} uses only row~1 (no terminal state is balanced, which is also how the labels are defined), and the following declare no recolouring themselves, relying only on earlier results: Lemmas~\ref{lem:basic}, \ref{lem:marked}, \ref{lem:pivot}, \ref{lem:thirdarm}, \ref{lem:xney}, \ref{lem:star}, \ref{lem:body}, \ref{lem:cross}, \ref{lem:partners}, \ref{lem:transport}, \ref{lem:F}, \ref{lem:newends}, \ref{lem:31}, Theorems~\ref{thm:orbit} and~\ref{thm:polar}, Corollaries~\ref{cor:types}, \ref{cor:central} and~\ref{cor:indep}, cases~0, (ii) and~(iii) of Lemma~\ref{lem:32}, and the final count. Several of them consider states that are not strong $4$-bisections. Such a state may be unbalanced. It may also be balanced but have a monochromatic component that is not a path or has more than four vertices. For example, $\eta=\varphi^a$ is balanced, since $|R_\varphi|=n/2+1$ and $a$ is red. In Lemma~\ref{lem:partners} it has a red $P_4$ and a blue triangle, and in Lemma~\ref{lem:transport} it has a red $P_4$ and a blue $P_5$. Such states are never declared to be strong bisections, and no contradiction is drawn from their balance.

\subsection{The uses of minimality and their replacements}\label{subsec:minuse}
Table~\ref{tab:minuse} lists every use of the minimality of $\Ez$, of purity and of \Hyp\ in Sections~\ref{sec:landscape}--\ref{sec:closure}, with the rule of Section~\ref{subsec:translate} that replaces it in the algorithm and the check that is made; it is a checklist for Section~\ref{sec:algo}. Rows~15--18 and~25 are the uses at the current level, rows~22--28 the closure, and rows~17--18 Lemma~\ref{lem:F}.

\begin{table}[ht]
\centering\footnotesize
\renewcommand{\arraystretch}{1.1}
\begin{tabular}{@{}r>{\raggedright}p{2.6cm}>{\raggedright}p{3.9cm}>{\raggedright}p{1.1cm}>{\raggedright}p{6.2cm}@{}}
\toprule
\# & Place & Use in the proof & Rule & Check made by the algorithm\tabularnewline
\midrule
1 & L.~\ref{lem:mixedexist} & a mixed state exists; $\Ez$ & start & hypercube walk from $\tau$ to $\bar\tau$ (L.~\ref{lem:start})\tabularnewline
2 & L.~\ref{lem:CF}, Step 1 & children of $\varphi$ pure & normal & classify the children by $\ell$; $L^+,L^-\ne\emptyset$\tabularnewline
3 & L.~\ref{lem:CF}, Step 2 & commuting $u\in L^+$, $v\in L^-$ & T1 & $\ell(\varphi^{u,v})$; LOWER at $\varphi^u$ or $\varphi^v$\tabularnewline
4 & L.~\ref{lem:CF}, Step 3 & degrees $(3,2)$ & T1 & $\ell(\varphi^{v,u})$; LOWER at $\varphi^v$ or $\varphi^{v,u}$\tabularnewline
5 & L.~\ref{lem:CF}, Step 5 & $C\ne P_4$, $|R|=n/2+1$ & T2 & none: both signs are certified\tabularnewline
6 & L.~\ref{lem:CF}, Step 6 & triangle & T3, T2 & row 2, or all children certified positive\tabularnewline
7 & L.~\ref{lem:CF}, Step 7 & $4$-cycle & T2, T1 & row 4; $\ell(\varphi^{u_i})$ against the certified $\varphi^{u_i,u_{i+2}}$\tabularnewline
8 & L.~\ref{lem:CF}, Step 8 & $\varphi^b,\varphi^c,\varphi^d$ pure & T3, T2 & rows 5, 6; certified signs\tabularnewline
9 & L.~\ref{lem:pivot} & mixed at $\Ez$, so critical & T5 & children $\varphi^u,\varphi^v$ certified with opposite signs\tabularnewline
10 & L.~\ref{lem:thirdarm} & both pivots critical & T5 & $\Star{Pivot}$, $\Star{CF}$ on $\varphi^{c,d}$, $\varphi^{b,c}$\tabularnewline
11 & L.~\ref{lem:xney} & L.~\ref{lem:thirdarm} for $\psi=\varphi^{c,d}$ & T5 & $\Star{Pivot}$, $\Star{CF}$ on $\varphi^{d,w}$\tabularnewline
12 & L.~\ref{lem:star}, Th.~\ref{thm:orbit}, L.~\ref{lem:body} & six orbit states critical & T5 & $\Star{Pivot}$, $\Star{CF}$ along the orbit\tabularnewline
13 & L.~\ref{lem:endpoint}, \ref{lem:cross}, C.~\ref{cor:types}, \ref{cor:central} & \Hyp\ for $P_4+P_4$ & T3 & row 7 at the orbit state named in the proof\tabularnewline
14 & L.~\ref{lem:mixedI} & \Hyp & T3 & row 8\tabularnewline
15 & L.~\ref{lem:partners} & $\eta^c,\eta^d,\eta^\alpha$ not critical, so pure & T4 & chain $[\varphi^c,\eta^{c,\alpha},\eta^{\alpha,d},\varphi^d]$; $\Star{CF}$ refutes the parent\tabularnewline
16 & L.~\ref{lem:transport} & $\eta^c,\eta^\alpha$ pure; $\eta^d$ critical & T4, T5 & the same chain; $\psi=\eta^d$ normal; $\Star{CF}(\psi)$\tabularnewline
17 & L.~\ref{lem:F}, (F2), (F3) & $\eta^c,\eta^b$ pure & T4 & chain $[\varphi^c,\eta^{c,p},\eta^{p,b},\varphi^b]$; violates (v)\tabularnewline
18 & L.~\ref{lem:F}, (F4), (F5) & $\eta^p$ critical, contrary to (v) & T5, T4 & the same chain; $\Star{CF}(\eta^p)$ returns\tabularnewline
19 & L.~\ref{lem:newends} & L.~\ref{lem:partners}, C.~\ref{cor:types}, L.~\ref{lem:F} & T5 & $\Star{Partners}(\psi)$, $\Star{Types}(\psi)$, $\Star{F}(\varphi_\B)$\tabularnewline
20 & Th.~\ref{thm:polar} & L.~\ref{lem:transport}, \ref{lem:pivot}, \ref{lem:newends}, \ref{lem:mixedI} & T5 & per port of type~M: $\Star{Transport}$, $\Star{Pivot}$, $\Star{CF}(\theta)$, $\Star{Transport}$ on $\theta$, $\Star{Newends}(\theta)$\tabularnewline
21 & C.~\ref{cor:indep}, Th.~\ref{thm:structure} & L.~\ref{lem:cross}, C.~\ref{cor:types}(c), Th.~\ref{thm:polar} & struct. & none\tabularnewline
22 & \S\ref{sec:closure}: $Q$ & one $\Ez$ for all stars & struct. & $Q$ explicit, $\En(Q)=h-2$; orbit states are $Q$ with two claw vertices recoloured (two branches, or the centre and one branch)\tabularnewline
23 & L.~\ref{lem:31} & $\theta$ critical; Th.~\ref{thm:polar} for $\theta$ & T5 & $\theta$ from the chain of $\Star{Polar}$; $\Star{Polar}(\theta)$\tabularnewline
24 & L.~\ref{lem:32}(i) & L.~\ref{lem:F} & T5 & $\Star{F}$\tabularnewline
25 & L.~\ref{lem:32}(ii)(iii) & $\eta^c,\eta^{s_\ell}$ pure; $\chi$ critical; C.~\ref{cor:types} & T4, T5 & chain $[\varphi^c,\eta^{c,v},\eta^{v,s_\ell},\varphi^{s_\ell}]$; $\Star{CF}(\chi)$; row 7 on the orbit of $\chi$\tabularnewline
26 & L.~\ref{lem:33} & \Hyp & T3 & rows 9, 10, 11\tabularnewline
27 & L.~\ref{lem:34} & $\sigma$ critical; \Hyp; Th.~\ref{thm:polar} & T2, T3, T5 & rows 12--14; $\Star{Polar}(\sigma)$\tabularnewline
28 & \S\ref{subsec:finalcount} & closure; connectivity & struct. & search over at most $n$ stars; the count is not executed\tabularnewline
\bottomrule
\end{tabular}
\caption{The uses of minimality, purity and \Hyp\ in Sections~\ref{sec:landscape}--\ref{sec:closure}, and the corresponding checks of the algorithm of Section~\ref{sec:algo}. L.\ stands for Lemma, C.\ for Corollary and Th.\ for Theorem; ``struct.'' means that no check is needed.}
\label{tab:minuse}
\end{table}

\subsection{The starred procedures}\label{subsec:starredtable}
Table~\ref{tab:starred} lists the starred procedures of Section~\ref{subsec:starred}.

\begin{table}[t]
\centering\small
\renewcommand{\arraystretch}{1.12}
\begin{tabular}{@{}>{\raggedright}p{3.3cm}>{\raggedright}p{9.6cm}c@{}}
\toprule
Result & Starred procedure & Cert.\tabularnewline
\midrule
L.~\ref{lem:CF}: $\Star{CF}$ & classify the children by $\ell$; Steps~2, 3 by (T1); rows 2, 4, 5, 6; (iv) certified & $|L|{+}O(1)$\tabularnewline
L.~\ref{lem:pivot}: $\Star{Pivot}$ & $\ell$ of the certified children $\varphi^u,\varphi^v$ of $\varphi^{u,v}$ (T5) & 2\tabularnewline
L.~\ref{lem:thirdarm}, \ref{lem:xney} & $\Star{Pivot}$ and $\Star{CF}$ on $\varphi^{c,d}$ and $\varphi^{b,c}$; for Lemma~\ref{lem:xney} also on $\varphi^{d,w}$, the second pivot of $\psi=\varphi^{c,d}$ & $O(1)$\tabularnewline
L.~\ref{lem:star}, Th.~\ref{thm:orbit}, L.~\ref{lem:body}: $\Star{Orbit}$ & $\Star{Pivot}$ and $\Star{CF}$ along the six orbit states; the rest is structural & $O(1)$\tabularnewline
L.~\ref{lem:endpoint}, \ref{lem:cross}, C.~\ref{cor:types}, \ref{cor:central}: $\Star{Types}$ & test the endpoints of the orbit states for row~7; the rest is structural & 0\tabularnewline
L.~\ref{lem:mixedI}: $\Star{MixedI}$ & test row~8 & 0\tabularnewline
L.~\ref{lem:partners}, \ref{lem:transport}: $\Star{Partners}$, $\Star{Transport}$ & the chain $[\varphi^c,\eta^{c,\alpha},\eta^{\alpha,d},\varphi^d]$, $\eta=\varphi^a$; $\Star{CF}$ on a break; $\Star{CF}(\psi)$ & $O(1)$\tabularnewline
L.~\ref{lem:F}: $\Star{F}$ & the chain $[\varphi^c,\eta^{c,p},\eta^{p,b},\varphi^b]$, $\eta=\varphi^g$; always returns & $O(1)$\tabularnewline
L.~\ref{lem:newends}: $\Star{Newends}$ & (a), (b) structural; (c) $\Star{Partners}(\psi)$; (d) $\Star{F}$ on a blue-centred orbit state; $\Star{Orbit}(\psi)$ and $\Star{Types}(\psi)$ & $O(1)$\tabularnewline
Th.~\ref{thm:polar}, C.~\ref{cor:indep}: $\Star{Polar}$ & for each port of type~M: $\Star{Transport}$ (gives $\psi$), $\Star{Pivot}$ (gives $\theta$), $\Star{CF}(\theta)$, $\Star{Transport}$ on $\theta$ at $c$, $\Star{Newends}(\theta)$; then row~8 & $O(1)$\tabularnewline
L.~\ref{lem:31}: $\Star{31}$ & $\theta$ from the chain of $\Star{Polar}$; $\Star{Orbit}$ and $\Star{Polar}$ on $\theta$ & $O(1)$\tabularnewline
L.~\ref{lem:32}: $\Star{32}$ & case 0 structural; (i) $\Star{F}$; (ii), (iii) the chain $[\varphi^c,\eta^{c,v},\eta^{v,s_\ell},\varphi^{s_\ell}]$, $\eta=\varphi^\rho$ & $O(1)$\tabularnewline
L.~\ref{lem:33}: $\Star{33}$ & test rows 9, 10, 11 & 0\tabularnewline
L.~\ref{lem:34}: $\Star{34}$ & test row 12; $\sigma=Q^{b_i,v_1}$ is normal (T2, T5); rows 13, 14; $\Star{CF}$, $\Star{Orbit}$, $\Star{Polar}$ on $\sigma$ & $O(1)$\tabularnewline
\bottomrule
\end{tabular}
\caption{The starred procedures, with the number of certificates they compute besides those of the procedures they call. Each either returns or establishes the conclusion of the result in the first column. L.\ stands for Lemma, C.\ for Corollary and Th.\ for Theorem.}
\label{tab:starred}
\end{table}

\subsection{The method in general terms}\label{sec:method}

The argument of Sections~\ref{sec:landscape}--\ref{sec:closure} has a part that depends only on a few properties of the recolouring dynamics, and a part that is specific to cubic graphs. We record the first part as a guide to other local constraints; no new result is claimed. The proof uses the following properties of the states, the energy $\En$ and the eligible moves.
\begin{enumerate}
\item[(A1)] \emph{Strict descent.} Every eligible move lowers the energy, so every descent is finite and every state has a terminal descendant. Here this is~\eqref{eq:flip}: $\En(\sigma^v)-\En(\sigma)=3-2d_\sigma(v)$ is odd, hence never zero.
\item[(A2)] \emph{Antisymmetric labels.} Every terminal state has a label $\pm$, and a global involution (here the exchange of colours) maps terminal states to terminal states and reverses their labels. Here the hypothesis enters: by Lemma~\ref{lem:profile}(a), under \Hyp\ no terminal state is balanced.
\item[(A3)] \emph{Connectivity.} The states form a connected graph (here the hypercube) such that, for any two adjacent states, one is an eligible child of the other.
\item[(A4)] \emph{Commutation.} Two eligible moves that commute (Lemma~\ref{lem:basic}(b)) have a common eligible child.
\item[(A5)] \emph{A marked-edge bound} (Lemma~\ref{lem:marked}) restricting the labels that are reachable from a state.
\end{enumerate}
From (A1)--(A3), the proof of Lemma~\ref{lem:mixedexist} shows that mixed states exist, so the minimum energy $\Ez$ of a mixed state is defined and~\eqref{eq:P} holds. From (A1) and (A4), Steps~1 and~2 of the proof of Lemma~\ref{lem:CF} show that the eligible moves of a critical state split into two non-empty classes according to the label of the child, and that no move of one class commutes with a move of the other. These facts hold at the level of the axioms. The rest of the method is where the local constraint enters, in four stages:
\begin{enumerate}
\item[(i)] \emph{rigidity}: classify the critical states from their non-commuting pairs, using (A5) and the hypothesis to exclude short balanced recolourings (Steps~3--8 of the proof of Lemma~\ref{lem:CF});
\item[(ii)] \emph{orbits}: find moves at energy $\Ez$ between critical states (the pivots of Lemma~\ref{lem:pivot}), which generate an orbit of critical states (Theorem~\ref{thm:orbit});
\item[(iii)] \emph{boundary structure}: derive the structure of the neighbourhood of an orbit (Sections~\ref{sec:ports} and~\ref{sec:farflip});
\item[(iv)] \emph{closure and count}: show that the critical configurations with one fixed terminal colouring are closed under taking neighbours, and count (Section~\ref{sec:closure}).
\end{enumerate}
The cubic structure is used in (A1), in the identity~\eqref{eq:cubic}, which turns the absence of a strong bisection into (A2) through Lemma~\ref{lem:profile}, and in the claw with exactly six ports. These are the points to change for other constraints. For example, in a $4$-regular graph a flip changes the energy by $4-2d_\sigma(v)$, which vanishes when $d_\sigma(v)=2$, so (A1) fails for such moves and a tie-breaking potential would be needed; and for subcubic graphs~\eqref{eq:cubic} fails, so the absence of a strong bisection no longer yields (A2) in the same way.

\subsection{Remarks on the far second flip lemma}\label{subsec:Fremarks}
\begin{remark}\label{rem:Fuses}
Lemma~\ref{lem:F} declares no recolouring to be a strong bisection. Its contradiction is with the structure of critical states, and it uses only Lemma~\ref{lem:CF} and Lemma~\ref{lem:thirdarm}: part~(F2) uses that a critical state has exactly three eligible vertices, and~(F3) and~(F5) use that they have the same colour. The proofs of these two lemmas use only strong $3$-bisections (Table~\ref{tab:audit}, rows~1--6). The name refers to step~(F4): the second flip at $p$, far from the long path, produces a new critical state.
\end{remark}

\begin{remark}[The instance of Lemma~\ref{lem:F} used]\label{rem:instance}
For the reader's convenience we spell out step~(d) when $\varphi_\B=\varphi_{\B,j}$, with blue long path $b_i-s_i-c-s_k-b_k$ and red edge $s_jr_j$. Here $\eta=\varphi_\B^{\alpha'}$ and $\alpha'$ is red with red neighbours $p,q$. In $\eta^{c}$ the red eligible vertices include $s_j$, $\alpha'$, $p$ and $q$; in $\eta^{s_i}$ the vertex $s_k$ is blue and eligible while $\alpha'$ is red and eligible. The vertex $p$ is red in $\eta$ with red neighbours $p'$ and $\alpha'$, it is not adjacent to $c$ or $s_i$ (it is a body vertex), and $\En(\eta^p)=\Ez$, as $p$ goes from red degree two to blue degree one. In $\eta^p$ the blue vertex $c$ (blue neighbours $s_i,s_k$) and the red vertex $q$ (red neighbours $\alpha',q'$) are both eligible.
\end{remark}

\begin{remark}[Why Lemma~\ref{lem:F} is needed here]\label{rem:old212}
Flipping $\alpha'$ in $\varphi_\B$ in case~(d) would keep the blue long path and create the red path $p'-p-\alpha'-q-q'$, giving a balanced recolouring with one $P_5$ of each colour, a strong $5$-bisection. Under \Hyp\ this is not a contradiction, which is why step~(d) uses Lemma~\ref{lem:F}.
\end{remark}

\begin{remark}[Why Lemma~\ref{lem:F} is needed in case~(i)]\label{rem:old32}
Flipping $\rho$ in $\varphi$ in case~(i) would keep the red long path and create the blue path $v'-v-\rho-z-z'$: a balanced recolouring with one $P_5$ of each colour, a strong $5$-bisection, which under \Hyp\ is not a contradiction.
\end{remark}

\subsection{The structure reached before the closure step}\label{subsec:structure}
Summarizing Sections~\ref{sec:critical}--\ref{sec:farflip}, we obtain the following structure theorem.

\begin{theorem}[Structural reduction]\label{thm:structure}
If a cubic graph $G$ has no strong $4$-bisection, then there are an induced claw $K=\{c,s_1,s_2,s_3\}$ and a colouring of $H=G-K$ such that:
\begin{enumerate}
\item the colouring of $H$ is a strong $2$-bisection of $H$;
\item the six neighbours of the branches outside $K$ are distinct; they can be written $r_i,b_i$ with $N(s_i)=\{c,r_i,b_i\}$, the $r_i$ red and the $b_i$ blue; they are independent and monochromatically isolated in $H$;
\item all three ports of one colour have two monochromatically matched neighbours in $H$, and all three ports of the other colour have two monochromatically isolated neighbours in $H$;
\item colouring $c$ with either colour, exactly one branch with the other colour and the other two branches like $c$ gives six critical states, each with a unique monochromatic $P_5$, of the colour of $c$.
\end{enumerate}
\end{theorem}

By Theorem~\ref{thm:main} no graph satisfies the hypothesis of Theorem~\ref{thm:structure}; the theorem records the structure that the argument has reached before the closure step of Section~\ref{sec:closure}.

\subsection{A worked example: the Petersen graph}\label{subsec:example}
The Petersen graph $P$ has no $2$-bisection, so its terminal colourings are never balanced and the labels are defined without any hypothesis. Moreover $P$ has no strong $3$-bisection, and this is all that the first part of the proof uses (Remark~\ref{rem:why4}). So $P$ shows how far the argument goes and where it must stop. We label $P$ by the outer cycle $0\,1\,2\,3\,4$, the spokes $\{i,i+5\}$ and the inner cycle $5\,7\,9\,6\,8$. \computed\ Its landscape has $\Ez=5$ and $120$ critical states, all of the form of Lemma~\ref{lem:CF}; they form $20$ critical stars, and every vertex is the centre of two of them. These counts were obtained by enumerating all $2^{10}$ states; the same run checks the other \computed\ statements of this subsection.

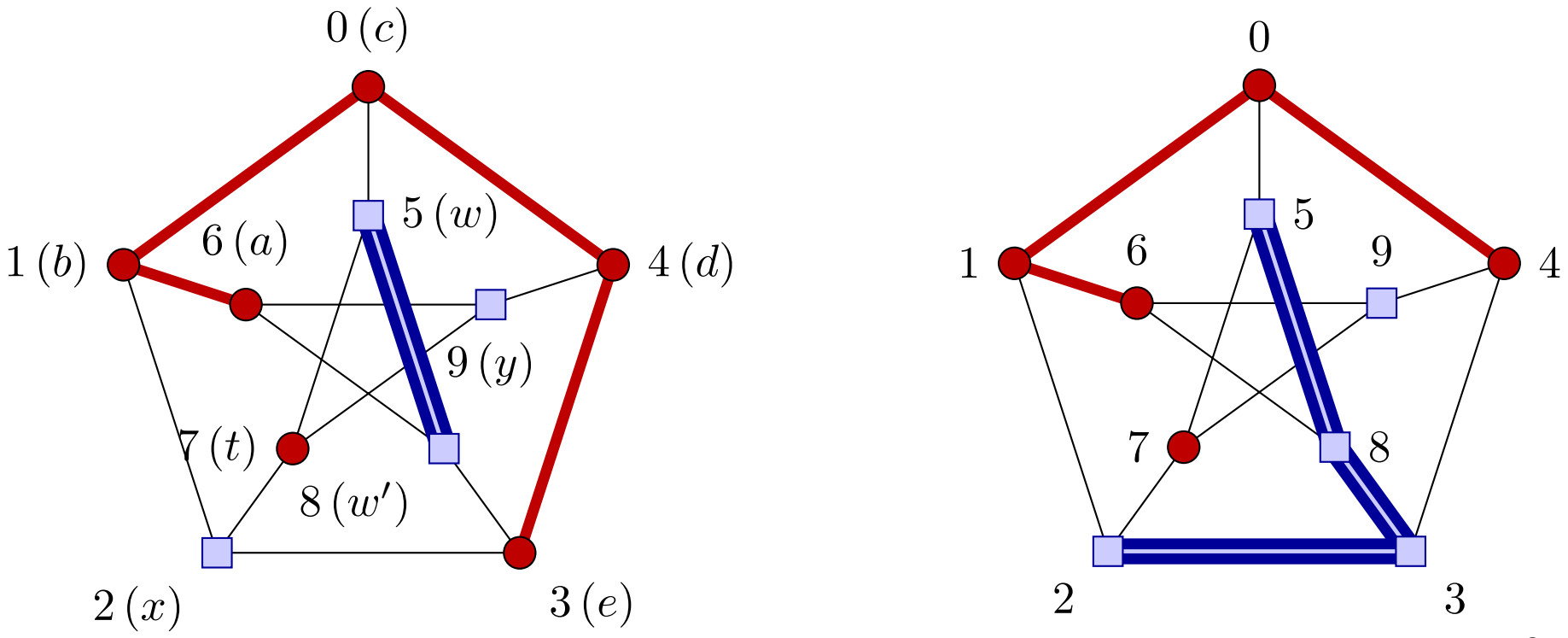
\begin{figure}[t]
\centering
\begin{tikzpicture}[scale=0.95]
  \foreach \i in {0,...,4} {
    \coordinate (o\i) at (90+72*\i:2.1);
    \coordinate (n\i) at (90+72*\i:1.05);
  }
  \draw (o0)--(o1)--(o2)--(o3)--(o4)--(o0);
  \foreach \i in {0,...,4} \draw (o\i)--(n\i);
  \draw (n0)--(n2)--(n4)--(n1)--(n3)--(n0);
  \draw[redpath] (n1)--(o1)--(o0)--(o4)--(o3);
  \draw[bluepath] (n0)--(n3);
  \node[rv,label={[font=\small]above:{$0\,(c)$}}] at (o0) {};
  \node[rv,label={[font=\small]left:{$1\,(b)$}}] at (o1) {};
  \node[bv,label={[font=\small]below left:{$2\,(x)$}}] at (o2) {};
  \node[rv,label={[font=\small]below right:{$3\,(e)$}}] at (o3) {};
  \node[rv,label={[font=\small]right:{$4\,(d)$}}] at (o4) {};
  \node[bv,label={[font=\small]right:{$5\,(w)$}}] at (n0) {};
  \node[rv,label={[font=\small,yshift=1pt]above:{$6\,(a)$}}] at (n1) {};
  \node[rv,label={[font=\small]left:{$7\,(t)$}}] at (n2) {};
  \node[bv,label={[font=\small]below left:{$8\,(w')$}}] at (n3) {};
  \node[bv,label={[font=\small,yshift=-1pt]below:{$9\,(y)$}}] at (n4) {};
  \node[font=\small] at (0,-2.6) {(a) the critical state $\varphi$};
\end{tikzpicture}
\hspace{1.2cm}
\begin{tikzpicture}[scale=0.95]
  \foreach \i in {0,...,4} {
    \coordinate (o\i) at (90+72*\i:2.1);
    \coordinate (n\i) at (90+72*\i:1.05);
  }
  \draw (o0)--(o1)--(o2)--(o3)--(o4)--(o0);
  \foreach \i in {0,...,4} \draw (o\i)--(n\i);
  \draw (n0)--(n2)--(n4)--(n1)--(n3)--(n0);
  \draw[redpath] (n1)--(o1)--(o0)--(o4);
  \draw[bluepath] (o2)--(o3)--(n3)--(n0);
  \node[rv,label={[font=\small]above:{$0$}}] at (o0) {};
  \node[rv,label={[font=\small]left:{$1$}}] at (o1) {};
  \node[bv,label={[font=\small]below left:{$2$}}] at (o2) {};
  \node[bv,label={[font=\small]below right:{$3$}}] at (o3) {};
  \node[rv,label={[font=\small]right:{$4$}}] at (o4) {};
  \node[bv,label={[font=\small]right:{$5$}}] at (n0) {};
  \node[rv,label={[font=\small,yshift=1pt]above:{$6$}}] at (n1) {};
  \node[rv,label={[font=\small]left:{$7$}}] at (n2) {};
  \node[bv,label={[font=\small]right:{$8$}}] at (n3) {};
  \node[bv,label={[font=\small,yshift=1pt]above:{$9$}}] at (n4) {};
  \node[font=\small] at (0,-2.6) {(b) the strong $4$-bisection $\varphi^{3}$};
\end{tikzpicture}
\caption{The Petersen graph, with outer cycle $0\,1\,2\,3\,4$, spokes $\{i,i+5\}$ and inner cycle $5\,7\,9\,6\,8$; red vertices are dark discs, blue vertices light squares, and monochromatic edges are bold. (a)~A critical state, with long path $6-1-0-4-3$ and the letters of Lemmas~\ref{lem:CF} and~\ref{lem:thirdarm}. (b)~Flipping the inhomogeneous endpoint $3$ gives $P_4+P_1$ in each colour, as Theorem~\ref{thm:sharp} requires of every strong bisection.}
\label{fig:petersen}
\end{figure}

One critical state $\varphi$ colours $0,1,3,4,6,7$ red and $2,5,8,9$ blue (Figure~\ref{fig:petersen}(a)). Its long path is $6-1-0-4-3$, with centre $c=0$ and inner vertices $b=1$, $d=4$; the vertex $7$ is red-isolated, $5-8$ is a blue edge, and $2$ and $9$ are blue-isolated. The contacts are $x=2$ and $y=9$ (isolated) and $w=5$ (matched to $w'=8$), and the third arm is $t=7$, as in Lemmas~\ref{lem:CF} and~\ref{lem:thirdarm}. The claw is $K=\{0,1,4,5\}$, the red ports are $6,3,7$ and the blue ports are $2,9,8$.

The endpoint $3$ has the isolated contact $2$ and the matched contact $8$. Flipping it gives the strong $4$-bisection of Figure~\ref{fig:petersen}(b), with red path $6\,1\,0\,4$ and red vertex $7$, and blue path $2\,3\,8\,5$ and blue vertex $9$. This is row~7 of Table~\ref{tab:audit}, and in $P$ it never fails: \computed\ all $240$ endpoints of the $120$ critical states are inhomogeneous. So the endpoint observation, and with it the lemmas of Sections~\ref{sec:ports}--\ref{sec:closure}, do not apply to $P$: for instance the red port $3$ is adjacent to the blue port $2$ of another branch, contrary to Lemma~\ref{lem:cross}, and all six ports have type~I, contrary to Theorem~\ref{thm:polar}.

Nevertheless the configuration of the final count is realised. The associated terminal colouring $Q=\varphi^{1,4}$ colours $0,3,6,7$ red, all red-isolated, and $1,2,4,5,8,9$ blue, matched as $1-2$, $4-9$ and $5-8$; thus $|R_Q|=4$, $|B_Q|=6$, $3|R_Q|=2|B_Q|$ and $n=10$. \computed\ The centres of the critical stars with associated terminal colouring $Q$ are exactly the four red vertices of $Q$. The proof excludes this configuration only through the independence of the ports (Corollary~\ref{cor:indep}), and in $P$ the six ports of each star induce the $6$-cycle $P-N[c]$; here $2\,3\,8\,6\,9\,7$.

\subsection{A graph that needs order three}\label{subsec:T000}
\begin{figure}[t]
\centering
\begin{tikzpicture}[scale=0.82]
  \begin{scope}[shift={(-3.6,0)}]
    \node[gv,label={[font=\scriptsize]left:{$u_0$}}] (u0) at (-0.7,0.3) {};
    \node[gv,label={[font=\scriptsize]right:{$v_0$}}] (v0) at (0.7,0.3) {};
    \node[gv] (p2) at (-0.7,-0.6) {};
    \node[gv] (p3) at (-0.7,-1.5) {};
    \node[gv] (q2) at (0.7,-0.6) {};
    \node[gv] (q3) at (0.7,-1.5) {};
    \foreach \x in {q2,q3} \draw (u0)--(\x);
    \foreach \x in {p2,p3} {\draw (\x)--(v0); \draw (\x)--(q2); \draw (\x)--(q3);}
    \node[gv,label={[font=\scriptsize]left:{$u_1$}}] (u1) at (-0.7,1.1) {};
    \node[gv,label={[font=\scriptsize]right:{$v_1$}}] (v1) at (0.7,1.1) {};
    \node[gv,label={[font=\scriptsize]left:{$u_2$}}] (u2) at (-0.7,1.9) {};
    \node[gv,label={[font=\scriptsize]right:{$v_2$}}] (v2) at (0.7,1.9) {};
    \node[gv,label={[font=\scriptsize]above:{root}}] (rt) at (0,2.7) {};
    \draw (u0)--(u1)--(u2)--(rt)--(v2)--(v1)--(v0);
    \draw (u1)--(v1); \draw (u2)--(v2);
    \node[font=\small] at (0,-2.3) {(a) $L'_2$};
  \end{scope}
  \node[rv,label={[font=\scriptsize]above:{$0$}}] (o) at (3.3,2.5) {};
  \foreach \m/\X in {1/0,2/3.3,3/6.6} {
    \coordinate (z\m) at (\X,1.3);
    \coordinate (a\m1) at (\X-0.7,0.3);
    \coordinate (b\m1) at (\X+0.7,0.3);
    \coordinate (a\m2) at (\X-0.7,-0.6);
    \coordinate (a\m3) at (\X-0.7,-1.5);
    \coordinate (b\m2) at (\X+0.7,-0.6);
    \coordinate (b\m3) at (\X+0.7,-1.5);
    \draw (o)--(z\m); \draw (a\m1)--(z\m)--(b\m1);
    \draw (a\m1)--(b\m2); \draw (a\m1)--(b\m3);
    \foreach \i in {2,3} {\draw (a\m\i)--(b\m1); \draw (a\m\i)--(b\m2); \draw (a\m\i)--(b\m3);}
    \node[font=\small] at (\X,-2.3) {module $\m$};
  }
  \node[font=\small] at (3.3,-2.85) {(b) $T_{000}$};
  \draw[redpath] (a12)--(b11)--(a13);
  \draw[redpath] (a32)--(b31);
  \draw[bluepath] (z2)--(b21);
  \draw[bluepath] (b32)--(a33); \draw[bluepath] (a33)--(b33);
  \foreach \v in {a11,a12,a13,b11,a21,a22,a23,a31,a32,b31} \node[rv] at (\v) {};
  \foreach \v in {z1,b12,b13,z2,b21,b22,b23,z3,a33,b32,b33} \node[bv] at (\v) {};
  \node[font=\scriptsize,left] at (a11) {$a^1_1$};
  \node[font=\scriptsize,right] at (b11) {$b^1_1$};
  \node[font=\scriptsize,left] at (a12) {$a^1_2$};
  \node[font=\scriptsize,left] at (a13) {$a^1_3$};
  \node[font=\scriptsize,right] at (b12) {$b^1_2$};
  \node[font=\scriptsize,right] at (b13) {$b^1_3$};
  \node[font=\scriptsize,left] at (z1) {$z^1$};
  \node[font=\scriptsize,left] at (z2) {$z^2$};
  \node[font=\scriptsize,right] at (z3) {$z^3$};
\end{tikzpicture}
\caption{(a) The module $L'_h$ for $h=2$: the graph $L_0=K_{3,3}-u_0v_0$, a ladder with two rungs, and the root. (b) The graph $T_{000}$, with the strong $3$-bisection of Proposition~\ref{prop:T000}; red vertices are dark discs, blue vertices light squares, and monochromatic edges are bold. In each module the left column is $a^m_1,a^m_2,a^m_3$ and the right column $b^m_1,b^m_2,b^m_3$, from top to bottom, and the root $z^m$ subdivides the edge $a^m_1b^m_1$.}
\label{fig:T000}
\end{figure}
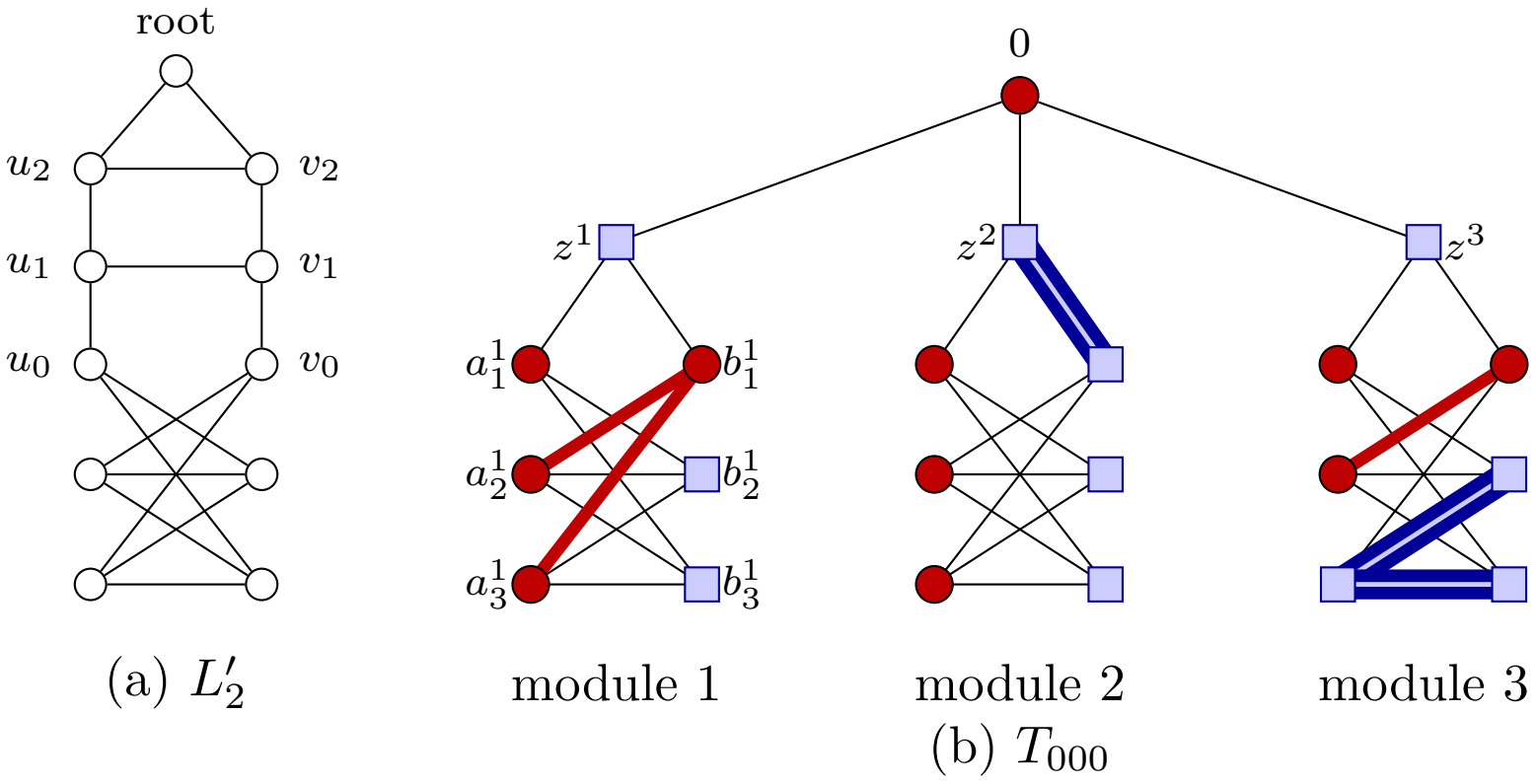

We describe the graphs of Esperet, Mazzuoccolo and Tarsi, following the text before~\cite[Proposition~8]{esperet-2017-flows-bisections}; the description of the ladders follows their Figure~1. Let $L_0$ be $K_{3,3}$ minus an edge $u_0v_0$. For $h\ge1$, let $L_h$ be obtained from $L_{h-1}$ by adding two adjacent vertices $u_h,v_h$ with $u_h\sim u_{h-1}$ and $v_h\sim v_{h-1}$, so that $L_h$ is $L_0$ with a ladder of $h$ rungs attached; it has $6+2h$ vertices, and $u_h,v_h$ are its two vertices of degree two. Let $L'_h$ be $L_h$ together with a new vertex, the \emph{root}, adjacent to $u_h$ and $v_h$; thus $L'_0$ is $K_{3,3}$ with one edge subdivided by the root. Esperet, Mazzuoccolo and Tarsi let $T_k$ consist of one copy of $L'_k$, two copies of $L'_0$ and a new central vertex adjacent to the three roots, and proved that $T_k$ has no $2$-bisection for every $k\ge0$~\cite[Proposition~8]{esperet-2017-flows-bisections} (in their terms, no $4$-weak bisection); they also remarked that the two copies of $L'_0$ can be replaced by $L'_i$ and $L'_j$. The resulting graph, with a central vertex joined by three bridges to the roots of $L'_i$, $L'_j$, $L'_k$, is denoted $T_{ijk}$ by Abreu et al.\ (whose module $L_h$ is our $L'_h$); it has $22+2(i+j+k)$ vertices, $T_k=T_{00k}$, and Abreu et al.\ state, citing~\cite{esperet-2017-flows-bisections}, that no $T_{ijk}$ has a $2$-bisection~\cite[Section~2.2]{abreu-2019-colourings-cubic-isomorphic}. Hence $\Bs(T_{ijk})\ge3$. Abreu et al.\ also proved that every $T_{ijk}$ has a $3$-bisection with isomorphic parts~\cite[Proposition~2.13]{abreu-2019-colourings-cubic-isomorphic}, and report that they have verified that the parts are linear forests~\cite[Remark~2.15(ii)]{abreu-2019-colourings-cubic-isomorphic}; so $\Bs(T_{ijk})=3$ for all $i,j,k\ge0$. For the smallest member $T_{000}$, on $22$ vertices, we give an explicit witness (Figure~\ref{fig:T000}).

\begin{proposition}[{\cite[Proposition~8]{esperet-2017-flows-bisections}, \cite[Proposition~2.13]{abreu-2019-colourings-cubic-isomorphic}}]\label{prop:T000}
$\Bs(T_{000})=3$.
\end{proposition}

\begin{proof}
Label the centre $0$ and the three modules as follows: in the $m$-th module ($m=1,2,3$) the two sides of $K_{3,3}$ are $\{a^m_1,a^m_2,a^m_3\}$ and $\{b^m_1,b^m_2,b^m_3\}$, the edge $a^m_1b^m_1$ is subdivided by the root $z^m$, and $z^m\sim 0$. Colour red the eleven vertices $0$, $a^1_1,a^1_2,a^1_3,b^1_1$, $a^2_1,a^2_2,a^2_3$, $a^3_1,a^3_2,b^3_1$, and the other eleven blue. Red induces the path $a^1_2\,b^1_1\,a^1_3$, the edge $a^3_2b^3_1$ and the six isolated vertices $0,a^1_1,a^2_1,a^2_2,a^2_3,a^3_1$. Blue induces the path $b^3_2\,a^3_3\,b^3_3$, the edge $b^2_1z^2$ and the six isolated vertices $b^1_2,b^1_3,z^1,b^2_2,b^2_3,z^3$. Both are $P_3+P_2+6P_1$. Together with~\cite[Proposition~8]{esperet-2017-flows-bisections} ($T_{000}=T_0$ has no $2$-bisection) this gives $\Bs(T_{000})=3$. (A $3$-bisection of $T_{000}$ with isomorphic parts is also drawn in~\cite[Figure~6]{abreu-2019-colourings-cubic-isomorphic}.)
\end{proof}

\computed\ The graphs $T_{ijk}$ with $i+j+k\le4$ ($11$ graphs, $22$ to $30$ vertices), built as above, all have $\Bs=3$, in agreement with~\cite[Proposition~2.13]{abreu-2019-colourings-cubic-isomorphic}. In the census below, $T_{000}$ is the only connected cubic graph on at most $22$ vertices with $\Bs=3$.

\subsection{The census}\label{subsec:census}
\computed\ Table~\ref{tab:census} gives $\Bs$ for all connected cubic graphs with at most $22$ vertices, generated by \texttt{geng} from \texttt{nauty}~\cite{mckay-2014-practical-graph-isomorphism}. This independently reproduces part of the search of Abreu et al.~\cite[Observations~4.1 and~4.3 and Table~1]{abreu-2019-colourings-cubic-isomorphic}, and agrees with it. For every $n$ the numbers of graphs and of bipartite graphs ($\Bs=1$) agree with the known numbers of connected cubic and connected bipartite cubic graphs~\cite[A002851 and A006823]{oeis}. No graph has $\Bs\ge5$; the Petersen graph is the only one with $\Bs=4$; and the only graph with $\Bs=3$ is $T_{000}$, since it is the only connected cubic graph on $22$ vertices without a $2$-bisection.

\begin{table}[ht]
\centering\small
\begin{tabular}{@{}rrrrrr@{}}
\toprule
$n$ & graphs & $\Bs=1$ & $\Bs=2$ & $\Bs=3$ & $\Bs=4$\\
\midrule
4 & 1 & 0 & 1 & 0 & 0\\
6 & 2 & 1 & 1 & 0 & 0\\
8 & 5 & 1 & 4 & 0 & 0\\
10 & 19 & 2 & 16 & 0 & 1\\
12 & 85 & 5 & 80 & 0 & 0\\
14 & 509 & 13 & 496 & 0 & 0\\
16 & 4{,}060 & 38 & 4{,}022 & 0 & 0\\
18 & 41{,}301 & 149 & 41{,}152 & 0 & 0\\
20 & 510{,}489 & 703 & 509{,}786 & 0 & 0\\
22 & 7{,}319{,}447 & 4{,}132 & 7{,}315{,}314 & 1 & 0\\
\midrule
$\le 22$ & 7{,}875{,}918 & 5{,}044 & 7{,}870{,}872 & 1 & 1\\
\bottomrule
\end{tabular}
\caption{\computed\ The strong bisection number $\Bs$ of all connected cubic graphs with at most $22$ vertices. The graph with $\Bs=4$ is the Petersen graph, and the graph with $\Bs=3$ is $T_{000}$.}
\label{tab:census}
\end{table}

\emph{Larger graphs.}\label{subsec:larger} \computed\ No graph with $\Bs\ge4$ was found among about $11{,}600$ further connected cubic graphs (counted with repetition): $2{,}100$ random graphs on $22$ to $60$ vertices; the $66$ snarks of girth at least five on $18$ to $24$ vertices~\cite{brinkmann-2013-generation-snarks}, the flower snarks $J_5,\dots,J_{15}$~\cite{isaacs-1975-infinite-families} and two Goldberg-type graphs; and $9{,}473$ generated graphs with bridges on up to $62$ vertices. All graphs with bridges in this sample have $\Bs\le3$, and each occurrence of $\Bs=3$ is a copy of $T_{000}$. These searches are evidence only.

\subsection{Consistency checks of the landscape}\label{subsec:landscapes}
Under \Hyp\ the lemmas of Sections~\ref{sec:landscape}--\ref{sec:closure} concern graphs that do not exist, so they cannot be tested on any graph. The following checks exercise parts of the argument on landscapes that do exist; no proof uses them.

\emph{(a) True landscapes.} \computed\ The Petersen graph and $T_{000}$ have no $2$-bisection, so their labels are defined without any hypothesis, and we computed their whole landscapes. For the Petersen graph, $\Ez=5$, there are $120$ critical states, Lemmas~\ref{lem:CF}--\ref{lem:xney} and Theorem~\ref{thm:orbit} hold for all of them, all $240$ endpoints are inhomogeneous, and every endpoint flip is a strong $4$-bisection with long components $P_4+P_4$. For $T_{000}$, $\Ez=5$, and there are $48$ critical states. Lemmas~\ref{lem:CF}--\ref{lem:xney} and Theorem~\ref{thm:orbit} again hold for all of them, so the critical form and the orbit are as in the Petersen graph. The endpoints are different: all $96$ endpoints of $T_{000}$ are homogeneous. In neither graph does the configuration of Lemma~\ref{lem:partners}, \ref{lem:transport} or~\ref{lem:F} occur.

\emph{(b) Tie-break landscapes.} \computed\ In every cubic graph, labelling balanced terminal states by the colour of a fixed vertex gives a landscape in which Lemmas~\ref{lem:basic} and~\ref{lem:mixedexist} and Steps~1--4 of the proof of Lemma~\ref{lem:CF} remain valid, but Lemma~\ref{lem:CF} itself does not. The conclusion of Step~4 held in all $97{,}514$ critical states of all $4{,}681$ connected cubic graphs with at most $16$ vertices, and in samples on $18$, $20$ and $22$ vertices. On $16$ vertices, $55{,}188$ of the $84{,}422$ critical states are not of $P_5$ form, as expected without \Hyp.

\emph{(c) Lemma~\ref{lem:F}} has no non-vacuous computational instance, and rests entirely on its proof. Its mechanism~(F4), a purity statement, held in all $16{,}538$ instances in the tie-break landscapes of all connected cubic graphs with $8$ to $16$ vertices.

\subsection{Programs and reproducibility}\label{subsec:repro}
$\Bs$ was computed by an exact backtracking program that assigns colours in breadth-first order, prunes when a colour class is too large or contains a cycle, a vertex of degree three or a path longer than the current bound, and compares the path profiles of complete colourings; it tries the bounds $1,2,\dots,5$ in turn. The graphs were generated by \texttt{geng -c -d3 -D3 $n$} from \texttt{nauty}~2.8.8, for $n=22$ in eight slices \texttt{res/mod} $=r/8$ whose sizes add up to $7{,}319{,}447$. For $n\le18$ the results agree with an independent brute-force enumeration, and for $n\le14$ with a third implementation; a deliberately broken variant of the program disagrees with the brute force, as it should. The landscape computations enumerate all states and compute the labels exactly by dynamic programming in order of increasing energy. The eligible children of a state have lower energy, so their labels are known before the label of the state is computed. (A single descent, in contrast, lowers the energy at every step.) Two independent programs confirm Proposition~\ref{prop:4reg} over all $924$ bisections of $G_{12}$; among the connected $4$-regular graphs, none with at most $10$ vertices and exactly $1$, $7$ and $16$ with $12$, $14$ and $16$ vertices have no isomorphic bisection. The disconnected $4$-regular graphs of order at most $12$ were checked by a brute-force search over all bisections. \emph{Tests of the algorithm of Section~\ref{sec:algo}.} What was executed is an experimental prototype, not the algorithm of Theorem~\ref{thm:algo}. The correctness and the running time of that algorithm are proved mathematically in Section~\ref{sec:algo}. The prototype implements the procedures for Lemmas~\ref{lem:CF} to~\ref{lem:F}, with rows~7 and~8 tested directly, using the least-index descent rule. It does not implement Lemma~\ref{lem:newends}, the polarization of Theorem~\ref{thm:polar} or the closure search of Section~\ref{subsec:closuresearch}. A call in which none of the implemented procedures returns is recorded separately, as a survivor, and not as a failure. The prototype was run in two ways:
\begin{itemize}
\item from every normal state of every connected cubic graph with at most $14$ vertices, and of two graphs on $22$ and $24$ vertices;
\item as a repeated-round experimental prototype through Lemma~\ref{lem:F} (without polarization and the closure search), from random starts in $67{,}777$ default-mode runs on $11{,}426$ input records of orders $10$ to $1822$ ($9{,}257$ distinct graph6 strings, without isomorphism reduction). Each run starts from a random state, finds a state with descents of both signs by a linear scan of the hypercube path used for binary search in Lemma~\ref{lem:start}, and repeats rounds, restarting after each LOWER, until a round ends.
\end{itemize}
No failure was found, that is, no call that neither returned nor established its conclusion. The exhaustive run on the 509 graphs of order 14 used the diagnostic mode, which suppresses outputs from rows 7 and 8. In the default-mode runs from random starts, every run ended with OUTPUT, a strong $k$-bisection with $k\le4$, and no run ended in a survivor. For the computations after Conjecture~\ref{conj:petersen}, the cores of order $n$ were generated by \texttt{geng -c -d2 -D3 $n$ $\frac{3n-3}{2}$:$\frac{3n-3}{2}$} and tested for badness by an exhaustive backtracking search over valid colourings; the colourings of the $18$ bad cores were enumerated over all $2^n$ colourings by a separate program. For Section~\ref{subsec:reduction}, the pieces with at most $17$ vertices were generated by \texttt{geng -c -d2 -D3} with the edge number of a piece, their profiles were computed by an exact program and cross-checked against a brute force over all $2^n$ colourings for $n\le9$ and on $40$ pieces of order $11$, and the decorated blocks were evaluated by a dynamic program over the block that takes the profiles of the children as input. The shores with at most $17$ vertices were generated by \texttt{geng -c -d2 -D3} with the number of edges chosen so that exactly one vertex has degree two, keeping the $2$-edge-connected graphs, and the types of their colourings were computed by an exact program. The programs, archived input graphs and logs are in the accompanying archive, subject to the regeneration steps and the one unavailable exploratory input listed in its README. In particular, \texttt{pu4/gen\_pu4.py} loads \texttt{frag1/data/snarks\_18\_26.g6}, which was not supplied; thus its snark-dependent input families cannot all be regenerated from the archive alone. The available results and summary logs are retained. No main proof depends on that run.

\subsection{A reconfiguration question}\label{subsec:reconf}
The proof of Theorem~\ref{thm:main} works with a global minimum of the energy over the mixed states, and the algorithm of Section~\ref{sec:algo} uses long descents. One may ask for a local reconfiguration instead. Let $\sigma$ be a $2$-quasi-bisection with $|R_\sigma|-|B_\sigma|=2$; if $G$ has no $2$-bisection, such a colouring exists by~\cite{mamleev-2026-cubic-quasi-bisection,hao-2026-quasi-bisections-subcubic}, after renaming the colours. A \emph{safe first flip} recolours a red vertex of a red edge that has at least one blue-isolated neighbour; it gives a bisection with exactly one component of order three or four. For a bisection into linear forests with paths of order at most five, put $\Phi=|\delta_3|+|\delta_4|+|\delta_5|$, with $\delta_k$ as in Lemma~\ref{lem:profile}; by Lemma~\ref{lem:profile}, $\Phi=0$ exactly for strong bisections.

\begin{question}\label{q:reconf}
From a bisection obtained by a safe first flip, is there always a finite sequence of exchanges of two vertices of opposite colours that reaches $\Phi=0$, such that every intermediate state is a bisection into linear forests with paths of order at most five and $\Phi\le1$?
\end{question}

A short repair need not exist: there is a connected cubic graph on $34$ vertices with a $2$-quasi-bisection whose Hamming distance to the nearest strong bisection is seven, the graph $F_{34}$ below.

\subsection{\texorpdfstring{The graph $F_{34}$}{The graph F34}}\label{app:F34}
The graph $F_{34}$ is the connected cubic graph with vertex set $\{0,\dots,33\}$ and the $51$ edges
\begin{center}
\begin{minipage}{0.92\textwidth}\raggedright
0\,1,\ 0\,21,\ 0\,31,\ 1\,21,\ 1\,31,\ 2\,3,\ 2\,22,\ 2\,27,\ 3\,22,\ 3\,27,\ 4\,5,\ 4\,26,\ 4\,33,\ 5\,26,\ 5\,33,\ 6\,7,\ 6\,29,\ 6\,30,\ 7\,29,\ 7\,30,\ 8\,9,\ 8\,20,\ 8\,28,\ 9\,20,\ 9\,28,\ 10\,11,\ 10\,19,\ 10\,32,\ 11\,19,\ 11\,30,\ 12\,13,\ 12\,18,\ 12\,24,\ 13\,18,\ 13\,24,\ 14\,15,\ 14\,25,\ 14\,32,\ 15\,25,\ 15\,32,\ 16\,17,\ 16\,23,\ 16\,33,\ 17\,23,\ 17\,31,\ 18\,19,\ 20\,21,\ 22\,23,\ 24\,25,\ 26\,27,\ 28\,29.
\end{minipage}
\end{center}
Let $\sigma$ colour $0,\dots,17$ red and $18,\dots,33$ blue. Then $\sigma$ induces $9P_2$ in red and $4P_1+6P_2$ in blue, so it is a $2$-quasi-bisection with $|R_\sigma|-|B_\sigma|=2$. A bisection differs from $\sigma$ in an odd number of vertices. \computed\ None of the $18$, $2{,}448$ and $97{,}920$ bisections that differ from $\sigma$ in exactly $1$, $3$ and $5$ vertices is a strong bisection, and $800$ of the $1{,}713{,}600$ bisections that differ from $\sigma$ in exactly $7$ vertices are strong bisections. Of these $800$, the numbers with maximum component order $2,3,4,5$ are $8,40,688,64$, respectively. Thus the nearest strong bisection and the nearest $2$-bisection are both at Hamming distance seven from $\sigma$.

\computed\ For this $\sigma$, every safe first flip admits a shortest repair in exactly three exchanges, with all paths of order at most four throughout. Indeed, after the first flip and $j$ exchanges the distance from $\sigma$ is at most $1+2j$, so the preceding enumeration gives $j\ge3$ for any successful repair. For the upper bound, the first column below lists all safe choices, obtained by inspecting the neighbours of the blue isolates. Each pair exchanges the colours of the indicated vertices, in the order shown. Directly from the edge list, the four successive values of $\Phi$ are $1,1,1,0$ in every row, and all monochromatic components are paths of order at most four. The last column gives the maximum component order at the end.
\begin{center}
\small
\begin{tabular}{@{}rrrrr@{}}
\toprule
Flip & Exchange 1 & Exchange 2 & Exchange 3 & Max\\
\midrule
0 & $(8,21)$ & $(6,28)$ & $(1,31)$ & 3\\
1 & $(8,21)$ & $(6,28)$ & $(0,31)$ & 3\\
4 & $(2,26)$ & $(16,22)$ & $(5,33)$ & 2\\
5 & $(2,26)$ & $(16,22)$ & $(4,33)$ & 2\\
6 & $(0,21)$ & $(8,28)$ & $(1,31)$ & 3\\
7 & $(0,21)$ & $(8,28)$ & $(1,31)$ & 3\\
10 & $(4,33)$ & $(2,27)$ & $(3,22)$ & 4\\
11 & $(12,19)$ & $(14,24)$ & $(13,18)$ & 3\\
14 & $(12,25)$ & $(10,18)$ & $(15,32)$ & 2\\
15 & $(12,25)$ & $(10,18)$ & $(14,32)$ & 2\\
16 & $(0,21)$ & $(8,20)$ & $(6,29)$ & 4\\
17 & $(2,23)$ & $(4,27)$ & $(3,22)$ & 3\\
\bottomrule
\end{tabular}
\end{center}
This settles the instance with the displayed starting colouring only.

\end{document}